\documentclass{article}

\usepackage[left=2.65cm,right=2.65cm,top=2.7cm,bottom=2.7cm]{geometry}
\usepackage{amsmath,amsfonts,amssymb,amsthm}
\usepackage{mathtools}
\usepackage{graphicx}
\usepackage[hyphens,spaces,obeyspaces]{url}
\usepackage[colorlinks,allcolors=blue]{hyperref}
\usepackage{xcolor}
\usepackage{zref-clever}
\zcsetup{cap=true}

\title{On leafwise intersections of regular coisotropic submanifolds}
\author{Fabio Gironella, Shuo Zhang}
\date{}

\renewcommand{\d}{\mathrm{d}}
\DeclareMathOperator{\Id}{Id}
\DeclareMathOperator{\pr}{pr}

\DeclareMathOperator{\hol}{hol}

\newcommand{\bZ}{\mathbb{Z}}
\newcommand{\bR}{\mathbb{R}}

\newcommand{\cL}{\mathcal{L}}

\newcommand{\bfC}{\mathbf{C}}
\newcommand{\cC}{\mathcal{C}}

\newcommand{\cH}{\mathcal{H}}
\newcommand{\cO}{\mathcal{O}}
\newcommand{\cF}{\mathcal{F}}
\newcommand{\cK}{\mathcal{K}}
\newcommand{\cU}{\mathcal{U}}
\newcommand{\cS}{\mathcal{S}}

\newcommand{\rmA}{\mathrm{A}}
\newcommand{\uL}{\underline{L}}

\newcommand{\model}{\text{model}}

\newcommand{\LIC}{\operatorname{LIC}}
\newcommand{\quilted}{\text{quilt}}

\newcommand{\CF}{\mathrm{CF}}
\newcommand{\HF}{\mathrm{HF}}

\newcommand{\bZk}{\bZ_k}

\newcommand{\std}{\mathrm{std}}

\newcommand{\Cois}{\mathrm{Cois}}

\theoremstyle{plain}
\newtheorem{theorem}{Theorem}
\newtheorem{corollary}[theorem]{Corollary}
\newtheorem{theoremintro}{Theorem}

\zcsetup{countertype={theoremintro=theorem}}

\zcsetup{countertype={corollaryintro=corollary}}
\newtheorem{proposition}[theorem]{Proposition}
\newtheorem{lemma}[theorem]{Lemma}

\theoremstyle{definition}
\newtheorem{definition}[theorem]{Definition}
\newtheorem{example}[theorem]{Example}
\newtheorem{remark}[theorem]{Remark}

\AddToHook{env/theorem/begin}{%
  \zcsetup{countertype={theorem=theorem}}}

\AddToHook{env/lemma/begin}{%
  \zcsetup{countertype={theorem=lemma}}}
  
\AddToHook{env/example/begin}{%
  \zcsetup{countertype={theorem=example}}}

\AddToHook{env/remark/begin}{%
  \zcsetup{countertype={theorem=remark}}}

\AddToHook{env/proposition/begin}{%
  \zcsetup{countertype={theorem=proposition}}}

\AddToHook{env/corollary/begin}{%
  \zcsetup{countertype={theorem=corollary}}}

\AddToHook{env/theoremintro/begin}{%
  \zcsetup{countertype={theoremintro=theorem}}}

\AddToHook{env/corollaryintro/begin}{%
  \zcsetup{countertype={theoremintro=corollary}}}
\input{preamble3}
\usepackage{tikz}
\DeclareMathOperator{\QH}{QH}
\DeclareMathOperator{\Hom}{Hom}
\DeclareMathOperator{\Cone}{Cone}
\DeclareMathOperator{\FTC}{FTC}

\DeclareMathOperator{\coker}{coker}
\newcommand{\id}{\mathrm{id}}

\newcommand{\phib}{\boldsymbol\phi}

\begin{document}

\maketitle

\begin{abstract}
We study cyclic generalizations of leafwise intersections of coisotropic submanifolds of symplectic manifolds in the ``regular'' case, i.e.\ when the characteristic foliation is by fibers of a smooth fibration. 
We do so by leveraging the following: first, Ziltener's strategy of lifting such a regular coisotropic to a Lagrangian in the product of the ambient symplectic manifold and the leaf space; second, Wehrheim--Woodward's quilted Floer theory for generalized Lagrangian correspondences, which naturally allows to extend Ziltener's approach to pairs of coisotropics fibering over distinct leaf spaces.

The main result is an explicit lower bound on ``leafwise intersection cycles'', i.e.\ a cyclic generalization of leafwise intersection points, in terms of certain quilted Floer homology groups. 
For certain spherically fibered coisotropics, we compute explicitly such lower bounds, which are  exponential in the length of the cycle; 
this passes through a result of independent interest and previously conjectured by Perutz, namely a categorical version of Perutz's symplectic Gysin sequence.

We further give an application in the context of translated points. Namely, we first introduce the notion of ``presymplectic Hamiltonian diffeomorphisms'', a generalization of contact Hamiltonian diffeomorphisms to contact-type pre-symplectic manifolds.
We then provide lower bounds on the number of their ``translated cycles'', a generalization of flat translated chains introduced by Mazzucchelli--Sandon in the contact case.

Lastly, we introduce a candidate notion of category of regular coisotropics, generalizing the classical Fukaya category of Lagrangians.
We furthermore give an explicit surgery construction for certain pairs of regular coisotropics that generalizes Polterovich's Lagrangian surgery, and show that it induces long exact sequences in such category of regular coisotropics.
\end{abstract}

\tableofcontents

\section{Introduction}
\label{sec:intro}

Given a smooth manifold equipped with a geometric structure, it is a natural and fundamental question that of understanding how the latter interacts with the topology of the former. 
Roughly speaking, there are two interesting phenomena that can happen: the geometric properties of the considered geometric structure are ``governed'' by the topological properties of the ambient manifold, in which case one speaks about \textbf{flexibility}, or otherwise they are ``more constrained'' than what the ambient topology would impose, in which case we speak about \textbf{rigidity}.
In fact, several possible ``nuances'' and mixtures of flexibility and rigidity are possible, depending on the question at hand.

In this paper we will be concerned with the study of persistence of (certain type of) intersections of coisotropic submanifolds of symplectic manifolds under their Hamiltonian displacements.
A \textbf{symplectic manifold} is a smooth $2n$-dimensional manifold $M$ equipped with a closed $2$-form $\omega$ that is non-degenerate, i.e.\ such that $\omega^\flat\colon TM\to T^*M$ given by $v\mapsto\iota_v \omega$ is an isomorphism at all points of $M$ (or, equivalently, $\omega^n$ is a volume form on $M$).
A \textbf{coisotropic submanifold} $C\subset M$ is a smooth submanifold such that the $\omega$-orthogonal $TC^{\perp_\omega}$ of $TC$ is contained in $TC$ at all points; this makes $\omega\vert_C$ a $2$-form of constant rank, i.e.\ such that the distribution $\cF=\ker(\omega\vert_C)$ is a (non-singular) foliation on $C$, called \textbf{characteristic foliation}.
The concrete incarnation of the above general question in this setting is then the following: given two coisotropics $C_1,C_2\subset (M,\omega)$ as above, are the intersections between them in (algebraic) number always strictly more than the homological intersection number of $C_1$ and $C_2$?
If so, this means that the fact that the submanifolds are coisotropic, i.e.\ compatible with $\omega$ in the special sense above, forces a more constrained behavior than if they were just considered as smooth submanifolds, and we hence have a rigid behavior; otherwise, there is flexibility.

The first thing to point out is that coisotropics can have arbitrary codimension $k$ with $0\leq k \leq n$, and so intersecting two of them in general is expected to give a certain submanifold rather than a set of points, which makes it impossible to count them in the usual way.
It turns out that another type of intersections, which always come in finite number (under certain compactness and genericity assumptions), must in general be considered.
Namely, one studies \textbf{leafwise intersection points} between a given coisotropic $C$ and its Hamiltonian displacements $C'=\psi_H^1(C)$ in $(M,\omega)$, which are defined as points $p\in C$ with $\psi_H^1(p)\in C$ in the same characteristic leaf as $p$.
(Changing slightly the perspective, which we will partially do below, one can equivalently talk about \textbf{leafwise Hamiltonian chords} of $(C,\psi_H^1)$.)

The problem of coisotropic intersection was first explored by Moser in \cite{Moser_FixedPointTheoremSympGeom}, where it was proved that, in an ambient simply connected exact symplectic manifold, leafwise intersections always exist between a given coisotropic and a $C^1$-small Hamiltonian displacement of itself, independently of whether the coisotropic can be displaced via smooth isotopies or not.

The \textbf{Lagrangian} case, i.e.\ the case where the coisotropic $C$ has dimension $\dim(M) /2$, has been extensively studied since. 
More precisely, very general lower bounds on self-intersections of Lagrangians, coming from the Lagrangian intersection theory first introduced in foundational works of Floer \cite{Floer_MorseTheoryLagrangianIntersections,Floer_CupLengthEstimatesLagrangianIntersections} and afterwards improved and generalized in innumerable key contributions of many other authors.

In the general coisotropic case the situation is generally speaking less understood.
This being said, a compelling motivation to study intersection properties of general coisotropics comes from mirror symmetry. 
For instance, it was proposed in \cite{KapustinOrlov:A-branes} that, at least in some special situations, such an intersection theory for certain special coisotropic submanifolds (A-branes) in the symplectic mirror could be the missing geometric piece to explain certain homological phenomena observed in the algebraic geometric mirror.

After the work of Moser \cite{Moser_FixedPointTheoremSympGeom}, some authors have indeed studied the problem of intersections of general coisotropics, in several directions.
For instance, \cite{Banyaga_FixedPointsSymplecticMaps} generalized  \cite{Moser_FixedPointTheoremSympGeom} by removing the simply connectedness assumption and \cite{Hofer_TopologicalPropertiesSymplMaps,EkelandHofer_SymplFixedPtThms} specialized to the ambient $\bR^{2n}$ case and replaced the assumption of small $C^1$-norm with small Hofer norm.
Ginzburg \cite{Ginzburg:CoisotropicIntersections} later generalized \cite{EkelandHofer_SymplFixedPtThms} to all ambient subcritical Stein manifolds.

Also of relevance for what we will discuss later, \cite{Dragnev_SymplRigidityFixedPoints} extended some of these lower bounds to the case of ``contact-type coisotropic submanifolds'' of $\bR^{2n}$, notion introduced (with the name of ``$k$-contact coisotropic'') by Bolle in \cite{Bolle_ContactTypeCoisotropics_Short,Bolle:ContactTypeCoisotropics} and that we will recall and abstract (i.e.\ in the non-embedded case) below to \textbf{contact pre-symplectic structure}.

We should also mention the somewhat more abundant literature proving bounds for leafwise intersections via Rabinowitz Floer homology introduced by Cieliebak and Frauenfelder in \cite{CieliebakFrauenfelder_FloerHomologyForExactContactEmbeddings}.
This different Floer-type homology theory has been used in
\cite{AlbersFrauenfelder_LeafwiseIntersectionsRabinowitz,AlbersFrauenfelder_InfinitelyManyLeafwiseIntersectionsCotangent,AlbersMcLean_NonDisplaceableContactEmbeddings} to prove existence of leafwise intersection points for contact hypersurfaces in Liouville manifolds, and then later for higher-codimensional contact-type coisotropics  by
\cite{Kang:RabinowitzCoisotropicIntersections}. 
In parallel, \cite{Kang_LeafwiseIntersectionsUnrestrictedCase} extended the codimension-$1$ result to the case of non-exact symplectic manifolds.
The techniques of Rabinowitz Floer homology generally require the coisotropic submanifold to be at least ``stable'', which is a notion generalizing that of contact-type.
(We will use a different approach in this work, so we do not comment on this further.)
We should also mention that \cite{Gurel:LeafwiseCoisotropicIntersections} also generalized some of the results of Albers, Frauenfelder and McLean above to the case of contact-type coisotropics of higher codimension, but with different techniques.

For our purposes, the approach developed by Ziltener in a series of papers is more relevant. 
More precisely, Ziltener considered in \cite{Ziltener:CoisotropicLeafwiseFixedPoints} the class of \textbf{regular} coisotropic submanifolds, i.e.\ those for which the characteristic foliation is by fibers of a smooth fibration (equivalently, the leaf space is a smooth manifold).
For regular coisotropics, Ziltener then proved explicit lower bounds on the number of leafwise intersection points with Hamiltonian displacements, by reducing the problem to intersection of certain associated Lagrangians. 
Quite surprisingly, refining \cite{Ziltener:CoisotropicLeafwiseFixedPoints}, \cite{Ziltener_LeafwiseIntersectionsC0SmallDisplacements} also showed that leafwise intersection points exist for all $C^0$-small Hamiltonian displacements (note: this is more general than Hofer-small displacements) in the general case, i.e.\ \emph{without regularity assumption}.
We also mention that the later work \cite{Ziltener:CoisotropicFloerHomology} contextualizes the approach in \cite{Ziltener:CoisotropicLeafwiseFixedPoints} in terms of the Floer homology group associated to a given regular coisotropic $C$, namely the Lagrangian Floer self intersection group of the \textbf{Lagrangian lift} $L_C$ in the product\footnote{To be precise, this convention for the order of the factor of such product is not the same as Ziltener's one; however, we stick to this in order to be more consistent with the quilted Floer literature, which as we will explain shortly is behind our approach.} of the characteristic leaf space $B:=C/\cF$ (considered equipped with the opposite symplectic form to the one given by symplectic reduction) and the ambient symplectic manifold $M$.
In \cite{Ziltener:CoisotropicFloerHomology} there is moreover a sketch of construction of a \emph{local} Floer homology group associated to a general coisotropic, which provides a formalization of the the strategy \cite{Ziltener_LeafwiseIntersectionsC0SmallDisplacements}.

\cite{GinzburgGurel:FragilityPersistenceLeafwiseIntersections} later gave examples showing that general lower bounds on the number of leafwise intersection points cannot hold for \emph{all} coisotropic submanifolds. In other words, unlike the Lagrangian case, some geometric assumption on the characteristic foliation of the coisotropic or restrictions on the allowed Hamiltonian displacements is needed in order to force existence of leafwise points.

We also point out that the question of existence of leafwise intersection points is deeply related to quantitative bounds on the minimal leafwise-displacement energy. Many of the cited works (as well as many others not mentioned above, e.g.\ \cite{Usher_BoundaryDepth}), also studied this quantity. 
In this paper, we are not directly concerned with displacement energy.

\bigskip

In this paper we build on the work of Ziltener \cite{Ziltener:CoisotropicLeafwiseFixedPoints,Ziltener_LeafwiseIntersectionsC0SmallDisplacements,Ziltener:CoisotropicFloerHomology} and consider the case of regular coisotropics. 
The overall aim is to study a generalization of leafwise intersection points that we call below ``leafwise intersection cycles''.
We do so by taking the perspective of Lagrangian correspondences \cite{Weinstein:SymplecticCategories} and their quilted Floer homology groups introduced by Wehrheim and Woodward in \cite{WehrheimWoodward:QuiltedFloerCohomology,WehrheimWoodward:FunctorialityLagrangianCorrespondences,WehrheimWoodward_PseudoholomorphicQuilts} and further studied in e.g.\ \cite{WehrheimWoodward:GeometricCompositionCorrespondences,LekiliLipyanskiy_GeometricCompositionQuilted,LekiliLipyanskiy_GeometricCompositionQuilted_Corrigendum,WehrheimWoodward_QuiltedFloerCohomology_Corrigendum,WehrheimWoodward:FiberedDehnTwist,MauWehrheimWoodward_AinftyFunctorsForLagrCorresp,BottmanWehrheim_Ainfty2Categories}. 

We start by very briefly presenting a general class of generalized Lagrangian correspondences whose quilted Floer groups are deeply related to the generalization of leafwise intersections which we seek to study. 
We will afterwards describe separately the concrete consequences that make for the main results of this paper.

\smallskip

We always work on a symplectic manifold $(M,\Omega)$, that will either be closed or convex at infinity, depending on the situation at hand.
In it, we will then consider pairs $(C_{1,i})_{i\in \bZk}$ and $(C_{2,i})_{i\in \bZk}$ of \textbf{cycles} of coisotropic submanifolds, indexed by the quotient $\bZk$ of $\bZ$ over the sub-ring $k\bZ$ for some natural number $k\geq 1$. We also consider cycles $(\phi_i)_{i\in \bZk}$ of Hamiltonian diffeomorphisms of $M$.
In fact, we will also want to deal with situations where the \emph{leaf spaces of the coisotropics $C_{1,i}$ and $C_{2,i}$ are not necessarily the same, nor even canonically isomorphic}. 
This is one of the first qualitative differences with respect to the work of Ziltener, and in order to do so we leverage the Lagrangian correspondences point of view in order to ``pass from one leaf space to another''.
Namely, for all $i\in \bZ_k$, we fix a cycle $(\uL_{i})_{i\in \bZ}$, where each $\uL_{i}$ is a generalized Lagrangian correspondence from the leaf space $B_{1,i}$ of $C_{1,i}$ to the one\footnote{
Note that $B_{2,i}$ can be naturally identified with the leaf space of $C_{2,i}$ exactly via $\phi_i^{-1}$. This will be used throughout the text (and has already been extensively used by Ziltener).} $B_{2,i}$ of $\phi_i^{-1}(C_{2,i})$.

We will then look at the quilted Floer groups of the following type: 
\begingroup
\makeatletter
\let\veqno\leqno
\makeatother
\begin{equation}
\label{eqn:general_quilted_floer_complexes}
\tag{Complex}
    CF_*^{\quilted}(L_{C_{1,1}}^t,\uL_{1},L_{\phi_1^{-1}(C_{2,1})},\ldots, L_{C_{1,k}}^t,\uL_{k},L_{\phi_k^{-1}(C_{2,k})}) \, .
\end{equation}
\endgroup
(Recall that the notation $L_C$ for a given coisotropic $C$ denotes its natural Lagrangian lift inside the product of the leaf space $B$ with opposite symplectic form and of the ambient symplectic manifold $M$.)
There are of course several subtleties behind the well-definedness of these chain complexes, that we will discuss in later sections for the situations of interest for us.
We will however mention straight away that their interest lies in the following property:
\begingroup
\makeatletter
\let\veqno\leqno
\makeatother
\begin{equation}
    \label{eqn:generators}
    \tag{Generators}
    \begin{aligned}
    & \text{Under the right non-degeneracy assumptions, the generators of \eqref{eqn:general_quilted_floer_complexes}} \\ 
    & \text{are in correspondence with ``shifted leafwise intersection cycles''.}    
    \end{aligned}
\end{equation}
\endgroup
Here, by \textbf{shifted leafwise intersection cycles} we mean cycles of points $(x_i)_{i\in \bZk}$ where
\[
    x_i \in C_{1,i}\cap \phi_{i-1}^{-1}(C_{2,i-1}) \;
    \text{ and }
    (\pi_{1,i}(x_i),\pi_{2,i}(x_{i+1}))\in \uL_i \, ,
\]
with $\pi_{1,i}\colon C_{1,i}\to B_{1,i}$ and $\pi_{2,i}\colon \phi_{i}^{-1}(C_{2,i})\to B_{2,i}$ being the projections onto the respective leaf spaces.
Note that,  when $k=1$, this of course includes the case of leafwise intersection points of a single regular coisotropic with a Hamiltonian displacement of itself, and of honest interesection points of Lagrangians in the Lagrangian case.
The case $k>1$ seems to be new, at least to the authors' knowledge, even in the Lagrangian setup.

We now describe the main results of the paper, which all go under the umbrella of the above quilted Floer groups, in more detail.

\subsection{Lower bounds on leafwise intersection cycles}
\label{sec:intro_leafwise_intersection_cycles}

The first object of our study are \textbf{leafwise intersection cycles}.
By these we simply mean shifted leafwise intersection cycles as defined above, in the case where $C_{1,i}=C_{2,i}$ and where the generalized Lagrangian correspondences are taken to be empty\footnote{For this to make sense, we must implicitly identify the leaf space of $\phi_i^{-1}(C_{2,i})$ with that of $C_{2,i}$ via $\phi_i^{-1}$, as mentioned in the previous footnote. Equivalently, the generalized Lagrangian correspondence can be taken to be the graph of the canonical identification of such leaf spaces.}.
In this case, we will denote the quilted Floer groups in \eqref{eqn:general_quilted_floer_complexes} by $\HF_{\mathrm{LIC}}(\bfC;\mathbb K)$, where $\bfC=(C_i)_{i\in I}$, and by $\LIC(\bfC)$ the set of leafwise intersection cycles of $\bfC$.

    We can compute $\HF_{\mathrm{LIC}}(\bfC;\mathbb K)$ when all the $C_i$ are (Hamiltonian perturbations of) the same regular coisotropic $C$ and moreover $C$ is a spherically fiber coisotropic. The latter condition means that the characteristic leafs are isotropic spheres. Spherically fiber coisotropic were studied previously in, for example \cite{perutz} and \cite{WehrheimWoodward:FiberedDehnTwist}. In fact our computation relies on the following result we prove along the way in this paper.

\begin{theoremintro}[Categorical Gysin triangle]\label{mainthm: cat gysin}
Let $Y\subset M$ be a spherically fibered coisotropic over base $B$ that is monotone with minimal Maslov index $\geq k+2$. Then there is an
exact triangle in the derived Fukaya category $\operatorname{Fuk}^\#(B,B)$ of generalized Lagrangian correspondences from $B$ to $B$:
\begin{equation}\label{eq:cat}
 \emptyset[-k-1]\xrightarrow{e}\emptyset
 \xrightarrow{c}\mathbb{Y}\longrightarrow\emptyset[-k],
\end{equation}
where $\emptyset$ is the empty correspondence. $\mathbb{Y}=L_Y\#L_Y^t$ is a generalized Lagrangian correspondence with $L_Y$ the Lagrangian lift of $Y$. $e\in \operatorname{hom}^0(\emptyset[-k-1],\emptyset)=\CF^{k+1}(id_B)$ is the Euler cycle of $Y$.
\end{theoremintro}
The Floer theoretic Gysin sequence was proved by \cite{perutz}. This categorical version was a conjecture \cite[Conjecture 1.16]{perutz}. The following computation of $\HF_{\mathrm{LIC}}$ can be obtained from this exact triangle by taking 
\begin{align*}
    \Hom(-,\underbrace{\mathbb{Y}\#\dots\#\mathbb{Y}}_{r})
\end{align*}
 and observing that the map induces by the Euler cycle $e$ is $0$ unless $r=0$, in which case the induced map is the Floer theoretic Euler map in the Floer theoretic Gysin sequence.

\begin{theoremintro}
\label{mainthm:lic-spherical}
For a coisotropic $C$ satisfying the above hypothesis,
let $\bfC=(\phi_1(C),\ldots,\phi_k(C))$, where the $\phi_i$ are
Hamiltonian diffeomorphisms of $M$. Then
\[
  \dim_{\mathbb K}\HF_{\mathrm{LIC}}(\bfC;\mathbb K)
  =2^k\dim_{\mathbb K}\ker m_{e_C}.
\]
If all leafwise intersection cycles of $\bfC$ are non-degenerate, then
\[
  \#\LIC(\bfC)\ \geq\ 2^k\dim_{\mathbb K}\ker m_{e_C}.
\]
\end{theoremintro}

\subsection{Translated cycles of pre-symplectic Hamiltonian diffeomorphisms}
\label{sec:intro_translated_cycles_presymplectic}

In this section, we derive some consequence of the previously stated results for ``translated points and cycles'' of contactomorphisms.
In fact, as our techniques do not depend on the codimension of the coisotropic, they apply to the more general setting of ``Hamiltonian diffeomorphisms on contact pre-symplectic manifolds'', which we now briefly describe.

Recall that a \textbf{pre-symplectic manifold} is a smooth (closed) manifold $C^{2k+h}$ equipped with a closed $2$-form $\omega$ of constant rank $k$, i.e.\ $\omega^k\neq 0$ and $\omega^{k+1}=0$.
The \textbf{characteristic foliation} is the regular corank $h$ foliation $\cF=\ker\omega$ on $C$.
Recall that by Gotay's theorem \cite{Gotay_CoisotropicImbeddings} pre-symplectic structures correspond exactly to the structure induced on coisotropic submanifolds of symplectic manifolds by the restriction of the ambient symplectic form.
In analogy with the coisotropic case, we will say that the pre-symplectic $C$ is \textbf{regular} if the canonical projection $C \to C/\cF$ on the leaf space is a smooth fiber bundle (i.e.\ $C/\cF$ is a smooth manifold).

Analogously to the notion of ``contact coisotropic'' from \cite{Bolle:ContactTypeCoisotropics}, we then say that a pre-symplectic manifold is \textbf{contact} if there are $\alpha_1,\ldots,\alpha_h\in\Omega^1(C)$ such that $\alpha_1\wedge \ldots\wedge \alpha_h\wedge \omega^k>0$ and $\omega=\d\alpha_1=\ldots=\d\alpha_h$.

Given a smooth (potentially time-dependent) function $H$ on such contact pre-symplectic manifold $(C,\omega,\alpha_1,\ldots,\alpha_h)$, we prove that it determines uniquely a vector field $X_H$ on $C$ whose flow we call \textbf{Hamiltonian isotopy generated by $H$}, in a way that extends the well-known situation of a strict contact manifold $(C,\omega=\d\alpha,\alpha)$.
\textbf{Hamiltonian diffeomorphisms} are then the time-$1$ maps of such Hamiltonian isotopies.

For these, we then introduce the notion of \textbf{translated points and cycles}, and of their \textbf{non-degeneracy}, in a way that generalizes those of/for, respectively, translated points \cite{Sandon_TranslatedPointsContactEuclideanSpace} and (flat) translated chains \cite{FraserSandonZhang_ContactNonSqueezing,MazzucchelliSandon_FlatTranslatedChains} of contact isotopies.
(Recall that, in the contact case, contact isotopies are always generated by a time-dependent contact Hamiltonian.) 
In fact, our notion of translated cycle strictly includes that of translated point, which corresponds to the case where the cycle has ``length $1$''.

A Hamiltonian diffeomorphism, resp.\ a cycle of Hamiltonian diffeomorphisms, is then called \textbf{non-degenerate} if all its translated points, resp.\ translated cycles, are non-degenerate.
While we will describe these notions in detail in later sections (see \zcref{sec:translated_points_cycles_contact_presympl}), let us at least mention that, roughly speaking, translated points of a Hamiltonian diffeomorphism $\phi$ are points $p$ of $C$ such that $\phi(p)$ is in the same characteristic leaf of $p$ and certain ``stretching factors'' vanish at the point $p$. (In the strict contact case, this latter condition is equivalent to the vanishing at the point $p$ of the conformal factor of $\phi$, i.e.\ of the function $g$ such that $\phi^*\alpha = e^g \alpha$.)

Our methods lead us to the following result.

\begin{theoremintro}
    \label{thm:intro_translated_cycles_presympl_hamiltonians}
    Let $(C,\omega,\alpha_1,\ldots,\alpha_h)$ be a contact pre-symplectic manifold. 
    Then, the following holds.
    \begin{enumerate}
        \item\label{item:thm_intro_translated_cycles_presympl_hamiltonians__regular_case} Assume that $C$ is regular and that it embeds as a  coisotropic in a closed symplectic manifold $(W,\Omega)$. 
        Then, the number of translated cycles of a non-degenerate cycle of Hamiltonian diffeomorphisms $(\phi_i)_{i\in \bZ/k\bZ}$ is lower bounded by the rank of the quilted Floer homology group $HF_*(L_C^t,L_C,\ldots,L_C^t,L_C)$ where the pair $(L_C^t,L_C)$ is repeated $k$ times. 

        \item\label{it:weakly-exact-translated-cycles}
In the setting of \zcref{item:thm_intro_translated_cycles_presympl_hamiltonians__regular_case}, if $C$ is weakly exact
then  the number of translated cycles of length $k\geq 1$ of a non-degenerate
cycle $(\varphi_i)_{i\in\mathbb Z/k\mathbb Z}$ of Hamiltonian
diffeomorphisms of $C$ is at least
\[
  b\bigl(C\times (T^h)^{k-1}\bigr)=2^{h(k-1)}b(C),
\]
where $b(X)$ denotes the total Betti number of $X$.
        \item\label{item:thm_intro_translated_cycles_presympl_hamiltonians__C0-small_case} 
        If a Hamiltonian isotopy $(\psi^t_H)_{t\in[0,1]}$ remains sufficiently $C^0$-near to $\Id$ in the diffeomorphism group of $C$ and the Hamiltonian diffeomorphism $\phi:=\psi_{H}^1$ is non-degenerate, then the number of translated points of $\phi$ is bounded below by the rank of the singular homology $H_*(C)$ of $C$. 
    \end{enumerate}
\end{theoremintro}

We point out that the above is new already in the case of translated points, i.e.\ cycles of length $1$. 
To the knowledge of the authors, this seems to be the first rigidity result for Hamiltonian-type diffeomorphisms on manifolds that are not symplectic nor contact (even though still of ``symplectic/contact nature'').

    It should also be noted that in \zcref{item:thm_intro_translated_cycles_presympl_hamiltonians__regular_case} the lower bounds on translated points and cycles hold for the fibration-like characteristic foliation of the presymplectic structure, whereas in the cited works \cite{Sandon_TranslatedPointsContactEuclideanSpace,FraserSandonZhang_ContactNonSqueezing,MazzucchelliSandon_FlatTranslatedChains} the focus is also in finding bounds that are shared for all contact forms defining the given contact structure.
    The bounds in \zcref{item:thm_intro_translated_cycles_presympl_hamiltonians__C0-small_case} do not rely on regularity anymore, but of course hold only for $C^0$-small pre-symplectic Hamiltonian isotopies.
    As the focus of the current paper is the regular case, we don't pursue here the study of what type of ``conformal structure'' the contact pre-symplectic structure define, analogously to contact structures defined by contact forms; we expect however that the bound in \zcref{item:thm_intro_translated_cycles_presympl_hamiltonians__C0-small_case} should be shared by all contact pre-symplectic structure in any such natural equivalence class.

The strategy of the proof of \zcref{thm:intro_translated_cycles_presympl_hamiltonians} is as follows.
We prove that the involved pre-symplectic Hamiltonian diffeomorphisms by design can be lifted as symplectic Hamiltonian diffeomorphisms to a symplectic manifold, the ``symplectization'' of the contact pre-symplectic manifold, in which the latter naturally embeds as a (contact) coisotropic. 
Translated cycles and points then correspond to leafwise intersections and cycles of the coisotropic lift and its Hamiltonian displacement, so we can deduce the result directly from Property \eqref{eqn:generators}.

\medskip

We also obtain a more explicit lower bound in the codimension $1$ case via \zcref{mainthm:lic-spherical}.
Namely, using the same strategy as for \zcref{thm:intro_translated_cycles_presympl_hamiltonians} but additionally relying on Theorem \ref{mainthm:lic-spherical}, we get a more explicit lower bound on translated cycles in the contact case, which just correspond to \textbf{flat translated chains} of contactomorphisms as introduced by \cite{MazzucchelliSandon_FlatTranslatedChains}. 

\begin{theoremintro}\label{thm:main}
Let $Y$ be a strict contact manifold, with contact form that is regular. 
We moreover assume that the Lagrangian lift $L_Y\subset B^-\times \mathcal{S}Y$, where $\cS Y$ is the symplectization of $Y$, satisfies the monotonicity and Maslov index constraints as in \zcref{mainthm: cat gysin}.
Let $\phib=(\phi_0,\ldots,\phi_{k-1})$ be a sequence
of contactomorphisms on $Y$ contact isotopic to the identity. If its flat
translated chains with respect to the regular contact form are nondegenerate, then the cardinality $\#\FTC(\phib)$ of the set of flat translated chains satisfies
\begin{equation}\label{eq:mainbound}
 \#\FTC(\phib)\ \geq\ 2^k\dim\ker(m_e).
\end{equation}
with respect to this contact form.
\end{theoremintro}

This theorem follows immediately from Theorem \ref{mainthm:lic-spherical} after the problem of curves escaping to the negative infinity in $\mathcal{S}Y$ is being dealt with. This uses index-positive
symplectization arguments of Uebele~\cite{Uebele_PeriodicReebFlows} and
Bae--Kang--Kim \cite{BaeKangKim}. 
The latter identify $N_B\geq2$ with the relevant
Reeb-index condition for a prequantization bundle.

\subsection{A category of regular coisotropics}
\label{sec:regular_coisotropic_category}

Let us start by recalling the \textbf{Weinstein--Floer $2$-category} $\operatorname{Floer}^{\#}$, abbreviated
$\operatorname{Fl}^{\#}$, from \cite[Definition~8.3]{WW10a}.
(As it will be clear in a moment, our conventions differ slightly from \cite{WW10a}, as follows: we reverse the $2$-morphisms in each hom-category;
we also allow empty strings as in \cite[Remark~8.8(a)]{WW10a}.)
For this, fix a field $\mathbf{k}$ of characteristic two and a monotonicity
constant $\tau\geq 0$.

An \textbf{object} of $\operatorname{Fl}^{\#}$ is a symplectic manifold $(X,\omega_X)$ with
$[\omega_X]=\tau c_1(TX)$ and $w_2(TX)=0$, equipped with a cohomology
class $b_X\in H^2(X;\mathbb{Z}/2)$. 
We require compactness of $X$ when $\tau>0$
and the bounded geometry assumptions of \cite[Section~3]{WW10a} when
$\tau=0$. We moreover write $X^-$ for $(X,-\omega_X)$.

For objects $X,Y$, the associated \textbf{hom-category} in $\operatorname{Fl}^{\#}$ is
\[
  \operatorname{Hom}_{\operatorname{Fl}^{\#}}(X,Y)
  :=\operatorname{Don}^{\#}(X,Y)^{\mathrm{op}},
\]
where $\operatorname{Don}^{\#}(X,Y)$ is the ungraded category of generalized
Lagrangian correspondences of \cite[Definition~6.1]{WW10a}, with empty strings
allowed. Its objects, the $1$-morphisms from $X$ to $Y$, are strings of Lagrangian correspondences
\[
  S=(S_1,\ldots,S_r),\qquad
  X_0=X,\quad X_r=Y,\qquad
  S_k\subset X_{k-1}^-\times X_k .
\]
The intermediate manifolds satisfy certain monotonicity assumptions, namely \textup{(M1--2)} of
\cite[Section~3]{WW10a} with respect to the same constant $\tau$. 
Each $S_k$ is compact,
oriented and monotone with constant $\tau$, has minimal Maslov number
at least three, and carries a compatible relative spin structure.
The image of $\pi_1(S_k)$ in $\pi_1(X_{k-1}^-\times X_k)$ must be torsion.
The transpose is $S^t=(S_r^t,\ldots,S_1^t)$, where
$S_k^t=\{(y,x)\mid (x,y)\in S_k\}$.

For $1$-morphisms $S,T\colon X\to Y$, the \textbf{$2$-morphisms}
$S\Rightarrow T$ are the classes in
\[
  \operatorname{Hom}_{\operatorname{Fl}^{\#}(X,Y)}(S,T)
  = HF(S^t,T).
\]
Here $HF$ denotes quilted Floer cohomology over $\mathbf{k}$.
We read its entries cyclically, starting with the transpose of the
source. Thus the quilt runs from $Y$ to $X$ along $S^t$ and back to
$Y$ along $T$.

Lastly, for $a\colon S\Rightarrow T$ and $b\colon T\Rightarrow U$, the \textbf{vertical composition} is given by
\[
  \mu^2_{\operatorname{Fl}^{\#}}(a,b)
  \in\operatorname{Hom}_{\operatorname{Fl}^{\#}(X,Y)}(S,U) \, .
\]
The quilted pair
of pants defines this product, and the quilted cap defines the identity
$2$-morphism $1_S$ \cite[Definition~6.1 and Remark~6.3]{WW10a}.
\textbf{Horizontal composition $\#$} concatenates strings from left to right
and acts on Floer classes by the quilted composition functor of
\cite[Definition~6.5]{WW10a}. The diagonal $\Delta_X$ is a \textbf{weak unit},
and the empty string $\emptyset_X$ is a \textbf{strict unit}.

\medskip

We are now ready to introduce the new category of regular coisotropics.

\begin{definition}\label{def:cois-lax-slice}
Let $M$ be an object of $\operatorname{Fl}^{\#}$. The \textbf{category
$\operatorname{Cois}(M)$ of regular coisotropics of $M$} is defined as follows. 
Its \textbf{objects} are the regular coisotropics
$C_i\subset M$ whose leaf spaces $B_i$
belong to $\operatorname{Fl}^{\#}$ and whose Lagrangian lifts
\[
  L_{C_i}=\{(\pi_i(p),p)\mid p\in C_i\}\subset B_i^-\times M
\]
are admissible. Here $\pi_i\colon C_i\to B_i$ is the quotient map.
In particular, $L_{C_i}\colon B_i\to M$ and $L_{C_i}^t\colon M\to B_i$.

A \textbf{morphism} $C_i\to C_j$ is a pair $(\underline L,\gamma)$, where
$\underline L\colon B_i\to B_j$ is a generalized Lagrangian
correspondence in $\operatorname{Fl}^{\#}$ and
\[
  \gamma\in
  \operatorname{Hom}_{\operatorname{Fl}^{\#}(B_i,M)}
       (L_{C_i},\underline L\# L_{C_j})
  = HF(L_{C_i}^t,\underline L,L_{C_j}).
\]
The \textbf{identity} of $C_i$ is $(\emptyset_{B_i},1_{L_{C_i}})$. For
$(\underline L,\gamma)\colon C_1\to C_2$ and
$(\underline K,\delta)\colon C_2\to C_3$, the \textbf{composition} is 
\[
  (\underline K,\delta)\circ(\underline L,\gamma)
  =\bigl(\underline L\#\underline K,\,
    \mu^2_{\operatorname{Fl}^{\#}}(\gamma,1_{\underline L}\#\delta)\bigr),
\]
where recall that $\mu^2_{\operatorname{Fl}^{\#}}(\gamma,1_{\underline L}\#\delta)$ is explicitly the composite
\[
  L_{C_1}\overset{\gamma}{\Longrightarrow}\underline L\# L_{C_2}
  \overset{1_{\underline L}\#\delta}{\Longrightarrow}
  \underline L\#\underline K\# L_{C_3}.
\]
\end{definition}

Associativity and the unit laws follow from functoriality of horizontal
composition and the corresponding laws for vertical composition.
Thus, as a set,
\[
  \operatorname{Hom}_{\operatorname{Cois}(M)}(C_i,C_j)
  =\coprod_{\underline L\colon B_i\to B_j}
     HF(L_{C_i}^t,\underline L,L_{C_j}).
\]
Note that there is a natural \textbf{forgetful functor} $\Cois(M)\to \operatorname{Fl}^{\#}$ sending $C_i$ to $B_i$ and
$(\underline L,\gamma)$ to $\underline L$.

For a single correspondence $L\subset B_i^-\times B_j$, the unperturbed
generators, when transverse, are points $p\in C_i\cap C_j$ for which
$(\pi_i(p),\pi_j(p))\in L$. For a string one also records the
intermediate points satisfying the seam conditions. Restricting to
Lagrangians with base a point and to empty base strings recovers the
Donaldson--Fukaya category (in our convention, opposite to that of
\cite[Definition~3.4]{WW10a}).

\begin{remark}\label{rem:cois-action}
The category $\operatorname{Cois}(M)$ admits a natural $2$-categorical
enhancement, mirroring the one of $\operatorname{Fl}^{\#}$. (This will be explained in detail in \zcref{sec:2-category_CoisM}.) 
\end{remark}

Besides the fact that they are deeply related to shifted leafwise intersections, another natural reason to consider $\Cois(M)$ is that results such as the exact triangles in quilted Floer homology resulting from the fibered Dehn twist detailed in \cite{WehrheimWoodward:FiberedDehnTwist}  naturally give exact sequences in $\Cois(M)$ (after choosing a third regular coisotropic as a test object).
One can also obtain long exact sequences from a new construction, that we call ``(regular) coisotropic surgery'', generalizing the Lagrangian surgery from  \cite{Polterovich_LagrangianSurgery}.

\begin{theoremintro}
    \label{thm:intro_coisotropic_surgery}
    Let $(M,\omega)$ be a symplectic manifold, $C$ and $C'$ be fibered coisotropics, and $\pi\colon C \to\cL_C$ and $\pi'\colon C' \to \cL_{C'}$ the natural projections onto their leaf spaces $\cL_C$ and $\cL_{C'}$.
    Assume moreover that $C$ and $C'$ intersect transversely along $N=C\pitchfork C'$, with trivial normal bundle in both $C$ and $C'$, and so that $\pi\vert_N \colon N \to \cL_{C}$ is a fibration and $\pi'\vert_N\colon N \to \cL_{C'}$ is an embedding.

    \noindent
    Then, 
    $C'_N:=(\pi')^{-1}(\pi'(N))$ is a smooth regular coisotropic, with leaf space coinciding canonically with $\cL_C$.
    Moreover,
    there is a coisotropic, that we call \textbf{the surgery of $C$ along $C'$} and denote by $\cS_{C'}(C)$, which is regular and fibering canonically over $\cL_C$, 
    and which coincides with $C\sqcup C'_N$ away from a small neighborhood of $N$ in $M$.
    Lastly, for any regular coisotropic $K$ fibered over $\cL_{K}$ and any generalized Lagrangian correspondence $\underline{P}\subset \cL_{C}^-\times \cL_{K}$ there are long exact sequences in homology as follows:
    \begin{align*}
        & \ldots \to HF(L_C^t,\underline P, L_K) \to HF(L_{\cS_{C'}(C)}^t,\underline P , L_K) \to HF(L_{C'_N},\underline P , L_K) \xrightarrow{([N],-,-)} HF(L_C^t,\underline P , L_K) \to \ldots \\
        & \ldots \to HF(L_K^t,\underline P , L_C) \to HF(L_K^t,\underline P , L_{\cS_{C'}(C)}) \to HF(L_K^t,\underline P , L_{C'_N}) \xrightarrow{[(-,-,N)]} HF(L_K^t,\underline{P}, L_C) \to \ldots 
        \end{align*}
    where the maps we denoted by $([N],-,-)$ (resp. $(-,-,[N])$) we mean counting quilted cylinders with a puncture on the first (resp. third) seam asymptotic to a representative of $[N]\in HF(L_C^t,L_{C'_N})$
\end{theoremintro}

\begin{remark}
    \label{rmk:surgery_intro}
    In the long exact sequences above, the Lagrangian lift $L_{C_N'}\subset \cL_C^-\times M$ can be substituted with the generalized Lagrangian correspondence $(L_{C,C'},L_C')$ from $\cL_{C}$ to $M$, where $L_C'\subset \cL_{C'}^-\times M$ is the lift of $C'$ and $L_{C,C'}$ is the \textbf{canonical Lagrangian correspondence associated to $(C,C')$}, as introduced in \cite[Theorem 3.12]{Qin_ShiftedSymplectic} in the shifted setup (c.f.\ \zcref{lem:canonical_correspondence_is_immersed_lagrangian} for a self-contained introduction of it in our setup).
\end{remark}

The proof of \zcref{thm:intro_coisotropic_surgery} goes as follows. 
The construction of the surgered regular coisotropic $\cS_{C'}(C)$ is explicit and essentially boils down to first proving a normal neighborhood along the intersection $N$ of the two regular coisotropics $C$ and $C'$ and then performing a parametric Lagrangian surgery in a split product situation.
The existence of the long exact sequences follow from the main result of the work  \cite{ChenWu_LagrangianCleanSurgery} by Chen and Wu, who prove that clean Lagrangian surgery give long exact sequences in Donaldson-Fukaya category, together with the fact that the lift of the surgered coisotropic $\cS_{C'}(C)$ can be interpreted as the Lagrangian clean surgery of the lifts of $C$ and of $C_N'$.

\begin{remark}
    \label{rmk:coisotropic_surgery_depends_on_smaller_coisotropic}
    As it will be clear from the proof in \zcref{sec:surgery_regular_coisotropics}, the surgery construction above in fact only depends on $C_N'$, and not on the whole $C'$.
    Moreover, $C_N'$ turns out to be itself a coisotropic, fibered over $\cL_{C}$ in a natural way.
    In other words, the above construction in the general case is reduced to the case where the two involved coisotropics fiber over the same leaf space (or, more precisely, over canonically diffeomorphic leaf spaces).
\end{remark}

\addcontentsline{toc}{subsection}{Acknowledgments}
\paragraph{Acknowledgments.}
The authors are grateful to Timothy Perutz, for helpful discussions concerning the symplectic Gysin sequence; 
to Yingdi Qin, for explaining them \cite[Theorem 3.12]{Qin_ShiftedSymplectic} about the existence of the ``canonical'' (shifted) immersed Lagrangian correspondence (from which we extracted \zcref{lem:canonical_correspondence_is_immersed_lagrangian} in the unshifted case);
to Kathrin Wehrheim, for their interest in this work and useful discussions during Poisson 2026 in Leuven; 
and to Zhengyi Zhou, for useful discussions and feedback on a preliminary version of the paper.

FG benefits from the support of the ANR grant SiSyFo
\href{https://doi.org/10.67599/ANR-25-ERCS-0010}{(ANR-25-ERCS-0010)}.
SZ is grateful to the Laboratoire de Mathématiques Jean Leray for their hospitality during his visit in May 2026, occasion in which this work has been started.

\addcontentsline{toc}{subsection}{AI disclosure}
\paragraph{AI disclosure.}
The only mathematical input from LLMs, and more specifically ChatGPT, was the suggestion of the symplectic Gysin sequence due to Perutz as a possible tool to obtain explicit computations of the Lagrangian Floer cohomology groups detecting the leafwise instersection cycles.

The authors also used ChatGPT for minor text editing and to draw all the figures.

\section{A Floer homology for leafwise intersection cycles}
\label{sec:floer_homology_leafwise_intersection_cycles}

\subsection{Quilted Floer homology}
\label{sec:quilted_floer_homology}

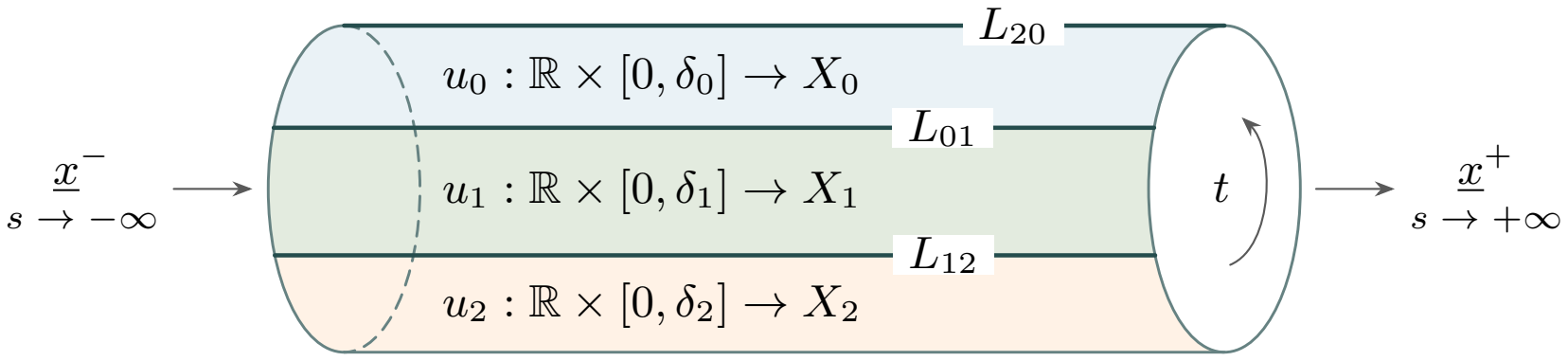
\begin{figure}[htbp]
\centering
\begin{tikzpicture}[font=\small,line cap=round,line join=round,
  rim/.style={draw=seam!70,line width=.55pt},
  seamline/.style={draw=seam,line width=.85pt},
  arrow/.style={draw=black!65,thin,-{Stealth[length=4pt]}}]
 \def\axial{6.15}
 \def\rimh{.53}
 \def\rimv{1.14}
 \foreach \lo/\hi/\shadecolor in {90/158/base,158/204/total,204/270/orange!10}{
   \fill[\shadecolor] ({\rimh*cos(\lo)},{\rimv*sin(\lo)}) -- ++(\axial,0)
     arc[start angle=\lo,end angle=\hi,x radius=\rimh,y radius=\rimv] -- ++(-\axial,0)
     arc[start angle=\hi,end angle=\lo,x radius=\rimh,y radius=\rimv] -- cycle;
 }
 \draw[rim] (0,-\rimv) -- (\axial,-\rimv);
 \draw[rim,densely dashed] (0,\rimv)
   arc[start angle=90,end angle=-90,x radius=\rimh,y radius=\rimv];
 \draw[rim] (0,\rimv) arc[start angle=90,end angle=270,x radius=\rimh,y radius=\rimv];
 \draw[rim] (\axial,0) ellipse[x radius=\rimh,y radius=\rimv];
 \foreach \angle/\labeltext in {90/L_{20},158/L_{01},204/L_{12}}{
   \draw[seamline] ({\rimh*cos(\angle)},{\rimv*sin(\angle)}) -- ++(\axial,0)
      node[pos=.76,fill=white,inner xsep=3pt,inner ysep=.3pt] {$\labeltext$};
 }
 \foreach \patch/\height in {0/.78,1/-.015,2/-.81}
   \node at (2.15,\height) {$u_{\patch}:\mathbb R\times[0,\delta_{\patch}]\to X_{\patch}$};
 \draw[arrow] (-1.19,0) -- (-.64,0);
 \node[anchor=east,align=center] at (-1.17,0)
    {$\underline{x}^-$\\[-2pt]\scriptsize $s\to-\infty$};
 \draw[arrow] (6.79,0) -- (7.34,0);
 \node[anchor=west,align=center] at (7.32,0)
    {$\underline{x}^+$\\[-2pt]\scriptsize $s\to+\infty$};
 \draw[arrow] (6.19,-.53) .. controls (6.50,-.40) and (6.50,.28) .. (6.27,.50);
 \node at (6.13,.01) {$t$};
\end{tikzpicture}
\caption{A three-patch quilted cylinder. Following the periodic coordinate
$t$ crosses $L_{01}$, $L_{12}$, and then $L_{20}$ back to $X_0$.
Each rigid quilt from $\underline{x}^-$ to $\underline{x}^+$ contributes
$\NovikovT^{\mathcal A(\underline u)}\underline{x}^+$ to $\partial\underline{x}^-$.}
\label{fig:quilted-cylinder}
\end{figure}

\begin{definition}[Quilted Floer homology {\cite[\S5.2]{WehrheimWoodward:QuiltedFloerCohomology}}]
Let $\underline L=(L_{j,j+1}\subset X_j^-\times X_{j+1})_{j\in\mathbb Z/m}$
be a cyclic sequence of Lagrangian correspondences with $m\ge1$, satisfying the
hypotheses below. Fix a \emph{width vector}
$\underline{\delta}=(\delta_0,\ldots,\delta_{m-1})$ with every $\delta_j>0$,
so that the $X_j$-patch of the quilted cylinder has strip coordinates
$(s,t)\in\mathbb R\times[0,\delta_j]$.
Choose regular Floer data $(H_{j,t},J_{j,t})$ with nondegenerate chords. The
$\Lambda_R$-module $\CF(\underline L;\underline{\delta})$ is freely
generated by tuples of Hamiltonian chords $\underline{x}=(x_j)$ satisfying
\[
 x_j:[0,\delta_j]\to X_j,\qquad
 \dot x_j=X_{H_{j,t}}(x_j),\qquad
 (x_j(\delta_j),x_{j+1}(0))\in L_{j,j+1}.
\]
The differential $\partial\underline{x}^-$ counts finite-energy index-one
quilts $\underline u=(u_j)$ modulo simultaneous $s$-translation
(Figure~\ref{fig:quilted-cylinder}). Each quilt
with asymptotic limits $\underline{x}^{\pm}$ as $s\to\pm\infty$ contributes
$\NovikovT^{\mathcal A(\underline u)}\underline{x}^+$, where $\mathcal A$ is the topological energy,
namely the coupling area with respect to the chosen end normalizations. Its patches satisfy
\[
 \partial_s u_j+J_{j,t}(u_j)(\partial_t u_j-X_{H_{j,t}}(u_j))=0,\qquad
 (u_j(s,\delta_j),u_{j+1}(s,0))\in L_{j,j+1}.
\]
In the uncurved setting, the ends of the one-dimensional moduli spaces yield $\partial^2=0$.
We write $\HF^*(\underline L;\underline{\delta})
=H^*(\CF(\underline L;\underline{\delta}),\partial)$ in cohomological
grading and $\HF_*$ in Perutz's homological grading. The widths determine
the strip domains and must agree at glued ends; since continuation
through positive widths induces isomorphisms on homology, we suppress
$\underline{\delta}$ when the widths are understood \cite[Prop.~5.3.2]{WehrheimWoodward:QuiltedFloerCohomology}.
\end{definition}

\begin{definition}[Admissibility {\cite[Defs.~4.3--4.4]{MauWehrheimWoodward_AinftyFunctorsForLagrCorresp}}]
A Lagrangian correspondence $K\subset X_0^-\times X_1$ is
\emph{admissible} if it is compact and oriented, every disc $u$ with boundary on $K$
has area $\int_D u^*((-\omega_0)\oplus\omega_1)=\tau\mu_K(u)$,
and every element of the image of $\pi_1(K)$ in $\pi_1(X_0\times X_1)$
has finite order at every base point. In addition, its minimal Maslov
number satisfies $N_K\geq 3$, or equal to two with vanishing count
of Maslov-two discs through a generic point of $K$ (in $R$). We write $N_K=\infty$ when $K$ bounds no discs. A sequence of Lagrangian correspondences is admissible if each of its correspondences is admissible with the same monotonicity constant.
\end{definition}

\subsection{Leafwise intersections and cycles}
\label{sec:leafwise_intersection_cycles}

Let $(M,\omega)$ be a closed symplectic manifold, and let
$\bfC=(C_i)_{i\in I}$ be a tuple of closed embedded coisotropic
submanifolds, indexed by $I=\mathbb Z/k\mathbb Z$.
We denote $\cF_i$ the characteristic foliation of $C_i$ and
$\pi_i\colon C_i\to C_i/\cF_i$ for the quotient map.
Moreover, for all $q\in C$ with $C$ coisotropic with characteristic foliation $\cF$, we denote by 
$\pr_p\colon T_p C\to T_pC/\cF_p$ the standard projection.
Lastly, given a path $\gamma$ tangent to a foliation $\cF$ on $C$ we denote by $\hol_{\cF,\gamma}$ the linear holonomy of $\cF$ along $\gamma$, defined as a map $T_{\gamma(0)}C/\cF_{\gamma(0)}\to T_{\gamma(1)}C/\cF_{\gamma(1)}$.
\begin{definition}
    \label{def:leafwise_intersection_cycle}
    Given an symplectomorphism $\psi:B_1\to B_2$ between bases of regular coisotropics $C_1,C_2$, a \textbf{leafwise intersection point with respect to $\psi$} between $C_1$ and $C_2$ is a point $p\in M$ such that $p\in C_1\cap C_2$  and $\pi_1(p)=\pi_2(\psi(p))$.
    A \textbf{leafwise intersection cycle} of $\bfC$ is $(p_i)_{i\in I}\in M^I$
    with $p_i\in C_i\cap C_{i+1}$ and 
    $\pi_{i+1}(p_i)=\pi_{i+1}(p_{i+1})\in C_{i+1}/\cF_{i+1}$
    for every $i\in I$.
    We denote by $\LIC(\bfC)$ the set of leafwise intersection cycles of $\bfC$.
\end{definition}

Note that leafwise intersection points are not special cases of leafwise intersection cycles. In particular, leafwise intersection points can only be defined after an identification of the bases is specified. A more general way of identifying bases is to use Lagrangian correspondences in $B_1^-\times B_2$. This direction will be explored in Section~\ref{sec:surgery_regular_coisotropics}.

\begin{definition}
    \label{def:non-degenerate_leafwise_intersection_cycle}
    A cycle of a leafwise intersection cycle $(p_i)_{i\in I}$ of $\bfC$ is called \textbf{non-degenerate with respect to a cycle $(\gamma_i)_{i\in I}$ of paths} from $\gamma_i(0)=p_i$ to $\gamma_i(1)=p_{i+1}$ in $\pi_{i+1}^{-1}(p_{i+1})\in C_{i+1}/\cF_{i+1}$ if the following holds:
    for $(v_i)_{i\in I}\in \oplus_{i\in I}(T_{p_i}C_i\cap T_{p_i}C_{i+1})$,
    if $ \hol_{\cF_{i+1},\gamma_i} \circ \pr_i( v_i) = \pr_i (v_{i+1}) $ for all $i\in I$ then $v_i=0$ for all $i\in I$.
    Moreover, $(p_i)_{i\in I}$ of $\bfC$ is called \textbf{non-degenerate} if it is non-degenerate with respect to all such cycles of paths $(\gamma_i)_{i\in I}$.
\end{definition}

From now on, unless otherwise specified, we assume that each $C_i$ is \textbf{regular}: its leaf space
is a smooth Hausdorff manifold $B_i$, and the quotient map
$\pi_i\colon C_i\to B_i$ is a submersion.
The reduction carries a unique symplectic form $\omega_i$ satisfying
\[
\pi_i^*\omega_i=\omega|_{C_i}.
\]
In particular, $B_i$ is closed and
$\ker \d\pi_i=(TC_i)^\omega$.

The following reinterpretation of non-degeneracy comes directly from the fact that for foliations defined by the fibers of a fibration the holonomy is trivial:

\begin{lemma}
    \label{lem:non-degenerate_leafwise_intersection_cycle_for_regular}
    Assume that each $C_i$ is regular. 
    Then, a leafwise intersection cycle
    $(p_i)_{i\in I}$ is non-degenerate if and only if
    \[
    \left\{
    (v_i)_{i\in I}
    \in
    \bigoplus_{i\in I}
    \bigl(T_{p_i}C_i\cap T_{p_i}C_{i+1}\bigr)
    \;\middle|\;
    (d\pi_{i+1})_{p_i}v_i
    =
    (d\pi_{i+1})_{p_{i+1}}v_{i+1}
    \text{ for every }i\in I
    \right\}
    =\{0\}\, .
    \]
\end{lemma}

Leafwise intersection cycles have a natural interpretation as Lagrangian intersections in the product of the reduced spaces and the ambient manifold. This is especially clear in the perspective of quilted Floer theory.
Recall the \textbf{Lagrangian lift} of $C_i$ is
\[
L_{C_i}
:=
\left\{(\pi_i(x),x):x\in C_i\right\}
\subset B_i^-\times M.
\]
Thus $L_{C_i}$ is a correspondence from $B_i$ to $M$, with the
convention from \cite{WehrheimWoodward:FiberedDehnTwist} that a correspondence from $X$ to $Y$ lies in
$X^-\times Y$. 

As in \eqref{eqn:general_quilted_floer_complexes}, we list the two seam
labels at each $B_i$-patch together. Denoting the $i$-th copy of $M$
by $M_i$, the seams are labeled in the following order
\[
  \cdots \xrightarrow{L_{C_i}^t} B_i
  \xrightarrow{L_{C_i}} M_i
  \xrightarrow{L_{C_{i+1}}^t} B_{i+1}
  \xrightarrow{L_{C_{i+1}}} \cdots .
\]

\begin{lemma}
\label{lem:lic-lagrangian-intersections}
The map $(p_i)_{i\in I}\mapsto(\pi_i(p_i),p_i)_{i\in I}$ is a bijection
from $\LIC(\bfC)$ to the set of unperturbed generators of the quilted
Floer complex 
\[
  \CF(L_{C_1}^t,L_{C_1},\ldots,L_{C_k}^t,L_{C_k}).
\]
A cycle is non-degenerate if and only if the corresponding generator
is non-degenerate.
\end{lemma}

\begin{proof}
With zero Hamiltonians, the chords on $B_i$ and $M_i$ are constant,
say at $b_i$ and $p_i$, respectively. The two seam conditions at $B_i$ are
\[
  (p_{i-1},b_i)\in L_{C_i}^t,
  \qquad
  (b_i,p_i)\in L_{C_i}.
\]
Equivalently, $p_{i-1},p_i\in C_i$ and
$\pi_i(p_{i-1})=b_i=\pi_i(p_i)$ for every $i\in I$.
Thus forgetting the $b_i$ gives a leafwise intersection cycle.
Conversely, for any such cycle the unique choice $b_i=\pi_i(p_i)$
satisfies both seam conditions, proving the bijection.

The linearized seam conditions are
\[
  v_i\in T_{p_i}C_i\cap T_{p_i}C_{i+1},
  \qquad
  \xi_i=(d\pi_i)_{p_i}v_i=(d\pi_i)_{p_{i-1}}v_{i-1}.
\]
The generator is non-degenerate precisely when these equations have
only the zero solution. Since the $v_i$ determine the $\xi_i$, this is
exactly the criterion for non-degeneracy of the cycle in
Lemma~\ref{lem:non-degenerate_leafwise_intersection_cycle_for_regular}.
\end{proof}

\begin{remark}
Consider the symplectic manifold,  symplectomorphism and Lagrangians
\begin{align*}
\mathcal X_{\mathbf C}
:=
\prod_{i\in I}(B_i^-\times M),
\qquad
\Omega_{\mathbf C}
:=
\bigoplus_{i\in I}(-\omega_i\oplus\omega),\\
\sigma\colon\mathcal X_{\mathbf C}\longrightarrow\mathcal X_{\mathbf C},
\qquad
\sigma\bigl((b_i,x_i)_{i\in I}\bigr)
=
(b_i,x_{i+1})_{i\in I}.\\
\label{eq:lic-folded-pair}
\mathbb L_{\mathbf C}^0:=\prod_{i\in I}L_{C_i},
\qquad
\mathbb L_{\mathbf C}^1:=\sigma(\mathbb L_{\mathbf C}^0) \qquad \text{in } \mathcal X_{\mathbf C}.
\end{align*}
If the Floer data are of product form, then the quilted Floer complex can be identified with ordinary Lagrangian Floer complex of $(\mathbb L_{\mathbf C}^0,\mathbb L_{\mathbf C}^1)$, i.e,
\[
  \CF(L_{C_1}^t,L_{C_1},\ldots,L_{C_k}^t,L_{C_k})
  \cong
  \CF(\mathbb L_{\mathbf C}^0,\mathbb L_{\mathbf C}^1).
\]
So we can phrase everything in terms of the folded pair $(\mathbb L_{\mathbf C}^0,\mathbb L_{\mathbf C}^1)$. However, we will use the quilted formulations throughout our paper in order to use the categorical tools in \zcref{sec:categorical sec}.
\end{remark}

\paragraph{Floer-theoretic hypotheses.}
We describe the assumptions on the coisotropics we study in this paper, with notions of monotonicity following \cite{ZiltenerMaslov}. A \emph{leafwise disk} for a coisotropic $C$ is a smooth map
$u\colon D^2\to M$ whose boundary lies in a single characteristic
leaf. Write $\mu_C(u)$ for its coisotropic Maslov index, in the
sense of \cite{ZiltenerMaslov}, and $N_C$ for the minimal coisotropic Maslov index, with $N_C=\infty$ when the index vanishes
identically.

We impose the following assumptions:
\begin{enumerate}
\item[(C1)]
Each $C_i$ is closed, connected, oriented, and regular.
\item[(C2)]
There is a common constant $\tau\geq0$ such that
\[
2\int_{D^2}u^*\omega=\tau\,\mu_{C_i}(u)
\]
for every leafwise disk $u$ for $C_i$ and every $i$.
\item[(C3)]
If $\tau>0$, then $N_{C_i}\geq3$ for every $i$.
\end{enumerate}
For $\tau>0$, condition (C2) is monotonicity with a common
constant. For $\tau=0$, it says that each $C_i$ is
\emph{weakly exact}, meaning that every leafwise disk
has zero symplectic area. This is weaker than requiring every
leafwise disk to be leafwise homotopic to a constant disk.

\begin{lemma}
\label{lem:lic-floer-hypotheses}
Under \textup{(C1)--(C3)}, the lift $L_{C_i}$ has the same
monotonicity constant and minimal Maslov number as $C_i$.
If $\tau=0$, both $\mathbb L_{\mathbf C}^0$ and
$\mathbb L_{\mathbf C}^1$ are weakly exact. If $\tau>0$, the two product Lagrangians are monotone with the same constant. Also
\[
N_{\mathbb L_{\mathbf C}^0}
=
N_{\mathbb L_{\mathbf C}^1}
=
\gcd(N_{C_1},\ldots,N_{C_k})\geq2,
\]
and their Maslov-two disk counts vanish. 
\end{lemma}

\begin{proof}
Because $\pi_i$ is a proper submersion, it is a fiber bundle.
The homotopy lifting property, together with homotopy extension
for $(D^2,\partial D^2)$, shows that every relative disk in
$(B_i^-\times M,L_{C_i})$ is homotopic to one of the form
\[
\widetilde u(z)=(b,u(z)),
\qquad
u(\partial D^2)\subset\pi_i^{-1}(b).
\]
Its area equals $\int u^*\omega$, and Ziltener's comparison
identity gives
\[
\mu_{L_{C_i}}(\widetilde u)=\mu_{C_i}(u);
\]
see \cite[Theorem~19(x) and Proposition~61]{ZiltenerMaslov}.
Conversely, every leafwise disk gives such a relative disk.
This proves the assertions about individual lifts.

Area and Maslov index are additive under products. Hence
$\mathbb L_{\mathbf C}^0$ is weakly exact if $\tau=0$, and
monotone with the stated minimal Maslov number if $\tau>0$.
The same holds for $\mathbb L_{\mathbf C}^1$, since $\sigma$
is symplectic. Orientability makes every Maslov index even,
so a finite product minimal Maslov number is at least two.

For $\tau>0$, choose a product compatible almost complex
structure on $\mathcal X_{\mathbf C}$. A holomorphic disk with
boundary on $\mathbb L_{\mathbf C}^0$ splits into disks with
boundary on the $L_{C_i}$. Every nonconstant component has
positive area and therefore Maslov index at least
$N_{C_i}\geq3$. Thus no such product disk has Maslov index two. Applying
$\sigma$ gives the same conclusion for
$\mathbb L_{\mathbf C}^1$.
\end{proof}

Let $\mathbb K$ be the universal Novikov field over
$\mathbb F_2$,
\[
\mathbb K
=
\left\{
\sum_{j=0}^{\infty}a_jT^{\lambda_j}
\;\middle|\;
a_j\in\mathbb F_2,\ 
\lambda_j\in\mathbb R,\ 
\lambda_j\longrightarrow+\infty
\right\},
\]
where finite sums are also allowed.
We suppress gradings.

\begin{theorem}
\label{thm:lic-floer-homology}
Assume \textup{(C1)--(C3)}. Then
\begin{align}\label{def: LIC group}
HF_{\mathrm{LIC}}(\mathbf C;\mathbb K)
:=
HF\bigl(
\mathbb L_{\mathbf C}^0,
\mathbb L_{\mathbf C}^1;
\mathbb K
\bigr)
\end{align}
is well defined, independently of the auxiliary Floer data up
to continuation isomorphism. It is invariant under independent
Hamiltonian isotopies of the $C_i$. If every leafwise intersection cycle is nondegenerate, then
\[
\#\operatorname{LIC}(\mathbf C)
\geq
\dim_{\mathbb K}HF_{\mathrm{LIC}}(\mathbf C;\mathbb K).
\]
\end{theorem}

\begin{proof}
Assumptions \textup{(C1)--(C3)} together with Lemma \ref{lem:lic-floer-hypotheses} provides the usual conditions under which ordinary Lagrangian Floer can be defined.

More explicitly, when the cycles are nondegenerate, no
Hamiltonian perturbation is needed. For generic compatible
$J_t$, the chain group is
\[
CF_{\mathrm{LIC}}(\mathbf C;\mathbb K)
=
\bigoplus_{\underline p\in\operatorname{LIC}(\mathbf C)}
\mathbb K\langle\underline p\rangle,
\]
and its differential counts rigid $J_t$-holomorphic strips
with boundary on $\mathbb L_{\mathbf C}^0$ and
$\mathbb L_{\mathbf C}^1$, weighted by
$T^{\int u^*\Omega_{\mathbf C}}$.
Lemma~\ref{lem:lic-lagrangian-intersections} identifies these
generators with the cycles. Hence
\[
\dim_{\mathbb K}HF_{\mathrm{LIC}}(\mathbf C;\mathbb K)
\leq
\dim_{\mathbb K}CF_{\mathrm{LIC}}(\mathbf C;\mathbb K)
=
\#\operatorname{LIC}(\mathbf C).
\]

Finally, let $\phi_i^t$ be Hamiltonian isotopies of $M$ and
identify the reduction of $\phi_i^t(C_i)$ with $B_i$ using
$\pi_i\circ(\phi_i^t)^{-1}$.
The first product Lagrangian moves by
\[
\Phi_t:=\prod_i(\operatorname{id}_{B_i}\times\phi_i^t),
\]
and the second moves by $\sigma\Phi_t\sigma^{-1}$.
Both are Hamiltonian isotopies of $\mathcal X_{\mathbf C}$.
Hamiltonian invariance of Lagrangian Floer homology proves
the asserted invariance.
\end{proof}

\begin{corollary}
Let $C$ be a regular coisotropic as above, if
$HF\bigl(
\mathbb L_{ C}^0,
\mathbb L_{C}^1;
\mathbb K
\bigr)
\neq 0$, then  $C$ is not displaceable.
\end{corollary}

\begin{remark}
Novikov coefficients may be omitted if the folded pair
satisfies the annular monotonicity condition
\[
2\int_{S^1\times[0,1]}v^*\Omega_{\mathbf C}
=
\tau\,\mu(v)
\]
for every annulus $v$ with its two boundary circles on
$\mathbb L_{\mathbf C}^0$ and $\mathbb L_{\mathbf C}^1$,
respectively; see
\cite[Definition~4.1.2]{WehrheimWoodwardQuilted}.
Coefficients of characteristic different from two require
compatible relative spin structures on the folded pair.
\end{remark}

\subsection{A lower bound for spherically fibred coisotropics}
\label{sec:lic-spherical}

Let $C\subset M$ be a regular coisotropic whose characteristic leaves
are the fibres of a sphere bundle $\pi\colon C\to B$. Write $d\geq 1$
for the dimension of the fibres and $k\geq 1$ for the length of a cycle.
Let $e_C=e(\pi)\in H^{d+1}(B;\mathbb F_2)$ be the Euler class.
Over $\mathbb K=\Lambda_{\mathbb F_2}$, quantum multiplication by $e_C$
defines the map
\[
  m_{e_C}\colon \QH^*(B;\mathbb K)\longrightarrow \QH^{*+d+1}(B;\mathbb K),
  \qquad a\longmapsto e_C*a.
\]

\begin{theorem}
\label{thm:lic-spherical}
Suppose that $C$ satisfies \textup{(C1)--(C3)} and the hypotheses of
Section~\ref{sec:gysin} and Proposition~\ref{prop:cat} with $Y=C$.
In particular, $m_{L_C}\geq d+2$. 
Let $\bfC=(\phi_1(C),\ldots,\phi_k(C))$, where the $\phi_i$ are
Hamiltonian diffeomorphisms of $M$. Then
\[
  \dim_{\mathbb K}\HF_{\mathrm{LIC}}(\bfC;\mathbb K)
  =2^k\dim_{\mathbb K}\ker m_{e_C}.
\]
If all leafwise intersection cycles of $\bfC$ are non-degenerate, then
\[
  \#\LIC(\bfC)\ \geq\ 2^k\dim_{\mathbb K}\ker m_{e_C}.
\]
\end{theorem}

\begin{proof}[proof assuming theorem \ref{prop:cat}]
By Hamiltonian invariance in Theorem~\ref{thm:lic-floer-homology},
we may compute the Floer group with every $C_i$ equal to $C$. Set
\[
  G_0=\QH^*(B;\mathbb K),\qquad
  G_r=\HF\bigl(\underbrace{L_C^t,L_C,\ldots,L_C^t,L_C}_{r\ \mathrm{pairs}}\bigr)
  \quad (r\geq 1).
\]

For $r\geq 1$, define the generalized Lagrangian correspondence
\[
  S_r:=\bigl(\underbrace{L_C^t,L_C,\ldots,L_C^t,L_C}_{r\ \mathrm{pairs}}\bigr)
  \in\operatorname{Fuk}^{\#}(B,B).
\]
As in Section~\ref{sec:gysin}, write $\emptyset_B$ for the empty
correspondence and $\mathbb Y=(L_C,L_C^t)$. In the derived category the
Gysin triangle \eqref{eq:cat} reads
\[
  \emptyset_B[-d-1]\xrightarrow{e_C}\emptyset_B
  \xrightarrow{c}\mathbb Y\longrightarrow\emptyset_B[-d]\to.
\]
By the definition of the morphism complexes we have
\[
  H^*\Hom(S_r,\emptyset_B)\cong G_r,\qquad
  H^*\Hom(S_r,\mathbb Y)\cong G_{r+1}.
\]
For $r=0$, we have $H^*\Hom(\emptyset_B,\emptyset_B)\cong G_0$
by the PSS isomorphism and $H^*\Hom(\emptyset_B,\mathbb Y)\cong G_1$
by definition. Applying $H^*\Hom(\emptyset_B,-)$ for $r=0$ and
$H^*\Hom(S_r,-)$ for $r\geq 1$ to the triangle and suppressing gradings gives
\[
  \cdots\longrightarrow G_r\xrightarrow{E_r}G_r
  \xrightarrow{c_r}G_{r+1}\longrightarrow G_r
  \xrightarrow{E_r}G_r\longrightarrow\cdots .
\]
The maps $E_r$ and $c_r$ are induced by $\mu^2(-,e_C)$ and $\mu^2(-,c)$. After gluing we can view them as maps defined by counting the quilts in the following pictures.

\vspace{10pt}

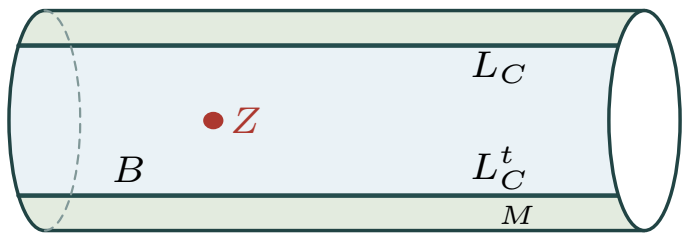
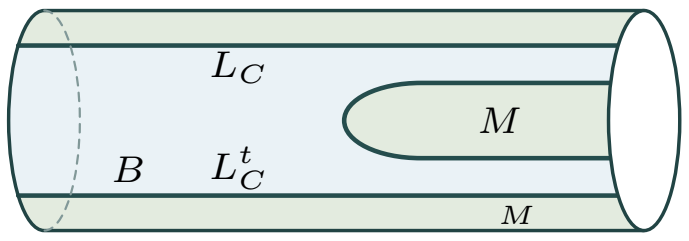
\newcommand{\licCylinder}[5]{
  \begin{minipage}[t]{.47\linewidth}\centering
    \begin{tikzpicture}[x=1.24cm,y=1.07cm]
      \gysinSurface{cyl}{1}{#1}{#2}
      \pgfmathsetmacro{\licHeight}{\gysinRimY*sin(137)}
      \node[gysin letter,below] at (#3,\licHeight) {$L_C$};
      \node[gysin letter,above] at (#3,-\licHeight) {$L_C^t$};
      #4
    \end{tikzpicture}\par
    {\footnotesize #5}
  \end{minipage}}
\panelpair
  {\licCylinder{0}{euler}{2.43}{}
   {$G_r\xrightarrow{E_r}G_r$}}
  {\licCylinder{1}{none}{1.04}{}
   {$G_r\xrightarrow{c_r}G_{r+1}$}}

\vspace{5pt}

\noindent
For $r=0$, we have $E_0=m_{e_C}$ under the PSS isomorphism,
as in the Floer--Gysin sequence \eqref{eq:perutz}. We claim that
$E_r=0$ for every $r\geq 1$. Indeed, the $B$-patch containing the marked point
 has a seam labelled by $L_C$. We can therefore move the marked point to
a point $z$ on this seam.
At the endpoint the adjacent maps satisfy
$(u_B(z),u_M(z))=(\pi(y),y)$ for some $y\in C$, so
\[
  u_B(z)\in Z\quad\Longleftrightarrow\quad y\in\pi^{-1}(Z).
\]
But $\pi^*e_C=0$, and hence $\pi^{-1}(Z)$, which represents
$\operatorname{PD}_C(\pi^*e_C)$, bounds a mod-two chain $W$ in $C$. This gives a null-homotopy of the map $E_r$ for $r\geq 1$.

\smallskip\noindent
Exactness then gives a short exact sequence of ungraded vector spaces
\[
  0\longrightarrow\coker E_r\longrightarrow G_{r+1}
  \longrightarrow\ker E_r\longrightarrow 0.
\]
For $r=0$, by the Floer-Gysin sequence in Theorem \ref{thm:perutz} we have that $G_1\cong\HF(L_C,L_C)$ has dimension
$2\dim\ker m_{e_C}$, since an endomorphism of a finite-dimensional
vector space has kernel and cokernel of equal dimension.
For $r\geq 1$ the vanishing of $E_r$ gives
$\dim G_{r+1}=2\dim G_r$. Iterating, we obtain
\[
  \dim G_k=2^{k-1}\dim G_1=2^k\dim\ker m_{e_C}.
\]
The lower bound now follows from Theorem~\ref{thm:lic-floer-homology}.
\end{proof}

\section{The categorical Gysin sequence}\label{sec:categorical sec}

Fix a commutative unital ring $R$ of characteristic two. All Floer complexes and
categories below are defined over the completed Novikov ring $\Lambda_R$ with
formal parameter $\NovikovT$, whose elements are formal series
$\sum_{\nu\in\mathbb R}r_\nu\NovikovT^\nu$ with $r_\nu\in R$ and finitely
many nonzero terms below each real bound. Gradings are taken modulo
the common periods, and we use the convention $\iota_{X_H}\omega=dH$ for Hamiltonian vector fields.

\subsection{The Fukaya category of generalized Lagrangian correspondences}

\begin{figure}[htbp]
\centering
\begin{tikzpicture}[font=\small,line cap=round,line join=round,
  front/.style={draw=seam,line width=.7pt},
  back/.style={front,dash pattern=on 2pt off 1.4pt},
  flow/.style={draw=black!65,thin,-{Stealth[length=3.5pt]}},
  endpt/.style={circle,draw=seam,fill=white,inner sep=0pt,minimum size=4pt}]

 \def\sphereradius{2.38}
 \def\equatorheight{1.19}
 \def\seamcurve#1{(start) .. controls ([yshift=#1cm]firstcontrol)
    and ([yshift=#1cm]lastcontrol) .. (finish)}

 \fill[total] (0,0) circle[radius=\sphereradius];
 \fill[base] (-\sphereradius,0) arc (180:0:\sphereradius)
   arc (0:-180:\sphereradius\space and \equatorheight) -- cycle;
 \draw[seam!55,thin] (0,0) circle[radius=\sphereradius];

 \foreach \lo/\hi/\spread/\nseams/\visibility in
    {302/350/.26/2/front,
     29/100/.37/3/back,100/180/.37/2/back}{
   \pgfmathsetmacro{\handle}{4/3*tan((\hi-\lo)/4)}
   \coordinate (start) at
     ({\sphereradius*cos(\lo)},{\equatorheight*sin(\lo)});
   \coordinate (finish) at
     ({\sphereradius*cos(\hi)},{\equatorheight*sin(\hi)});
   \coordinate (firstcontrol) at
     ({\sphereradius*(cos(\lo)-\handle*sin(\lo))},
      {\equatorheight*(sin(\lo)+\handle*cos(\lo))});
   \coordinate (lastcontrol) at
     ({\sphereradius*(cos(\hi)+\handle*sin(\hi))},
      {\equatorheight*(sin(\hi)-\handle*cos(\hi))});
   \fill[white!40!total] \seamcurve{\spread}
     .. controls ([yshift=-\spread cm]lastcontrol)
            and ([yshift=-\spread cm]firstcontrol) .. cycle;
   \foreach \component in {1,...,\nseams}{
     \pgfmathsetmacro{\offset}
       {\spread*(1-2*(\component-1)/(\nseams-1))}
     \draw[\visibility] \seamcurve{\offset};
   }
 }

 \foreach \angle in {357,6,15,23}
   \fill[seam]
     ({\sphereradius*cos(\angle)},{\equatorheight*sin(\angle)})
     circle (.65pt);

 \foreach \name/\angle in
   {out/180,one/238,two/302,three/350,prev/29,last/100}
   \node[endpt] (\name) at
     ({\sphereradius*cos(\angle)},{\equatorheight*sin(\angle)}) {};

 \draw[flow] (out.west) -- (-2.89,0)
   node[left] {$\underline{y}$};
 \draw[flow] (-1.57,-2.03)
   node[below] {$\underline{x}_1$} -- (one);
 \draw[flow] (1.57,-2.03)
   node[below] {$\underline{x}_2$} -- (two);
 \draw[flow] (2.84,-.55)
   node[right] {$\underline{x}_3$} -- (three);
 \draw[flow] (2.64,1.04)
   node[right] {$\underline{x}_{d-1}$} -- (prev);
 \draw[flow] (-.66,1.82)
   node[above] {$\underline{x}_d$} -- (last);

 \node at (-1.73,-.20) {$\underline S_0=\emptyset_B$};
 \node at (0,-.61) {$\underline S_1=\emptyset_B$};
 \node at (1.76,-.22) {$\underline S_2$};
 \node at (.83,1.61) {$\underline S_{d-1}$};
 \node at (-1.39,1.49) {$\underline S_d$};
 \node at (0,.12) {$B$};
 \node at (0,-1.93) {$B$};

\end{tikzpicture}
\caption{A quilted sphere for $\mu^d$ with empty objects
$\underline S_0$ and $\underline S_1$.
Each nonempty $\underline S_j$ labels the entire family of arcs
between adjacent punctures, with one arc per component correspondence.
The generators $\underline{x}_j$ are incoming and
$\underline{y}\in\Hom(\underline S_0,\underline S_d)$ is outgoing.}
\label{fig:quilted-sphere}
\end{figure}
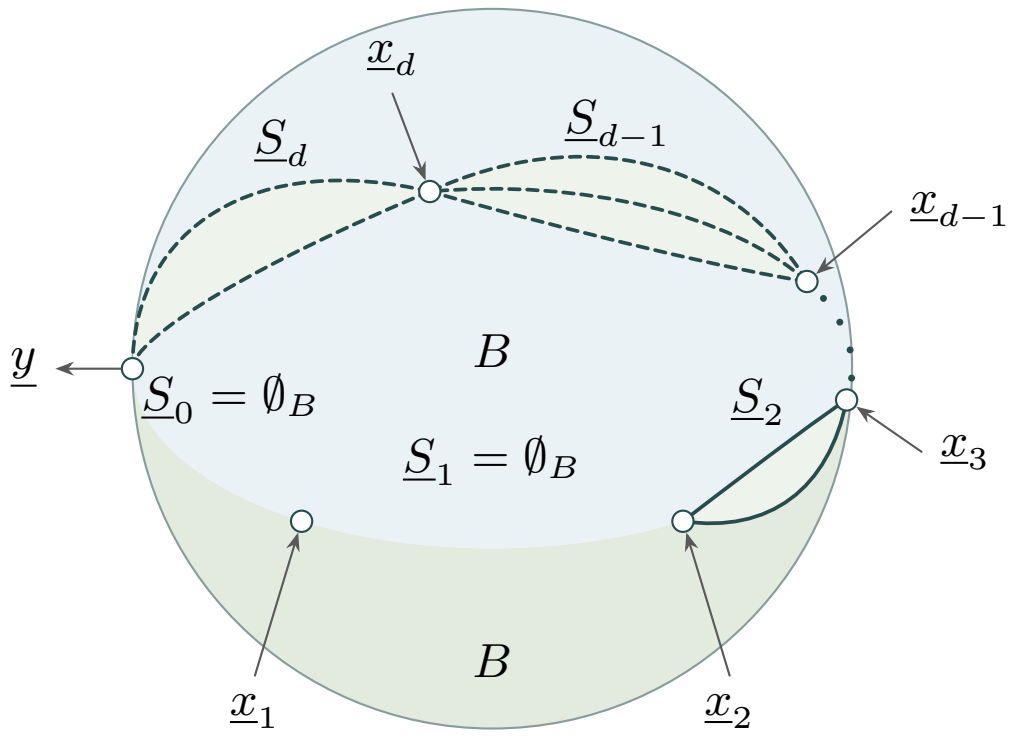

\begin{definition}[Quilted Fukaya category of correspondences]
In $\mathcal C=\operatorname{Fuk}^{\#}(B,B)$, an object is a pair
$(\underline K,\underline{\delta}^{K})$, where
$\underline K=(K_{01},\ldots,K_{r-1,r})$ is an admissible sequence from
$X_0=B$ to $X_r=B$ equipped with compatible brane gradings, and
$\underline{\delta}^{K}=(\delta^K_1,\ldots,\delta^K_{r-1})\in \mathbb{R}^{r-1}_{>0}$. In particular, the empty correspondence $\emptyset_B$ is admissible~\cite[Rem.~8.8(a)]{WehrheimWoodward:FunctorialityLagrangianCorrespondences}. The transpose of an object
$(\underline{K},\underline{\delta}^K)$ is defined to be $(\underline{K}^t,\operatorname{rev}\underline{\delta}^K)$
where
\begin{align*}
\underline{K}^t
=
(K_{r-1,r}^t,\ldots,K_{01}^t),
\qquad
\operatorname{rev}\underline{\delta}^K
=
(\delta_{r-1}^K,\ldots,\delta_1^K),\\
K_{i,i+1}^t
=
\{(x_{i+1},x_i)\mid (x_i,x_{i+1})\in K_{i,i+1}\}
\subset X_{i+1}^-\times X_i
\end{align*}
is equipped with the induced transpose brane structures.

For objects $\underline S,\underline T$, the morphism complex is defined by
\[
\Hom(\underline S,\underline T)
=
\begin{cases}
 \CF\bigl((\underline T,\underline S^t);
 (1,\underline{\delta}^{T},1,
 \operatorname{rev}\underline{\delta}^{S})\bigr),
 & \underline S,\underline T \text{ nonempty},\\[4pt]
 \CF\bigl(\underline T;(w,\underline{\delta}^{T})\bigr),
 & \underline S=(\emptyset_B,w),\ \underline T \text{ nonempty},\\[4pt]
 \CF\bigl(\underline S^t;
 (v,\operatorname{rev}\underline{\delta}^{S})\bigr),
 & \underline S \text{ nonempty},\ \underline T=(\emptyset_B,v),\\[4pt]
 \CF(\id_B;w+v),
 & \underline S=(\emptyset_B,w),\ \underline T=(\emptyset_B,v).
\end{cases}
\]
Here $\operatorname{rev}$ reverses a list. The differential $\mu^1$ is the quilted
Floer differential. With the shift convention $C[\ell]^j=C^{j+\ell}$, the higher operations are
\[
 \mu^d:\bigotimes_{j=1}^d\Hom(\underline S_{j-1},\underline S_j)
 \longrightarrow \Hom(\underline S_0,\underline S_d)[2-d],
\]
with inputs written in the order of composition. For $d\ge2$, $\mu^d$
counts rigid pseudoholomorphic quilts on spheres with $d+1$
punctures in cyclic order along the equator, as in Figure~\ref{fig:quilted-sphere}.
The equatorial markings vary over the moduli space of discs with $d+1$ cyclically
ordered boundary markings \cite[Def.~4.9]{MauWehrheimWoodward_AinftyFunctorsForLagrCorresp}. 
For generators $\underline{x}_j\in\Hom(\underline S_{j-1},\underline S_j)$,
each rigid quilt with outgoing limit $\underline{y}$ contributes
$\NovikovT^{\mathcal A}\underline{y}$ to $\mu^d(\underline{x}_1,\ldots,\underline{x}_d)$.
\end{definition}

\begin{lemma}[The empty object and the diagonal]
For all $w,v$, the empty object $(\emptyset_B,w)$ is quasi-isomorphic
to the canonically graded diagonal $(\Delta_B,{v})$.
\end{lemma}
\begin{proof}
For any $S,T\in\{(\emptyset_B,w),(\Delta_B,v)\}$, removing the seams labelled by
$\Delta_B$ identifies the quilted Floer equation defining
$\Hom(S,T)$ with the ordinary periodic Floer equation on $B$,
provided that the perturbation data are chosen compatibly
across the seams. Indeed, the diagonal seam condition together with elliptic regularity allows us to glue the patches to become a Floer cylinder. See, for example, \cite[Lem.~8.2]{Ganatra}.

Composing this identification with continuation isomorphisms relating different Floer data and widths,
we
obtain degree-preserving isomorphisms for any $w,v$:
\[
    \kappa_{ST}\colon H^*(\Hom(S,T))
    \xrightarrow{\sim}
    \HF^*(\id_B;1).
\]
The same seam-removal argument also applies to the quilted
pair-of-pants surfaces defining composition and to the
quilted caps defining the cohomological units.
Together with the compatibility of continuation isomorphisms
with relative quilt invariants
\cite[Thm.~4.2]{WehrheimWoodward_PseudoholomorphicQuilts},
this gives for any $v,w>0$, $S,T,U \in\{(\emptyset_B,w),(\Delta_B,v)\}$ and $a\in \Hom(S,T),b\in \Hom(T,U)$ the following relation:
\[
    \kappa_{SU}([b]\circ[a])
    =\kappa_{TU}([b])*\kappa_{ST}([a]),
    \qquad
    \kappa_{SS}(1_S)=1_B,
\]
where $*$ and $1_B$ denote the periodic Floer product and
its unit, respectively. Let
\[
    [a]=\kappa_{ST}^{-1}(1_B),
    \qquad
    [b]=\kappa_{TS}^{-1}(1_B).
\]
Then we have the following, which proves $(\emptyset_B,w)\simeq(\Delta_B,v)$ for all $v,w>0$:
\[
    [b]\circ[a]=1_S,
    \qquad
    [a]\circ[b]=1_T.
\]

\end{proof}
We use cohomological units~\cite[Rem.~4.11]{MauWehrheimWoodward_AinftyFunctorsForLagrCorresp} and form shifts and cones in twisted complexes,
writing $D^\flat(\mathcal C)=H^0(\operatorname{Tw}\mathcal C)$~\cite[\S3]{seidelbook}.

\subsection{Gysin sequences for spherically fibred coisotropics}\label{sec:gysin}

Let $i:Y\hookrightarrow M$ be a compact spherically fibred coisotropic of
codimension $k\ge1$, and let $\rho:Y\to B$ be its $S^k$-bundle projection,
so that $i^*\omega_M=\rho^*\omega_B$. Its Lagrangian lift and transpose are
\[
 L_Y=\{(\rho(y),i(y)):y\in Y\}\subset B^-\times M,\qquad
 L_Y^t=\{(i(y),\rho(y)):y\in Y\}\subset M^-\times B .
\]
We work in Perutz's connected monotone setting: $B$ is closed, $M$ is compact
and either closed or convex at its boundary, $Y\subset\operatorname{int}M$, and
$\omega(\beta)=\tau\mu_{L_Y}(\beta)$ on relative discs, with $\tau\ge0$
and $m_{L_Y}\ge k+2$, where $m_{L_Y}$ denotes the nonnegative generator of
the Maslov image. We equip $Y$ with an orientation and assume that
$(\rho_*,i_*)\pi_1(Y)\subset\pi_1(B)\times\pi_1(M)$ is torsion.

\begin{lemma}
For a regular coisotropic $Y$ satisfying the hypothesis above, its lift $L_Y$ of, transpose $L_Y^t$, and the graph of every
symplectomorphism of $B$ are admissible. More generally, for closed
connected monotone backgrounds $X,X'$ and a symplectomorphism
$\phi:X\to X'$, the graph $\Gamma_\phi$ is admissible if and only if
$\pi_1(X)$ is torsion.
\end{lemma}
\begin{proof}
The disc monotonicity
and torsion fundamental-group image hold by hypothesis. Complex conjugation on the domain defines  a bijection between discs $u$ bounded $L_Y\subset B^-\times M$ and discs $\overline{u}$ bounded by $L_Y^t\subset M^-\times B$. So the conclusion holds for $L_Y^t$ too.

We only need to prove the second part of the lemma for $\Delta_X=\Gamma_{\id_X}$ since the symplectomorphism $\id\times\phi$ maps $\Delta_X$ to $\Gamma_\phi$ for any symplectomorphism $\phi$. A disc $(u_0,u_1)$ with boundary on $\Delta_X$ folds to a
sphere $A$ by gluing $u_1$ to $u_0$ with reversed domain orientation.
Its area is $\omega_X(A)$, and doubling the tangent bundle pair gives
Maslov index $2\langle c_1(TX),A\rangle$, so monotonicity of $X$
yields the required disc relation. For a split almost complex structure $(-J)\oplus J$,
a holomorphic Maslov-two disc folds to a $J$-holomorphic sphere of Chern
number one. Such a sphere is simple, and for generic $J$ its moduli space
with one marked point has dimension $\dim X-2$. Its evaluation map therefore
misses a generic point of $X$, giving a vanishing disc count
\cite[Lem.~4.8]{wwt}. The assertion on fundamental group is obvious.
\end{proof}

\phantomsection\label{gysin:quilts}Write $\emptyset$ for the empty correspondence of width one and $\mathbb{Y}=(L_Y,L_Y^t)$ with an intermediate $M$-strip
of width two. We will prove two versions of the Floer theoretic Gysin sequence. The two maps in the Gysin sequences are the Euler map and the cap map.
Choose a smooth singular
cycle $Z$ Poincar\'e dual to the Euler class $e(\rho)\in H^{k+1}(B;R)$,
formed using mod-two chains with coefficients extended to $R$. The cap product  with Euler class  and the quilted cap are defined by counting the (quilted) cylinder in the following figures, where the marked point is required to map to the cycle $Z\subset B$.

\vspace{5pt}

\panelpair{\gysinPanel{0}{0}{euler}{$\HF_j(\id_B)
 \xrightarrow{(\Phi^{\emptyset}_e)_*} \HF_{j-k-1}(\id_B)$}}
          {\gysinPanel{0}{1}{none}{$\HF_{j-k-1}(\id_B)
 \xrightarrow{(\Phi^{\emptyset}_c)_*} \HF_{j-1}(L_Y,L_Y)$}}
\noindent

\panelpair{\gysinPanel{1}{0}{euler}{$\HF(L_Y,L_Y)
  \xrightarrow{(\Phi^{\mathbb{Y}}_e)_*}\HF(L_Y,L_Y)$}}
          {\gysinPanel{1}{1}{none}{$\HF(L_Y,L_Y)
  \xrightarrow{(\Phi^{\mathbb{Y}}_c)_*}\HF(L_Y,L_Y^t,L_Y,L_Y^t)$}}

\vspace{5pt}

\noindent
For $S\in\{\emptyset,\mathbb{Y}\}$, the superscript on $\Phi^S_e$ and $\Phi^S_c$ records
the test object for the Euler and cap chain maps. 
The proofs of the Gysin sequences use a null-homotopy of composition $\Phi^{\emptyset}_c\circ\Phi^{\emptyset}_e$ (and similarly for $\Phi^{\mathbb{Y}}_c\circ\Phi^{\mathbb{Y}}_e$), given by the sum $\Phi^S_h=\Phi^S_{h,1}+\Phi^S_{h,2}$. $\Phi^S_{h,1}$ is defined by counting over a one parameter family of marked quilted cylinders where the Euler mark moves to the seam.
Let $z_W$ denote the marked point on the seam used to define $\Phi^S_{h,2}$.
Evaluation at point $z_W$ is given by $\mathrm{ev}_{z_W}(u)=y\in Y$ when
$(u_B(z_W),u_M(z_W))=(\rho(y),i(y))$.
The map $\Phi^S_{h,2}$ counts quilts with $\mathrm{ev}_{z_W}(u)\in W$,
where $W\subset Y$ satisfies $\partial W=\rho^{-1}(Z)$. See the following figures.

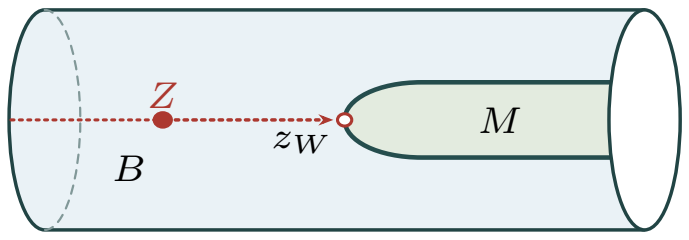
\panelpair{\gysinPanel{0}{1}{moving}{$\Phi^{\emptyset}_{h,1}$ \quad move the Euler mark to $z_W$}}
          {\gysinPanel{0}{1}{angular}{$\Phi^{\emptyset}_{h,2}$ \quad impose $W$ at $z_W$}}
\noindent
\panelpair{\gysinPanel{1}{1}{moving}{$\Phi^{\mathbb{Y}}_{h,1}$ \quad move the Euler mark to $z_W$}}
          {\gysinPanel{1}{1}{angular}{$\Phi^{\mathbb{Y}}_{h,2}$ \quad impose $W$ at $z_W$}}

\begin{theorem}[Perutz {\cite[Thms.~1 and~2]{perutz}, see also \cite[Thm.~6.4.1]{WehrheimWoodward:QuiltedFloerCohomology} for the exact sequence}]\label{thm:perutz}
The geometric cone map $\Phi^{\emptyset}_{\mathrm{Cone}}=(\Phi^{\emptyset}_h,\Phi^{\emptyset}_c)$ from the cone
\eqref{eq:cone} is a quasi-isomorphism. The long exact sequence of
$\Cone(\Phi^{\emptyset}_e)$ therefore takes the form
\begin{equation}\label{eq:perutz}
\cdots\to \HF_j(\id_B)
 \xrightarrow{(\Phi^{\emptyset}_e)_*} \HF_{j-k-1}(\id_B)
 \xrightarrow{(\Phi^{\emptyset}_c)_*} \HF_{j-1}(L_Y,L_Y)
 \xrightarrow{\rho_*} \HF_{j-1}(\id_B)\to\cdots ,
\end{equation}
\end{theorem}

\begin{theorem}[Four-seam Gysin sequence]\label{st:four}
For the \hyperref[gysin:quilts]{fixed-width relative quilts} with test object $\mathbb{Y}$ described above,
assuming regular compactifications and gluing for their constrained counts,
the geometric cone map $\Phi^{\mathbb{Y}}_{\mathrm{Cone}}=(\Phi^{\mathbb{Y}}_h,\Phi^{\mathbb{Y}}_c)$ is a
quasi-isomorphism. The long exact sequence of $\Cone(\Phi^{\mathbb{Y}}_e)$ therefore
takes the form
\begin{equation}\label{eq:four}
\cdots\to \HF(L_Y,L_Y)
  \xrightarrow{(\Phi^{\mathbb{Y}}_e)_*}\HF(L_Y,L_Y)
  \xrightarrow{(\Phi^{\mathbb{Y}}_c)_*}\HF(L_Y,L_Y^t,L_Y,L_Y^t)
  \longrightarrow \HF(L_Y,L_Y)\to\cdots.
\end{equation}
\end{theorem}

The Floer-theoretic Gysin sequences \eqref{eq:perutz} and \eqref{eq:four} yield the following
categorical analogue by the method of Wehrheim and Woodward~\cite[Thm.~7.4]{WehrheimWoodward:FiberedDehnTwist}.

\begin{theorem}[Categorical Gysin triangle]\label{prop:cat}
Assume Theorem~\ref{st:four} for the chosen four-seam data, and
work with regular, energy-bounded
compactifications and ordinary end gluing in cut-down dimensions zero
and one for the marked quilt families in the proof. Then there is an
exact triangle in the derived quilted Fukaya category:
\begin{equation}\label{eq:cat_bis}
 \emptyset[-k-1]\xrightarrow{e}\emptyset
 \xrightarrow{c}\mathbb{Y}\longrightarrow\emptyset[-k],
\end{equation}
where $e$ is the categorical Euler cocycle representing $e(\rho)$ and $c$
is the categorical cap cocycle.
\end{theorem}

\begin{remark}
The exact triangle \eqref{eq:cat_bis} implies Perutz's twisted Floer-theoretic Gysin sequence~\cite[Thm.~1]{perutz}. Indeed, for any symplectomorphism $\mu:B\to B$, one need only take $\Hom(-,\Gamma_\mu)$ and identify the resulting quilted Floer cohomology with fixed point Floer cohomology to obtain
\begin{equation*}
  \cdots\to  \HF(\mu)\xrightarrow{} \HF(\mu)\to H^*\Hom(\mathbb{Y},\Gamma_\mu)\to\cdots
\end{equation*}
\end{remark}

We prove Theorem~\ref{thm:perutz} in \S\ref{sec:proofs} and omit the analogous proof of
Theorem~\ref{st:four}. In \S\ref{sec:categorical} we use both results to prove
Proposition~\ref{prop:cat}.

To avoid clutter, we write $\partial$ without subscripts for the differentials on the Floer complexes and the mapping cone.
As the parameter tends to $+\infty$, the moving Euler mark converges to $z_W$. Let $\Phi^{\emptyset}_{c,Z}$ count the quilts $u$ with $\mathrm{ev}_{z_W}(u)\in
\rho^{-1}Z$. At $-\infty$ the Euler-marked cylinder
breaks and gives the broken cylinder defining $\Phi^{\emptyset}_c\Phi^{\emptyset}_e$. For $\Phi^{\emptyset}_{h,2}$, the only boundary of $W$ is $\rho^{-1}Z$. Thus
\begin{align*}
 \partial\Phi^{\emptyset}_{h,1}+\Phi^{\emptyset}_{h,1}\partial
    &=\Phi^{\emptyset}_c\Phi^{\emptyset}_e+\Phi^{\emptyset}_{c,Z},\\
 \partial\Phi^{\emptyset}_{h,2}+\Phi^{\emptyset}_{h,2}\partial&=\Phi^{\emptyset}_{c,Z}.
\end{align*}
Adding these two equations gives $\partial\Phi^{\emptyset}_h+\Phi^{\emptyset}_h\partial=\Phi^{\emptyset}_c\Phi^{\emptyset}_e$.
Note that the requirement $m_{L_Y}\geq k+2$ is used here to exclude certain disc bubble at seams: The index for the marked quilted cylinder defining $\Phi^{\emptyset}_{h,2}$ is at most $k+1$.

The mapping cone of $\Phi^{\emptyset}_e$ is given by
\begin{equation}\label{eq:cone}
 \begin{gathered}
 \Cone(\Phi^{\emptyset}_e)_j=\CF_j(\id_B)\oplus \CF_{j-k}(\id_B),\qquad
 \partial(x,y)=(\partial x,\ \partial y+\Phi^{\emptyset}_e x)
 \end{gathered}
\end{equation}
We define the following maps from this mapping cone to $\CF_*(L_Y,L_Y)$, it is a chain map since the identities above yield $\partial\Phi^{\emptyset}_{\mathrm{Cone}}
=\Phi^{\emptyset}_{\mathrm{Cone}}\partial$.
\begin{align*}
 \Phi^{\emptyset}_{\mathrm{Cone}}:\Cone(\Phi^{\emptyset}_e)\longrightarrow \CF_*(L_Y,L_Y),\qquad
 (x,y)\longmapsto \Phi^{\emptyset}_h x+\Phi^{\emptyset}_c y .
\end{align*}

Once this map is shown to be a quasi-isomorphism,
the long exact sequence for the inclusion of the second summand of $\Cone(\Phi^{\emptyset}_e)$ gives
\eqref{eq:perutz}. 

\subsection{Proof of the Gysin sequence}\label{sec:proofs}

\begin{lemma}[Double cone criterion]
\label{lem:double-cone-criterion}
Let $C_0\xrightarrow{e}C_1\xrightarrow{c}C_2$ be degree-zero cochain maps
between finite free $\Lambda_R$-complexes with chosen bases. Suppose
$h:C_0\to C_2$ has degree $-1$ and $\partial h+h\partial=ce$.
Then $F(x,y)=hx+cy$ defines a cochain map
$F:\Cone(e)=C_0[1]\oplus C_1\to C_2$. Its double cone is
\[
 \Cone(F)=C_0[2]\oplus C_1[1]\oplus C_2,\qquad
 \delta(x,y,z)=(\partial x,\partial y+ex,\partial z+hx+cy).
\]
The map $F$ is a quasi-isomorphism if and only if $\Cone(F)$ is acyclic.

Write $\operatorname{ord}_{\NovikovT} A$ for the least exponent occurring
in the entries of a matrix $A$ in these bases, with
$\operatorname{ord}_{\NovikovT}0=+\infty$.
Suppose $\delta=\delta_0+N$, where $\delta_0$ is a differential admitting
a degree $-1$ map $G$ such that
\[
 \delta_0G+G\delta_0=\id,\qquad
 \operatorname{ord}_{\NovikovT}G\ge-\sigma,\qquad
 \operatorname{ord}_{\NovikovT}N\ge g>\sigma.
\]
Then $\Cone(F)$ is contractible and $F$ is a quasi-isomorphism.
\end{lemma}

\begin{proof}
In characteristic two the homotopy identity gives
$\partial F(x,y)=h\partial x+c(\partial y+ex)=F\partial_{\Cone(e)}(x,y)$.
The connecting map in the long exact sequence of
$0\to C_2\to\Cone(F)\to\Cone(e)[1]\to0$ is induced by $F$,
which proves the equivalence.

Set $K=NG+GN$. Since $K^r$ has order at least $r(g-\sigma)$,
the series $U=\sum_{r\ge0}(-K)^r$ converges to $(\id+K)^{-1}$ over
$\Lambda_R$. As $\delta^2=0$, the map $\id+K=\delta G+G\delta$
commutes with $\delta$, and so does $U$. Thus $GU$ contracts the double cone,
since $\delta(GU)+(GU)\delta=(\id+K)U=\id$.
\end{proof}

The idea of the proof that $\Phi^{\emptyset}_{\mathrm{Cone}}:\Cone(\Phi^{\emptyset}_e)\to \CF_*(L_Y,L_Y)$ is a
quasi-isomorphism is as follows. We can pick a Hamiltonian perturbation $\psi:B\to B$  so that the fixed points are nondegenerate. The intersections $L_Y\cap (\psi^{-1}\times\id_M)(L_Y)$ defining $\CF_*(L_Y,L_Y)$ are then given by $F_x=\rho^{-1}(x)$ for each fixed point $x\in\operatorname{Fix}(\psi)$. Further perturbing near each clean intersection $F_x$ by a
 two-critical-point Morse function $m_x:F_x\to[0,1]$ at small scale $\lambda>0$, with $m_x(q_x^+)=0$ and $m_x(q_x^-)=1$, gives a model for the Floer complex  $\CF_*(L_Y,L_Y)$ consisting of 
\begin{align*}
 \CF_*(L_Y,L_Y) &\simeq \bigoplus_{x\in\operatorname{Fix}(\psi)} C_*(F_x) \\
 &\simeq \bigoplus_{x\in\operatorname{Fix}(\psi)} \bigl(\Lambda_R q_x^+ \oplus \Lambda_R q_x^-\bigr),
\end{align*}

To be more explicit, we now describe local Hamiltonian perturbations to make the intersections transverse. Take disjoint product charts
$\mathcal{U}_x:=U_x\times(T^*F_x)_{<r}$ in $M$, with $Y$ given by $p=0$ and
$\rho(z,q,0)=z$. Choose a Morse function $m_x:F_x\to[0,1]$ with just
two critical points, a minimum $q_x^+$ of value $0$ and a maximum
$q_x^-$ of value $1$. Take the closures of the $\mathcal{U}_x$ inside
larger disjoint product neighborhoods. On each $\mathcal{U}_x$ set
\[
 K(q,p)=\tfrac{\kappa}{2}|p|^2+\epsilon m_x(q),\qquad \kappa,\epsilon>0,
\]
and extend to $M$ using nonnegative cutoffs supported in the larger
neighborhoods and equal to one on $\mathcal{U}_x$. Write
$\phi_{\lambda K}^2$ for the time-two flow on $M$ of the Hamiltonian
$\lambda K$. The generators are the points of
\[
 L_Y\cap(\psi^{-1}\times\phi_{\lambda K}^2)(L_Y)\ \subset\ B^-\times M .
\]
By compactness of $L_Y$, for sufficiently small $\lambda$ the
$M$-coordinate of every intersection lies in some $\mathcal{U}_x$.
On $\mathcal{U}_x$ the flow of $K$ preserves the base coordinate $z$. Write a point of
$B^-\times M$ as $(b,(z,q,p))$. On $L_Y$ we have $b=z$ and $p=0$.
If $(Q_\lambda(q),P_\lambda(q))$ is the fibre endpoint of the trajectory
starting from $(q,0)$, the product map takes
\[
 (b,(z,q,0))\ \longmapsto\
 \bigl(\psi^{-1}(b),(z,Q_\lambda(q),P_\lambda(q))\bigr),\qquad b=z .
\]
The endpoint lies on $L_Y$ exactly when its two base coordinates agree
and its fibre momentum vanishes. The first condition is $\psi^{-1}(z)=z$, so $z$ is the fixed point $x$.
For the second, Hamilton's equation at $(q,0)$ gives
$\dot p(0)=-\lambda\epsilon\,dm_x(q)$. Hence for small $\lambda>0$ the only zeros of the
momentum are $q_x^+$ and $q_x^-$, giving the two generators over $x$.

The argument then proceeds in three steps:
\begin{enumerate}

\item \emph{Localization using energy.} Using an energy-area argument to show that below a uniform energy threshold all
quilts remain in the product neighborhood $U_x\times U_x\times T^*F_x$ of a single fixed point $x$. In
particular, $\Phi^{\emptyset}_e$ and $\Phi^{\emptyset}_{h,1}$ vanish
below this threshold because we can choose the Euler cycle $Z$ to be disjoint
from small base neighborhoods $U_x$, and choose the bounding chain $W$
transverse to each $F_x$ in a single point $y_x\neq q_x^+$. Floer differentials also vanishes if we choose the energy threshold to be smaller than the smallest action gaps $g$ between generators.

\item \emph{Local counts and regularity.} For the product Sasaki almost complex structure, the equations for the quilted cylinder can be reduced to gradient flow equations for the Morse functions $m_x$ on the fibres $F_x$. This shows that below a certain energy threshold, $\Phi^{\emptyset}_c(x)$ is given by the (unique) constant quilted cylinder at
$q_x^+$ with weight $1$. Similarly, below a certain energy threshold there is a unique rigid solution for $\Phi^{\emptyset}_{h,2}(x)$ as
the half-gradient trajectory from $y_x$ to $q_x^-$ (weight
$\NovikovT^{2\lambda\epsilon}$). These local models are shown to be regular under the product Sasaki almost complex structure.

\item \emph{Algebraic argument using the energy filtration.} Fix $\lambda$ small
enough that $\sigma=2\lambda\epsilon$ lies below half the action gap $g$.
We then perturb the Floer data separately on each patch, keeping the data
and all their derivatives fixed at each $x\in\operatorname{Fix}(\psi)$ in $B$
and along the entire fibre $\{(x,q,0):q\in F_x\}$ in $M$. This preserves
the regular local solutions while allowing us to achieve transversality
for the other solutions. For fixed $\lambda$, sufficiently small
perturbations introduce no additional rigid solutions of energy
$<g$. Below this threshold the differentials and the Euler map vanish and the leading
matrix of $\Phi^{\emptyset}_{\mathrm{Cone}}$ is diagonal with entries
$\NovikovT^\sigma$ and $1$. Its inverse has order $-\sigma$, so the
\hyperref[lem:double-cone-criterion]{double cone criterion} applies.

\end{enumerate}

Now we describe the Floer data we use to define $\Phi^{\emptyset}_c$,
$\Phi^{\emptyset}_{h,1}$, $\Phi^{\emptyset}_{h,2}$ or $\Phi^{\emptyset}_e$, and Floer trajectories. We will utilize the fact that transversality can be achieved using split Floer data in $B^-\times M$. That is, we can choose Floer data for the $M$ patch and $B$ patch of a quilt separately. Furthermore, for the $M$ patch,  we will choose Floer data that is of product form compatible with the local product structure $\mathcal{U}_x=U_x\times (T^*F_x)_{<r}$. This allows us to utlize the following description of quilts contained in $U_x \times \mathcal{U}_x$.

\begin{figure}[ht]
\centering
\begin{tikzpicture}[x=1.16cm,y=.9cm,line cap=round,line join=round]
  \gysinTinytrue
  \begin{scope}[shift={(-1.60,1.98)},xscale=1.05]
    \gysinSurface{cyl}{0}{1}{none}
    \node[gysin letter,left=3pt] at (-.19,0) {$u$};
    \node[gysin letter] at (.79,.03) {$U_x$};
    \node[gysin letter,scale=.80] at (2.32,0) {$U_x\times(T^*F_x)_{<r}$};
  \end{scope}
  \node at (0,.98) {$\updownarrow$};
  \begin{scope}[shift={(-4.05,-.10)}]
    \gysinSurface{cyl}{0}{0}{none}
    \node[gysin letter] at (1.54,0) {$u_1:\mathbb R\times S^1\to U_x$};
    \node[font=\footnotesize] at (1.60,-1.07) {$C$, Floer data $(J_{B,t},\,H\chi(t)\,dt)$};
  \end{scope}
  \node at (0,-.10) {$\times$};
  \begin{scope}[shift={(.76,-.10)}]
    \path[fill=total] (3.23,.49)--(.51,.49)
      .. controls (-.10,.49) and (-.10,-.49) .. (.51,-.49)
      --(3.23,-.49)--cycle;
    \draw[gysin seam] (3.23,.49)--(.51,.49)
      .. controls (-.10,.49) and (-.10,-.49) .. (.51,-.49)--(3.23,-.49);
    \draw[gysin hidden] (3.23,-.49)--(3.23,.49);
    \node[gysin letter,above] at (1.55,.49) {$p=0$};
    \node[gysin letter] at (1.04,0) {$u_2:\Sigma_M\to T^*F_x$};
    \draw[draw=seam!88!black,line width=.6pt,-{Stealth[length=3.6pt]}]
      (2.01,-.05)--(2.90,-.05) node[midway,above=1pt,gysin letter] {$s$};
    \node[font=\footnotesize] at (1.60,-1.07) {$Q$, Floer data $(J_g,\,\lambda f(s)K\,dt)$};
  \end{scope}
\end{tikzpicture}
\caption{For $u_B$ in $U_x$ and $u_M$ in $\mathcal{U}_x$, $u=(u_B,u_M)$ is equivalent to $(u_1,u_2)$.}
\label{fig:comparison-cap-coordinate}
\end{figure}
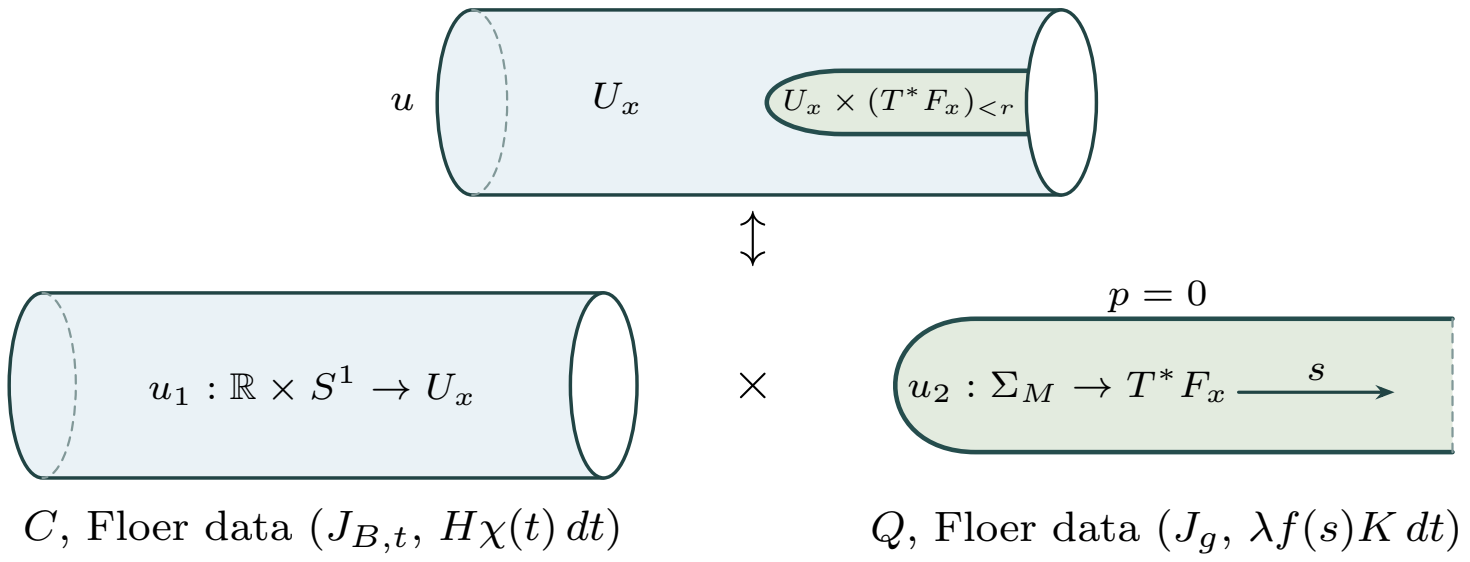

Let $\Sigma_B$ and $\Sigma_M$ denote the $B$-patch and the $M$-patch of the quilt defining $\Phi^{\emptyset}_c$. For a quilt $u=(u_B,u_M)$, suppose $u_B$ takes values in $U_x$ and $u_M$ takes values in
$\mathcal{U}_x$. Write $u_M=(v,w)$ in its product coordinates. On the seam,
the defining condition for $L_Y$ says precisely that $u_B=v$ and that
the momentum of $w$ vanishes. Hence $u_B$ and $v$ glue to a single
map $u_1$ on a cylinder, while $u_2=w$ has boundary on the zero section
$F_x\subset T^*F_x$. In this way a quilt in $U_x \times \mathcal{U}_x$ is specified by the pair
\[
 u_1:\mathbb{R}\times(\mathbb R/\mathbb Z)\longrightarrow U_x,\qquad
 u_2:(\Sigma_M,\partial \Sigma_M)\longrightarrow\bigl((T^*F_x)_{<r},F_x\bigr).
\]
Conversely, the two patch maps are recovered as
$u_B=u_1|_{\Sigma_B}$ and $u_M=(u_1|_{\Sigma_M},u_2)$
(Figure~\ref{fig:comparison-cap-coordinate}).

Take the perturbation $\psi$ above to be $\phi_H^1$, where
$H=H_B:B\to\mathbb R$ is a sufficiently $C^2$-small Morse Hamiltonian
whose only one-periodic orbits are constant. Choose a one-periodic family
$J_{B,t}$ of $\omega_B$-compatible almost complex structures.
On the cylinder $C$ with coordinates $(s,t)$, take the base
Hamiltonian one-form $H\chi(t)\,dt$, where $\chi\ge0$ is smooth,
has integral one on $\mathbb R/\mathbb Z$, and is supported in an angular
interval contained in $\Sigma_B$ for every $s$. Thus the one-form
vanishes on $\Sigma_M$, and the time-one map is still $\psi$.
Use these data on $\Sigma_B$ and on the $U_x$-factor over $\Sigma_M$.
Then $u_1$ satisfies
\[
 \partial_s u_1+
 J_{B,t}(u_1)\bigl(\partial_t u_1-\chi(t)X_H(u_1)\bigr)=0,
 \qquad u_1(s,t+1)=u_1(s,t).
\]

Over the cap $Q$, the Floer data is choosen as follows. Using the metric $g$ on $F_x$ that defines $|p|^2$ in $K$, we can identify a tangent vector at $(q,p)\in T^*F_x$ with a pair
$(a,\alpha)\in T_qF_x\oplus T_q^*F_x$. In this splitting the Sasaki
almost complex structure is $J_g(a,\alpha)=(-\alpha^\sharp,a^\flat)$. On $\Sigma_M$ take the Hamiltonian
one-form $\lambda f(s)K\,dt$. Here $(s,t)$ are strip coordinates, with
$t\in[0,2]$ and $s$ increasing toward the outgoing end ,where $f$ is smooth
and nondecreasing, zero near the rounded part and one for sufficiently
large $s$, and extend the one-form by zero over the rounded part.
The equation for $u_2$ on the strip part of $Q$ is
\[
 \partial_s u_2+J_g(u_2)\bigl(\partial_t u_2-\lambda f(s)X_K(u_2)\bigr)=0,
 \qquad u_2(s,0),\,u_2(s,2)\in F_x .
\]
These two equations give the quilt equation on $\mathcal{U}_x$ with
$J_M=J_{B,t}\oplus J_g$. Take the $U_x$ to be disjoint Darboux
balls and choose the Euler cycle $Z\subset B$ disjoint from them.

\begin{lemma}[Localization using energy]\label{lem:localization}
For the Floer data specified above, there are $\lambda_0>0$ and $a>0$ such that the following
holds for $0<\lambda<\lambda_0$. Let $u$ be a finite-energy solution of
the perturbed holomorphic quilt equation defining $\Phi^{\emptyset}_c$,
$\Phi^{\emptyset}_{h,1}$, $\Phi^{\emptyset}_{h,2}$ or $\Phi^{\emptyset}_e$, or a Floer trajectory for
the differential on $\CF^*(\id_B)$ or $\CF^*(L_Y,L_Y)$. If its energy satisfies $\mathcal A(u)<a$, then there is a single $x\in\operatorname{Fix}(\psi)$
such that the $B$-patch maps into $U_x$ and the $M$-patch, when present,
maps into $\mathcal{U}_x$. In particular, no solution with $\mathcal A(u)<a$
contributes to $\Phi^{\emptyset}_e$ or $\Phi^{\emptyset}_{h,1}$.
\end{lemma}
\begin{proof}
For Floer trajectories, the geometric energy $E(u)$ and the topological energy $A(u)$ are equal. Assume on the contrary that there are sequences of trajectories $u_n$ with $\lambda_n\to0$ and $E(u_n)\to0$.
Since the domains are connected, we can choose $z_n$ with $u_{n,B}(z_n)\notin\bigcup_x U_x$
or $u_{n,M}(z_n)\notin\bigcup_x\mathcal{U}_x$.
We can assume all $z_n$ lie in a fixed compact subset of the domain by translation. Interior $\varepsilon$-regularity
and boundary $\varepsilon$-regularity after folding along the seams
give uniform local gradient bounds \cite[proof of Thm.~3.9]{WehrheimWoodward_PseudoholomorphicQuilts}.
Elliptic bootstrapping gives a subsequence converging smoothly on
compact sets to a zero-energy solution at $\lambda=0$.

For $\CF^*(\id_B)$, the limit satisfies $\partial_s u_B=0$ and
$\partial_t u_B=\chi(t)X_H(u_B)$. Thus $u_B$ is a one-periodic orbit of $H$, necessarily constant at some
$x\in\operatorname{Fix}(\psi)$ by our assumption on $H$. For $\CF^*(L_Y,L_Y)$, we have the limit satisfies
$du_M=0$ since $\lambda=0$. Hence $u_M\equiv i(y)$ for some $y\in Y$, and
$ u_B\equiv x=\rho(y)$ Thus $y\in F_x$ and contradicts the choice of $z_n$.

For $\Phi^{\emptyset}_e$, forgetting the marked point gives a trajectory for
$\CF^*(\id_B)$, so at low energy $u_B(C)\subset U_x$ misses $Z$, which does not intersect $U_x$. The same holds for $\Phi^{\emptyset}_{h,1}$ for the same reason.

For $\Phi^{\emptyset}_c$, since $f',K\ge0$,
\[
 E(u)=\mathcal A(u)-\lambda\int_{\Sigma_M} f'(s)K(u_M)\,ds\,dt
 \le\mathcal A(u).
\]
Assume on the contrary that there exist $u_n,z_n$ as above with
$\lambda_n,\mathcal A(u_n)\to0$. If $z_n$ escapes along an end,
restrict $u_n$ to $|s-s(z_n)|<1$ and use $s-s(z_n)$ as coordinate.
The Floer data then agree for large $n$ with those for the corresponding
differential, so the same local estimates and zero-energy calculation
at $s=0$ give a contradiction. 

If $z_n$ stays in a compact set, take a subsequence with $z_n\to z$ and zero-energy limit
$u=(u_B,u_M)$ on the original domain. Since $\lambda=0$ near the seam in the $M$-patch, $u_M\equiv i(y)$ on the seam and then by the seam condition 
$u_B=\rho(y)$ on the seam. Extend $u_B$ to $u_1:C\to B$ by
$u_1|_{\Sigma_M}=\rho(y)$. Since $H\chi(t)\,dt$ vanishes on $\Sigma_M$,
$u_1$ satisfies the same equations as in the $\CF^*(\id_B)$ case.
Hence $u_1\equiv x=\rho(y)$, so $y\in F_x$. In $\mathcal{U}_x$ we
therefore have $u_M=(v,w)$ with $v\equiv x$ and $u_2=w\equiv(y,0)$,
contradicting the choice of $z_n$. The same argument applies to $\Phi^{\emptyset}_{h,2}$ by forgetting the marked point.

\end{proof}

We can and will choose a chain $W$ with $\partial W=\rho^{-1}(Z)$ so that it meets
each fibre $F_x$, $x\in\operatorname{Fix}(\psi)$, transversely in exactly
one point $y_x\ne q_x^+$. This is because
Perutz's Serre spectral sequence argument \mbox{\cite[\S4.1.1]{perutz}}
gives $[W\cap F_x]=[\mathrm{pt}]$ in $H_0(F_x;R)$, and we can realize this
class by taking $W$ to agree with a section over a neighbourhood of $x$
disjoint from $Z$. 

\begin{lemma}[Local counts and regularity]\label{lem:local-counts}
Fix $x\in\operatorname{Fix}(\psi)$ 
$U_x$ and $\mathcal{U}_x$. The only rigid quilt counted by $\Phi^{\emptyset}_c$ contained in $U_x$ and $\mathcal{U}_x$ with input
$x$ is constant on the base at $x$ and on the fibre at $q_x^+$.
Its weight is $1$. The only rigid quilt counted by $\Phi^{\emptyset}_{h,2}$ contained in $U_x$ and $\mathcal{U}_x$ with input $x$ is constant on the base at $x$. Its fibre component follows the
positive gradient of $m_x$ from $W\cap F_x$ to $q_x^-$,
and its weight is $\NovikovT^{2\lambda\epsilon}$. Moreover, these solutions are regular.
\end{lemma}
\begin{proof}
Both ends of $u_1$ converge to the same one-periodic orbit at $x$.
Since $\omega_B$ is exact on $U_x$,
$u_1$ is the constant orbit at $x$.  Next we prove that  $u_2:Q\to T^*F_x$ is constant at $q_x^+$. Put $\xi=p^\sharp$. With the metric connection $\nabla$ the
 equations are
\[
 q_s-\nabla_t\xi=\lambda\epsilon f\operatorname{grad}m_x,\qquad
 \nabla_s\xi+q_t=\lambda\kappa f\xi,\qquad \xi|_{\partial}=0 .
\]
Write $S(q)=\operatorname{Hess}_q m_x$ for the endomorphism
$a\mapsto\nabla_a\operatorname{grad}m_x$ of $T_qF_x$, and set
$L=\sup_{q\in F_x}\|S(q)\|$. Differentiating the first fibre equation
in $t$ and the second in $s$ gives
\begin{align*}
 \nabla_t q_s-\nabla_t^2\xi
   &=\lambda\epsilon f S(q)q_t,\\
 \nabla_s^2\xi+\nabla_s q_t
   &=\lambda\kappa f'\xi+\lambda\kappa f\nabla_s\xi .
\end{align*}
The Levi--Civita connection is torsion-free, so $\nabla_s q_t=\nabla_t q_s$.
Substituting the first line into the second and using
$q_t=\lambda\kappa f\xi-\nabla_s\xi$ gives the normal equation
\begin{align*}
 (\nabla_s^2+\nabla_t^2)\xi
 &=\lambda\kappa f'\xi+\lambda\kappa f\nabla_s\xi
      -\lambda\epsilon f S(q)q_t\\
 &=\lambda\kappa f'\xi+\lambda\kappa f\nabla_s\xi
      +\lambda\epsilon f S(q)\nabla_s\xi
      -\lambda^2\kappa\epsilon f^2 S(q)\xi .
\end{align*}
Pair this equation with $\xi$ and integrate over $\Sigma_M$, writing
$\int$ for integration against $ds\,dt$. The boundary terms vanish
because $\xi=0$ on the seam, including its rounded arc, and the solution
converges exponentially to the outgoing chord, where $\xi=0$. Metric
compatibility and integration by parts give
\[
 \int\langle(\nabla_s^2+\nabla_t^2)\xi,\xi\rangle
   =-\|\nabla\xi\|_2^2,\qquad
 \int f\langle\nabla_s\xi,\xi\rangle
   =\tfrac12\int f\,\partial_s|\xi|^2
   =-\tfrac12\int f'|\xi|^2 .
\]
The second identity combines the two terms with coefficient $\lambda\kappa$.
Using $0\le f\le1$ and Cauchy--Schwarz for the remaining terms gives
\begin{align*}
 \|\nabla\xi\|_2^2+\tfrac{\lambda\kappa}{2}\int f'|\xi|^2
 &=-\lambda\epsilon\int f\langle S(q)\nabla_s\xi,\xi\rangle
    +\lambda^2\kappa\epsilon\int f^2\langle S(q)\xi,\xi\rangle\\
 &\le\lambda\epsilon L\|\nabla_s\xi\|_2\|\xi\|_2
    +\lambda^2\kappa\epsilon L\|\xi\|_2^2 .
\end{align*}
Each  $t$-slice of the cap $Q$ has length at most $2$, and $\xi$ vanishes
at both endpoints. The Dirichlet
Poincar\'e inequality then gives $\|\xi\|_2\le(2/\pi)\|\nabla_t\xi\|_2$
after integration in $s$. Since $f'\ge0$, we obtain
\[
 \|\nabla\xi\|_2^2\le
 \left(\frac{2\lambda\epsilon L}{\pi}
       +\frac{4\lambda^2\kappa\epsilon L}{\pi^2}\right)\|\nabla\xi\|_2^2 .
\]
Choose $\lambda>0$ so the coefficient is less than one. Then
$\nabla\xi=0$, and the boundary condition gives $\xi=0$. The equation for $u_2:Q\to T^*F_x$ reduces to $q_t=0$ and $q_s=\lambda\epsilon f(s)\operatorname{grad}m_x(q)$.

Recall that $z_W\in\partial Q$ is the marked point on the seam used to
define $\Phi^{\emptyset}_{h,2}$. For a quilt $u$ defining $\Phi^{\emptyset}_{c}$ or $\Phi^{\emptyset}_{h,2}$, evaluation at point $z_W$ then project to $u_2(z_W)$ gives $q(z_W)\in F_x$.
Since $\tau(s)\to\infty$ and $m_x$ has only two critical points,
evaluation at point $z_W$ identifies the local moduli spaces with the stable
manifolds of the positive gradient flow,
\[
 \mathcal M^{\emptyset,\mathrm{loc}}_c(x;q_*)
 \xrightarrow[\cong]{\ \mathrm{ev}_{z_W}\ }
 W^s_{\operatorname{grad}m_x}(q_*)
 =
 \begin{cases}
  \{q_x^+\}, & q_*=q_x^+,\\
  F_x\setminus\{q_x^+\}, & q_*=q_x^-.
 \end{cases}
\]
Their dimensions are $\operatorname{ind}_{m_x}(q_x^+)=0$ and
$\operatorname{ind}_{m_x}(q_x^-)=k$, respectively.
Thus the unique
rigid quilt $(u_1,u_2)$ contributing to $\Phi^{\emptyset}_{c}$ is the constant solution
\begin{align*}
  u_1\equiv x,\qquad
  u_2\equiv(q_x^+,0)
\end{align*}
Since $W$ meets $F_x$ transversely in the
single point $y_x\ne q_x^+$, the constraint $\mathrm{ev}_{z_W}(u)\in W$ gives
\[
 \mathcal M^{\emptyset,\mathrm{loc}}_{h,2}(x;q_x^-)
 \xrightarrow[\cong]{\ \mathrm{ev}_{z_W}\ }
 W\cap W^s_{\operatorname{grad}m_x}(q_x^-)=\{y_x\}.
\]
The topological energy of this solution is $2\lambda\epsilon\,m_x(q^-_x)$. Thus $m_x(q_x^+)=0$ and $m_x(q_x^-)=1$ give weights $1$ for
$u^{q_x^+}$ and $\NovikovT^{2\lambda\epsilon}$ for $u^{y_x}$.

The seam identifies the variations on $U_x$ and sets the momentum variation in
$\mathcal{U}_x$ to zero. Thus the linearized operator for $u=(u_1,u_2)$ splits
as $D=D_B\oplus D_q$, where $D_B$ is invertible by nondegeneracy of $x$.
Write $(a,b)$ for the variation of $(q,\xi)$. Applying the preceding Dirichlet
estimate to the linearized equations shows that every kernel element has
vanishing momentum component and satisfies
\[
 a_t=0,\qquad \nabla_s a=\lambda\epsilon f(s)\operatorname{Hess}_{q(s)}m_x\,a.
\]
Thus the kernel consists precisely of infinitesimal variations of the
corresponding Morse trajectory.

Deforming $\kappa$ to zero preserves nondegeneracy of the asymptotic operators
for sufficiently small $\lambda$, so the Fredholm index is unchanged
(see \cite[Thm.~3]{cant}). By the standard Morse normalization of the cap
index \mbox{\cite[\S2.2.1]{lz}}, we have
\[
 \operatorname{ind}D_q=k-\operatorname{ind}_{-m_x}(q_*)
 =\operatorname{ind}_{m_x}(q_*).
\]
This equals the dimension of the stable manifold of $q_*$ for the positive
gradient flow, hence the dimension of the kernel. Therefore $D_q$ is surjective.
The same argument on the full strip gives regularity by Morse--Smale
transversality. Finally, the incidence constraint is transverse since $W$ meets
$F_x$ transversely.
\end{proof}

Now we present the proof of Theorem~\ref{thm:perutz} for $k\ge1$. The proof for Theorem~\ref{st:four} is analogous and omitted.
\begin{proof}[Proof of Theorem~\ref{thm:perutz} for $k\ge1$]
Let $\Phi^{\emptyset}_{c,Z}$ count quilts $u$ on the comparison cap with
$\mathrm{ev}_{z_W}(u)\in\rho^{-1}Z$. As the Euler mark moves to
the incoming end, the limiting quilt consists of a cylinder counted by
$\Phi^{\emptyset}_e$ followed by a cap counted by $\Phi^{\emptyset}_c$. When the mark reaches
the point $z_W$, it imposes the constraint defining $\Phi^{\emptyset}_{c,Z}$. The same
constraint occurs when $\mathrm{ev}_{z_W}(u)\in\partial W=\rho^{-1}Z$ in
the family defining $\Phi^{\emptyset}_{h,2}$. Counting the boundary points gives
\[
 \partial\Phi^{\emptyset}_{h,1}=\Phi^{\emptyset}_c\Phi^{\emptyset}_e+\Phi^{\emptyset}_{c,Z},\qquad
 \partial\Phi^{\emptyset}_{h,2}=\Phi^{\emptyset}_{c,Z},\qquad
 \partial\Phi^{\emptyset}_h=\Phi^{\emptyset}_c\Phi^{\emptyset}_e .
\]
Here $\partial\Phi$ denotes the differential on maps of cochain
complexes. In the count with incidence in $W$, the unconstrained index
is at most $k+1$, below the minimal Maslov number, so a disc bubble
cannot occur in these boundary strata.

Thus $\Phi^{\emptyset}_h$ is a degree $-1$ nullhomotopy of $\Phi^{\emptyset}_c\Phi^{\emptyset}_e$
after shifting the source. For the cochain maps
\[
 \CF^*(\id_B)[-k-1]\xrightarrow{\Phi^{\emptyset}_e}\CF^*(\id_B)
      \xrightarrow{\Phi^{\emptyset}_c}\CF^*(L_Y,L_Y)
\]
the double cone criterion from \zcref{lem:double-cone-criterion} gives the
cochain map $\Phi^{\emptyset}_{\mathrm{Cone}}(x,y)=\Phi^{\emptyset}_h x+\Phi^{\emptyset}_c y$.
It remains to verify the order bounds on the double-cone differential.

Choose $g>0$ so that $4g$ is below the localization and Euler-incidence
bound of Lemma~\ref{lem:localization} and the energy required for a
bubble. Fix $0<\lambda<\lambda_0$ so that $2\lambda\epsilon<g/2$.

For transversality we perturb the two patches independently, keeping
the Floer data fixed to all orders along
\[
 P_B=\operatorname{Fix}(\psi),\qquad
 P_M=\bigcup_{x\in P_B}\{(x,q,0):q\in F_x\},
\]
respectively. This preserves the local solutions, their linearizations
and their Novikov weights. Call $u_j$ \emph{protected} if its image lies in $P_j$.

For the differentials we vary only the $s$-independent structures
$J_t$ on each patch. We use these data on matching ends and the
incoming data on the marked cylinder. On the cap we use a common
extension independent of the mark, allowing variations of the Hamiltonian
one-form supported in a fixed interior disc of the $M$-patch away from the ends.

If $u_M$ maps an open set into $P_M$, it agrees there with a model
gradient trajectory and hence everywhere by unique continuation.
The seam then forces $u_B=x$ on an arc. Extending $u_B-x$ by zero
across the arc in local coordinates gives $u_B\equiv x$ by the same
argument. These models and the constant base cylinders miss $Z$.
Their regularity, including transversality to $W$ at $z_W$, follows
from Lemma~\ref{lem:local-counts}.

For any other solution, let $\zeta_j$ denote the adjoint sections of a
cokernel element of the universal linearization, including any incidence
constraint. On a Floer trajectory, each unprotected component depends
on $s$ since its asymptotes are protected. Localizing variations of
$J_t$ off $P_j$ at injective points of $(s,t)\mapsto(t,u_j(s,t))$
gives $\zeta_j=0$ by the argument of Floer, Hofer and Salamon~\cite[Thm.~4.3 and proof of Thm.~5.1]{fhs}
(see \mbox{\cite[proof of Thm.~5.2.4]{WehrheimWoodward:QuiltedFloerCohomology}} for strips and \cite[Thm.~3.2]{WehrheimWoodward_QuiltedFloerCohomology_Corrigendum}
for quilts with constant components). On a cap, $u_M$ must leave $P_M$ somewhere in the chosen
disc. There the Hamiltonian variations span $TM$, so localization and
unique continuation give $\zeta_M=0$ as in \cite[proof of Thm.~3.4]{MauWehrheimWoodward_AinftyFunctorsForLagrCorresp}.

Since $d\rho$ is onto, every base variation near an unmarked seam arc
admits a matching $M$-variation. With $\zeta_M=0$, the zero extension
of $\zeta_B$ across the arc therefore solves the adjoint equation weakly.
Elliptic regularity and unique continuation give $\zeta_B=0$.
The remaining conormal covector at a mark vanishes since test sections
realize arbitrary interior values and arbitrary seam values in $TL_Y$
(cf.~\cite[proof of Lem.~2.5]{Seidel2001}).

We apply Sard--Smale first to the Floer trajectories and choose $Z$
disjoint from the $U_x$ and transverse to the marked-cylinder evaluations.
With these ends fixed, Sard--Smale gives arbitrarily small split perturbations
regular simultaneously for the cap and its incidence constraints,
including the moving Euler mark.

Keep $\lambda$ fixed and let the size $\eta$ of these perturbations tend
to zero. The curvature changes by $O(\eta)$ on a fixed compact set, so
$E\le\mathcal A+C\eta$ by the energy identity \cite[Rem.~3.8(3)]{WehrheimWoodward_PseudoholomorphicQuilts}.
If there were additional rigid quilts with $\mathcal A<g$ for arbitrarily
small $\eta$, compactness \cite[Thm.~3.3(a)]{MauWehrheimWoodward_AinftyFunctorsForLagrCorresp} would give a limit
without bubbles. By Lemma~\ref{lem:localization}, each component maps its base
patch into $U_x$ and any $M$-patch into $\mathcal{U}_x$ for some $x$.
A cap counted by $\Phi^{\emptyset}_c$ has index zero, whereas a nonconstant strip
with $M$-patch in $\mathcal{U}_x$ has index $k$. For
$\Phi^{\emptyset}_{h,2}$ the only candidate for a broken quilt consists of a
constant cap $u$ at $q_x^+$ followed by an index-$k$ strip, but
$\mathrm{ev}_{z_W}(u)=q_x^+\notin W$. An index-one strip cannot break
through a third critical point since $m_x$ has only two. Each possible
limit is therefore unbroken and regular. Since it is rigid, its linearization
is invertible after imposing the incidence constraint when present and
taking a translation slice for nonconstant strips. The implicit function
theorem \cite[Thm.~15.1]{deimling} gives local uniqueness for each small
perturbation. The model itself persists, so no additional solutions occur.

In target order $(q_x^-,q_x^+)$ the leading matrix of
$\Phi^{\emptyset}_{\mathrm{Cone}}$ is $F_0=\bigoplus_x\operatorname{diag}(\NovikovT^{2\lambda\epsilon},1)$.
Neither Floer differential nor $\Phi^{\emptyset}_e$ has a nonzero coefficient
of $\NovikovT$-exponent less than $g$, so the double-cone
differential is $\delta_0+N$ with sole leading block $F_0$ and
$\operatorname{ord}_{\NovikovT} N\ge g$.
The map equal to $F_0^{-1}$ on the target summand and zero on
the two source summands contracts $\delta_0$ with order $-2\lambda\epsilon$. Since $2\lambda\epsilon<g$,
the double cone criterion from \zcref{lem:double-cone-criterion} shows that
$\Phi^{\emptyset}_{\mathrm{Cone}}$ is a quasi-isomorphism. The long exact
sequence of $\Cone(\Phi^{\emptyset}_e)$ now gives \eqref{eq:perutz}.
\end{proof}

\subsection{Proof of the Gysin exact triangle}\label{sec:categorical}
To deduce Proposition~\ref{prop:cat} from Theorems~\ref{thm:perutz} and~\ref{st:four},
we use the following double mapping cone criterion of Wehrheim and Woodward~\cite[Lem.~7.3]{WehrheimWoodward:FiberedDehnTwist}.
\begin{lemma}[Categorical double mapping cone]\label{lem:double-mapping-cone}
Let $\mathcal C$ be a $c$-unital $A_\infty$ category, let $X,Y,Z$ be
objects of $\mathcal C$, and let $f\in\Hom^0(X,Y)$. Any pair
\[
 k\in\Hom^0(Y,Z),\qquad h\in\Hom^{-1}(X,Z)
\]
satisfying
\begin{equation}\label{eqn:mapping-cone-map}
 \mu^1(k)=0,\qquad \mu^1(f)=0,\qquad \mu^1(h)+\mu^2(f,k)=0
\end{equation}
defines a morphism $\Cone(f)\to Z$ in $D^\flat(\mathcal C)$.
This morphism is an isomorphism if, for every $W\in\operatorname{Ob}(\mathcal C)$,
the complex
\[
 \Hom(W,X)[2]\oplus\Hom(W,Y)[1]\oplus\Hom(W,Z)
\]
with differential
\begin{equation}\label{eqn:double-mapping-cone}
 \begin{aligned}
 (a,b,c)\longmapsto \bigl(&\mu^1(a),\,
      \mu^1(b)+\mu^2(a,f),\\
     &\mu^1(c)+\mu^2(b,k)+\mu^2(a,h)+\mu^3(a,f,k)\bigr)
 \end{aligned}
\end{equation}
is acyclic.
\end{lemma}
\begin{proof}
The identities in \eqref{eqn:mapping-cone-map} define the twisted complex
$\Cone(f)$ and the closed degree-zero morphism $F=(h,k):\Cone(f)\to Z$.
Set $\mathcal D=\Cone(F)$. The twisted-complex differential on
$\Hom(W,\mathcal D)$ is given by \eqref{eqn:double-mapping-cone}, where the final term
arises from the two consecutive arrows $X\xrightarrow{f}Y\xrightarrow{k}Z$.
By hypothesis, $H^*\Hom(W,\mathcal D)=0$ for every $W\in\operatorname{Ob}(\mathcal C)$.
Because this vanishing is preserved under shifts and cones in $W$ via the long exact
sequence of $\Hom(-,\mathcal D)$, it also holds for $\mathcal D$
itself, which is built from $X,Y,Z$ by shifts and cones. Thus
$1_{\mathcal D}=0$, so $\mathcal D\simeq0$ and $F$ is an isomorphism.
\end{proof}

\begin{remark}\label{rmk:equator-marks}
There is one subtlety in the choice of cylindrical ends that needs to be addressed since the space of cylindrical ends is not contractible.
At each cylindrical end without seams we fix an
\emph{asymptotic marker}, the tangent ray along the equator pointing in
the positive direction at an input and in the negative direction at an
output. In normalized cylindrical coordinates we take the equator to be
the two lines $t=0$ and $t=\tfrac12$, with the marker at $t=0$, and glue matching
ends without rotation. This removes the $S^1$-ambiguity in the choice of
cylindrical ends. 
\end{remark}

\begin{proof}[Proof of Proposition~\ref{prop:cat}]
By Lemma~\ref{lem:double-mapping-cone}
we need to prove that this cone vanishes in $H^0(\operatorname{Tw}\mathcal C)$:
\[
 T=\Cone(F)=
 \left(\emptyset[1-k]\oplus \emptyset[1]\oplus \mathbb{Y},\quad
 \delta_T=\begin{pmatrix}\mu^1&0&0\\ e&\mu^1&0\\ h&c&\mu^1\end{pmatrix}\right),
\]

It suffices to show that $[1_T]=0$ in $H^0\Hom(T,T)$. Since $T$ is built from
$\emptyset$ and $\mathbb{Y}$ by shifts and cones, the vanishing $H^*\Hom(\emptyset,T)=H^*\Hom(\mathbb{Y},T)=0$ implies
$H^*\Hom(T,T)=0$. Consider $e\in \Hom^0(\emptyset[-k-1],\emptyset),c\in\Hom^0(\emptyset,\mathbb{Y}),h_1,h_2\in\Hom^{-1}(\emptyset[-k-1],\mathbb{Y})$ defined by counting the four caps in the following figure. By gluing depicted in the same figure we have that
\[
 \mu^1(h_1)=\mu^2(e,c)+c_Z,\qquad \mu^1(h_2)=c_Z .
\]
Consequently, $h=h_1+h_2$ satisfies $\mu^1(h)+\mu^2(e,c)=0$. So
$F=(h,c):\Cone(e)\to \mathbb{Y}$ is a closed morphism of degree zero.

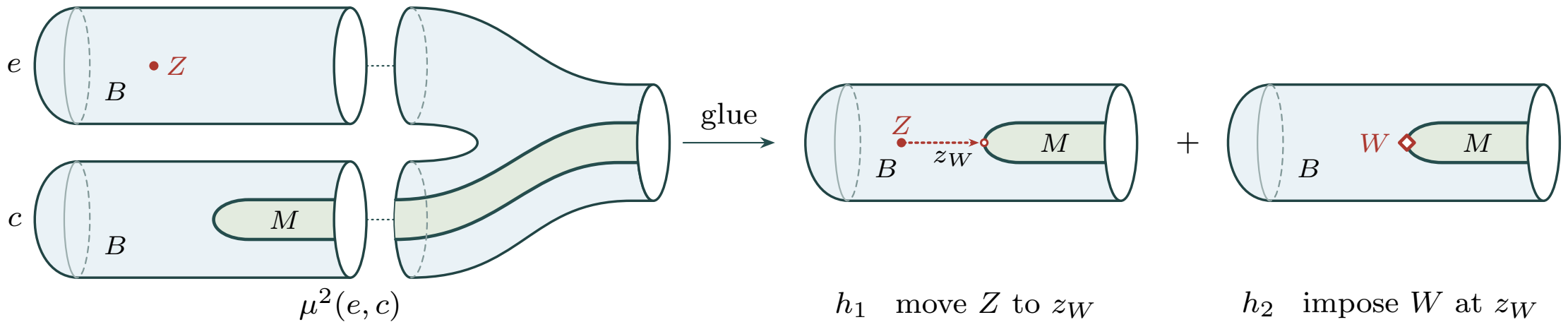
\begin{center}
\begin{minipage}{\linewidth}\centering
\begin{tikzpicture}[x=1cm,y=1cm,font=\footnotesize,line cap=round,line join=round]
  \def\sewingScale{.80}
  \begin{scope}[scale=\sewingScale]
    \def\legAxis{.90}
    \foreach \height/\tongue/\marktype/\name in
        {\legAxis/0/euler/e,-\legAxis/1/none/c}{
      \begin{scope}[shift={(.55,\height)}]
        \gysinSurface{cap}{0}{\tongue}{\marktype}
      \end{scope}
      \node[left,inner sep=1.2pt] at (-.04,\height) {$\name$};
      \draw[seam,densely dotted] ({.55+3.2+\gysinRimX},\height)
        --({4.46-\gysinRimX},\height);
    }
    \begin{scope}[xshift=4.46cm]
      \def\outAxis{2.84}
      \pgfmathsetmacro{\seamX}{\gysinRimX*cos(\gysinSeamAngle)}
      \pgfmathsetmacro{\seamY}{\gysinRimY*sin(\gysinSeamAngle)}
      \path[gysin outline,fill=base]
        (0,{\legAxis+\gysinRimY})
        .. controls (1.31,{\legAxis+\gysinRimY}) and (1.38,\gysinRimY) .. (2.58,\gysinRimY)
        --(\outAxis,\gysinRimY)
        arc[start angle=90,end angle=270,x radius=\gysinRimX,y radius=\gysinRimY]
        --(2.58,-\gysinRimY)
        .. controls (1.38,-\gysinRimY) and (1.31,{-\legAxis-\gysinRimY}) .. (0,{-\legAxis-\gysinRimY})
        arc[start angle=270,end angle=90,x radius=\gysinRimX,y radius=\gysinRimY]
        .. controls (1.04,{-\legAxis+\gysinRimY}) and (1.04,{\legAxis-\gysinRimY}) .. (0,{\legAxis-\gysinRimY})
        arc[start angle=270,end angle=90,x radius=\gysinRimX,y radius=\gysinRimY]--cycle;
      \path[fill=total] (\seamX,{-\legAxis+\seamY})
        .. controls (1.04,{-\legAxis+\seamY}) and (1.38,\seamY)
        .. (2.43,\seamY)--({\outAxis+\seamX},\seamY)
        arc[start angle=\gysinSeamAngle,end angle={360-\gysinSeamAngle},
            x radius=\gysinRimX,y radius=\gysinRimY]
        --(2.43,-\seamY) .. controls (1.38,-\seamY) and (1.04,{-\legAxis-\seamY})
          .. (\seamX,{-\legAxis-\seamY})
        arc[start angle={360-\gysinSeamAngle},end angle=\gysinSeamAngle,
            x radius=\gysinRimX,y radius=\gysinRimY]--cycle;
      \foreach \side in {-1,1}{
        \draw[gysin seam] (\seamX,{-\legAxis+\side*\seamY})
          .. controls (1.04,{-\legAxis+\side*\seamY}) and (1.38,{\side*\seamY})
          .. (2.43,{\side*\seamY})--({\outAxis+\seamX},{\side*\seamY});
      }
      \foreach \height in {-\legAxis,\legAxis}
        \draw[gysin hidden] (0,{\height+\gysinRimY})
          arc[start angle=90,end angle=-90,x radius=\gysinRimX,y radius=\gysinRimY];
      \path[gysin outline,fill=white] (\outAxis,0)
        ellipse[x radius=\gysinRimX,y radius=\gysinRimY];
    \end{scope}
  \end{scope}
  \draw[seam,-{Stealth[length=4pt]}] (6.12,0)--(6.98,0)
    node[midway,above,black] {glue};
  \begin{scope}[shift={(7.66,0)},scale=\sewingScale]
    \gysinSurface{cap}{0}{1}{moving}
  \end{scope}
  \node at (10.85,0) {$+$};
  \begin{scope}[shift={(11.62,0)},scale=\sewingScale]
    \gysinSurface{cap}{0}{1}{angular}
  \end{scope}
  \node at (3.00,-1.52) {$\mu^2(e,c)$};
  \node at (8.77,-1.52) {$h_1$ \enspace move $Z$ to $z_W$};
  \node at (12.75,-1.52) {$h_2$ \enspace impose $W$ at $z_W$};
\end{tikzpicture}\par\smallskip
\end{minipage}
\end{center}

We take $\emptyset$ as the test object and use the same external Floer data in both
constructions. We need to prove the following complex is acyclic.

\begin{align}
   \Hom(\emptyset,T)=\Hom(\emptyset,\emptyset[-k-1])[2]\oplus\Hom(\emptyset,\emptyset)[1]\oplus\Hom(\emptyset,\mathbb{Y})\label{eqn:cat-double-cone}
\\
 D_{\rm cat}=\begin{pmatrix}
 d&0&0\\ \mu^2(-,e)&d&0\\
 \mu^2(-,h)+\mu^3(-,e,c)&\mu^2(-,c)&d
 \end{pmatrix}\notag
\end{align}

The Floer operations of \S\S\ref{sec:gysin}--\ref{sec:proofs} give a second differential on the
graded module in \eqref{eqn:cat-double-cone},
\begin{align*}
  D_{\rm geom}=\begin{pmatrix}
 d&0&0\\ \Phi^{\emptyset}_e&d&0\\ \Phi^{\emptyset}_{h,1}+\Phi^{\emptyset}_{h,2}&\Phi^{\emptyset}_c&d
 \end{pmatrix}
\end{align*}

The geometric complex is the cone of
$\Phi^{\emptyset}_{\mathrm{Cone}}=(\Phi^{\emptyset}_h,\Phi^{\emptyset}_c):\Cone(\Phi^{\emptyset}_e)\to\Hom(\emptyset,\mathbb{Y})$, with the same shifts as
$\Hom(\emptyset,T)$. This map is a quasi-isomorphism by Theorem~\ref{thm:perutz},
so its cone is acyclic. It remains to show that $\Hom(\emptyset,T)$ is
homotopy equivalent to this cone.

We define  two
families of quilts in the figures below. Here $a\in[0,1]$ parametrize neck length,
with length $-\log(1-a)$ for $a<1$ and a broken quilt at $a=1$.

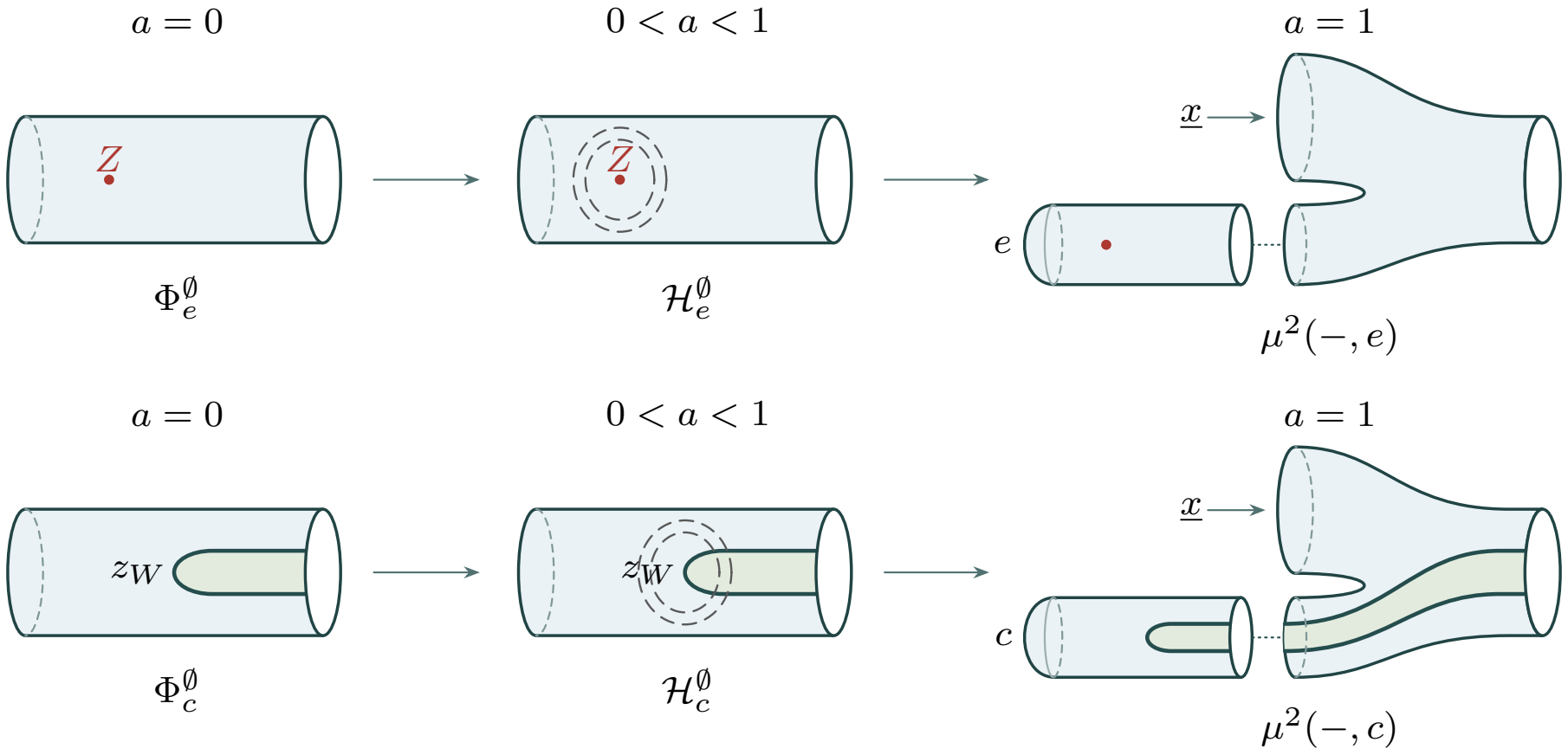
\begin{center}
\begin{minipage}{\linewidth}\centering
\begin{tikzpicture}[font=\footnotesize,line cap=round,line join=round,
  neck/.style={draw=black!65,densely dashed,line width=.45pt},
  patharrow/.style={draw=seam!80,-{Stealth[length=3.5pt]}}]
  \gysinTinytrue
  \def\branchScale{.63}
  \pgfmathsetmacro{\branchRX}{\branchScale*\gysinRimX}
  \pgfmathsetmacro{\branchRY}{\branchScale*\gysinRimY}
  \pgfmathsetmacro{\seamX}{\gysinRimX*cos(\gysinSeamAngle)}
  \pgfmathsetmacro{\seamY}{\gysinRimY*sin(\gysinSeamAngle)}
  \foreach \height/\op/\haspatch/\marktype/\neckX in
      {0/e/0/euler/.90,-3.0/c/1/none/1.60}{
    \begin{scope}[yshift=\height cm]
      \node at (1.16,1.21) {$a=0$};
      \node at (5.06,1.21) {$0<a<1$};
      \node at (9.96,1.21) {$a=1$};
      \node at (5.06,-.90) {$\mathcal{H}^{\emptyset}_{\op}$};
      \foreach \origin/\finite in {0/0,3.9/1}{
        \begin{scope}[shift={(\origin,0)},scale=.71]
          \gysinSurface{cyl}{0}{\haspatch}{\marktype}
          \ifnum\finite=1
            \draw[neck] (\neckX,0) ellipse[x radius=.37,y radius=.43];
            \draw[neck] (\neckX,0) ellipse[x radius=.50,y radius=.56];
          \fi
          \ifnum\haspatch=0
            \node[above,inner sep=1pt,text=incidence] at (.90,.03) {$Z$};
          \else
            \node[left,inner sep=1pt] at (1.58,0) {$z_W$};
          \fi
        \end{scope}
      }
      \draw[patharrow] (2.66,0)--(3.47,0);
      \draw[patharrow] (6.56,0)--(7.36,0);
      \node at (1.16,-.90) {$\Phi^{\emptyset}_{\op}$};
      \begin{scope}[shift={(7.85,0)},scale=.71,yscale=-1]
        \def\topY{.70}\def\bottomY{-.67}\def\legX{2.60}\def\outX{5.26}
        \begin{scope}[shift={(0,\topY)},scale=\branchScale]
          \gysinSurface{cap}{0}{\haspatch}{\marktype}
        \end{scope}
        \path[gysin outline,fill=base]
          (\legX,{\topY+\branchRY}) .. controls (3.55,{\topY+\branchRY})
          and (3.69,\gysinRimY) .. (4.90,\gysinRimY)--(\outX,\gysinRimY)
          arc[start angle=90,end angle=270,x radius=\gysinRimX,y radius=\gysinRimY]
          --(4.90,-\gysinRimY) .. controls (3.69,-\gysinRimY)
          and (3.55,{\bottomY-\gysinRimY}) .. (\legX,{\bottomY-\gysinRimY})
          arc[start angle=270,end angle=90,x radius=\gysinRimX,y radius=\gysinRimY]
          .. controls (3.59,{\bottomY+\gysinRimY}) and (3.59,{\topY-\branchRY})
          .. (\legX,{\topY-\branchRY})
          arc[start angle=270,end angle=90,x radius=\branchRX,y radius=\branchRY]--cycle;
        \ifnum\haspatch=1
          \def\upperSeam{({\legX+\branchScale*\seamX},{\topY+\branchScale*\seamY})
            .. controls (3.6,{\topY+\branchScale*\seamY}) and (3.84,\seamY)
            .. (4.80,\seamY)--({\outX+\seamX},\seamY)}
          \def\lowerSeam{({\outX+\seamX},-\seamY)--(4.80,-\seamY)
            .. controls (3.84,-\seamY) and (3.6,{\topY-\branchScale*\seamY})
            .. ({\legX+\branchScale*\seamX},{\topY-\branchScale*\seamY})}
          \path[fill=total] \upperSeam
            arc[start angle=\gysinSeamAngle,end angle={360-\gysinSeamAngle},
                x radius=\gysinRimX,y radius=\gysinRimY]--\lowerSeam
            arc[start angle={360-\gysinSeamAngle},end angle=\gysinSeamAngle,
                x radius=\branchRX,y radius=\branchRY]--cycle;
          \draw[gysin seam] \upperSeam \lowerSeam;
        \fi
        \draw[gysin hidden] (\legX,{\topY+\branchRY})
          arc[start angle=90,end angle=-90,x radius=\branchRX,y radius=\branchRY];
        \draw[gysin hidden] (\legX,{\bottomY+\gysinRimY})
          arc[start angle=90,end angle=-90,x radius=\gysinRimX,y radius=\gysinRimY];
        \path[gysin outline,fill=white] (\outX,0)
          ellipse[x radius=\gysinRimX,y radius=\gysinRimY];
        \draw[seam,densely dotted] ({3.2*\branchScale+\branchRX},\topY)
          --({\legX-\branchRX},\topY);
        \node[left,inner sep=2pt] at (-.34,\topY) {$\op$};
        \draw[patharrow] (1.66,\bottomY)--(2.28,\bottomY)
          node[pos=0,left,inner sep=1pt] {$\underline x$};
      \end{scope}
      \node at (9.96,-1.19) {$\mu^2(-,\op)$};
    \end{scope}
  }
\end{tikzpicture}\par\smallskip
\end{minipage}
\end{center}

Let $\mathcal{H}^{\emptyset}_e$ and $\mathcal{H}^{\emptyset}_c$ denote the degree $-1$ chain homotopies obtained by counting over these one-parameter families over $a$. We have
\[
 \partial\mathcal{H}^{\emptyset}_e=\Phi^{\emptyset}_e+\mu^2(-,e),\qquad
 \partial\mathcal{H}^{\emptyset}_c=\Phi^{\emptyset}_c+\mu^2(-,c).
\]

To compare $\Hom(\emptyset,T)$ with the geometric complex,
we use a two-parameter family over the hexagon in
Figure~\ref{fig:hexagon-quilts}. Choose the six edge families with the
same end coordinates and markers on each common component. By gluing we can extend the family over to a neighborhood of the edges in the hexagon.

Over the interior of the collar, all nodes of the quilt are smoothed. In Remark~\ref{rmk:equator-marks} we defined the equators to be $t=0$ and $t=\frac{1}{2}$ on the cylinder. By introducing artificial seams along the equators, we obtain quilted cylinders where each patch of the quilt is a disc with at least one boundary
marking. By \cite[Lem.~2.11]{MauWehrheimWoodward_AinftyFunctorsForLagrCorresp}, the family over the interior of the collar is smoothly
trivializable after we forget the complex structures. As in the proof of \cite[Thm.~2.18]{MauWehrheimWoodward_AinftyFunctorsForLagrCorresp},
we extend the choices of compatible metrics, marked points, seam identifications,
strip-like ends and cylindrical ends with prescribed markers over the hexagon
relative to the collar.

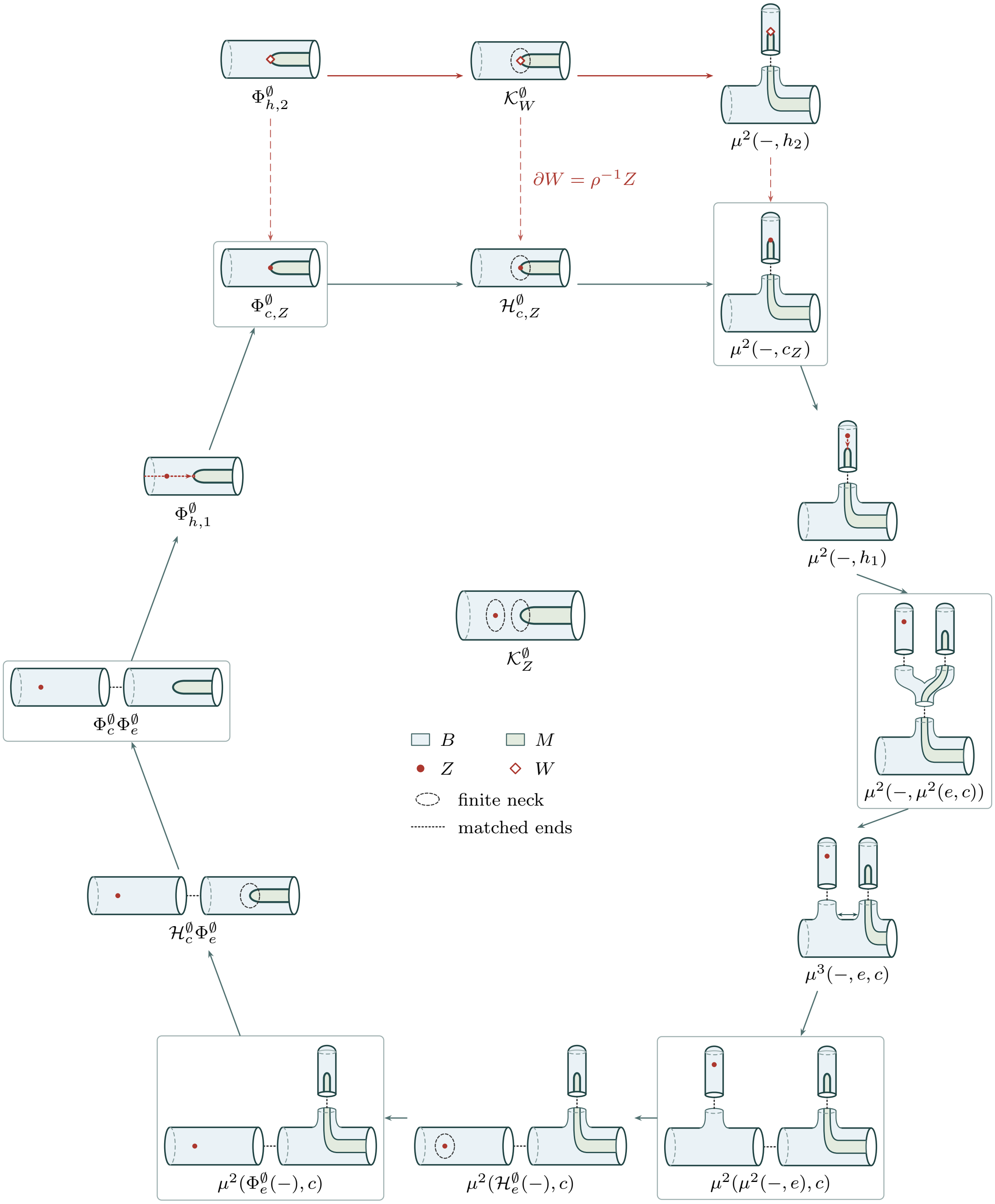
\begin{figure}[!htbp]
\centering
\gysinTinytrue
\tikzset{
  hex rim/.style={draw=seam!85,line width=.45pt},
  hex seam/.style={draw=seam,line width=.55pt},
  hex neck/.style={draw=black!80,line width=.45pt,dash pattern=on 1.25pt off .8pt},
  hex match/.style={draw=black!85,line width=.55pt,densely dotted},
  hex arrow/.style={draw=seam!80,line width=.55pt,-{Stealth[length=3.3pt]}},
  hex corner/.style={draw=seam!45,rounded corners=2pt,line width=.45pt},
  hex boundary/.style={draw=incidence!80,thin,densely dashed,-{Stealth[length=3pt]}}
}
\def\hexTubeScale{.43}\def\hexCapScale{.205}
\pgfmathsetmacro{\hexRX}{\hexCapScale*\gysinRimY}
\pgfmathsetmacro{\hexRY}{\hexCapScale*\gysinRimX}
\pgfmathsetmacro{\hexSX}{\hexRX*sin(\gysinSeamAngle)}
\pgfmathsetmacro{\hexSY}{-\hexRY*cos(\gysinSeamAngle)}
\pgfmathsetmacro{\hexTubeSX}{.688+\hexTubeScale*\gysinRimX*cos(\gysinSeamAngle)}
\pgfmathsetmacro{\hexTubeSY}{\hexTubeScale*\gysinRimY*sin(\gysinSeamAngle)}
\newcommand{\hexCylinder}[2]{\begin{scope}[shift={(-.688,0)},scale=\hexTubeScale]
    \gysinSurface{cyl}{0}{#1}{#2}\end{scope}}
\newcommand{\hexCup}[2]{\begin{scope}[rotate=-90,scale=\hexCapScale]
    \begin{scope}[shift={(-3.2,0)}]\gysinSurface{cap}{0}{#1}{#2}\end{scope}
  \end{scope}}
\newcommand{\hexNeck}[1]{\draw[hex neck] (#1,0) ellipse[x radius=.15,y radius=.19];}
\newcommand{\hexPair}[2]{
  \draw[hex match] ({-.88+.688+\hexTubeScale*\gysinRimX},0)
    --({.88-.688-\hexTubeScale*\gysinRimX},0);
  \begin{scope}[xshift=-.88cm]#1\end{scope}
  \begin{scope}[xshift=.88cm]#2\end{scope}}
\newcommand{\hexPortRim}[1]{\begin{scope}[xshift=#1cm]
  \draw[hex rim] (-\hexRX,.56)
    arc[start angle=180,end angle=0,x radius=\hexRX,y radius=\hexRY];
  \draw[gysin hidden] (-\hexRX,.56)
    arc[start angle=180,end angle=360,x radius=\hexRX,y radius=\hexRY];
  \end{scope}}
\newcommand{\hexPort}[1]{\begin{scope}[xshift=#1cm]
  \fill[base] (-.225,.26)--(-.225,.2924)
    .. controls (-.18,.2924) and (-\hexRX,.36) .. (-\hexRX,.46)
    --(-\hexRX,.56) arc[start angle=180,end angle=0,x radius=\hexRX,y radius=\hexRY]
    --(\hexRX,.46) .. controls (\hexRX,.36) and (.18,.2924) .. (.225,.2924)
    --(.225,.26)--cycle;
  \draw[hex rim] (-.225,.2924) .. controls (-.17,.2924) and (-\hexRX,.37) .. (-\hexRX,.46)
    --(-\hexRX,.56) (\hexRX,.56)--(\hexRX,.46)
    .. controls (\hexRX,.37) and (.17,.2924) .. (.225,.2924);
  \end{scope}}
\newcommand{\hexTurn}[1]{
  \def\hexOuterSeam{({#1-\hexSX},{.56+\hexSY})
    .. controls ({#1-\hexSX},.18) and ({#1-.08},-\hexTubeSY) .. ({#1+.17},-\hexTubeSY)
    --(\hexTubeSX,-\hexTubeSY)}
  \def\hexInnerSeam{(\hexTubeSX,\hexTubeSY)--({#1+.18},\hexTubeSY)
    .. controls ({#1+\hexSX},\hexTubeSY) and ({#1+\hexSX},.29)
    .. ({#1+\hexSX},{.56+\hexSY})}
  \path[fill=total] \hexOuterSeam
    arc[start angle={360-\gysinSeamAngle},end angle=\gysinSeamAngle,
      x radius={\hexTubeScale*\gysinRimX},y radius={\hexTubeScale*\gysinRimY}]
    --\hexInnerSeam arc[start angle={\gysinSeamAngle-90},end angle={270-\gysinSeamAngle},
      x radius=\hexRX,y radius=\hexRY]--cycle;
  \draw[hex seam] \hexOuterSeam \hexInnerSeam;
  \draw[hex rim] (\hexTubeSX,-\hexTubeSY)
    arc[start angle={360-\gysinSeamAngle},end angle=\gysinSeamAngle,
      x radius={\hexTubeScale*\gysinRimX},y radius={\hexTubeScale*\gysinRimY}];}
\newcommand{\hexProduct}[1]{\hexCylinder{0}{none}
  \ifnum#1=2
    \hexPort{-.32}\hexPort{.32}\hexTurn{.32}\hexPortRim{-.32}\hexPortRim{.32}
  \else
    \hexPort{0}\ifnum#1=1 \hexTurn{0}\fi\hexPortRim{0}
  \fi}
\newcommand{\hexAttach}[2]{
  \draw[hex match] (#1,{.56+\hexRY})--(#1,{.81-\hexRY});
  \begin{scope}[shift={(#1,.81)}]#2\end{scope}}
\newcommand{\hexCapProduct}{\hexProduct{1}\hexAttach{0}{\hexCup{1}{none}}}
\newcommand{\hexInnerProduct}{
  \path[hex rim,fill=base] (-\hexRX,0)--(-\hexRX,.08)
    .. controls (-\hexRX,.29) and ({-.32-\hexRX},.20) .. ({-.32-\hexRX},.47)
    --({-.32-\hexRX},.56) arc[start angle=180,end angle=0,x radius=\hexRX,y radius=\hexRY]
    --({-.32+\hexRX},.47)
    .. controls ({-.32+\hexRX},.39) and (-.06,.40) .. (0,.32)
    .. controls (.06,.40) and ({.32-\hexRX},.39) .. ({.32-\hexRX},.47)
    --({.32-\hexRX},.56) arc[start angle=180,end angle=0,x radius=\hexRX,y radius=\hexRY]
    --({.32+\hexRX},.47)
    .. controls ({.32+\hexRX},.20) and (\hexRX,.29) .. (\hexRX,.08)--(\hexRX,0)--cycle;
  \def\hexOuterSeam{(-\hexSX,\hexSY) .. controls (-\hexSX,.33)
    and ({.32-\hexSX},.32) .. ({.32-\hexSX},{.56+\hexSY})}
  \def\hexInnerSeam{({.32+\hexSX},{.56+\hexSY}) .. controls ({.32+\hexSX},.23)
    and (\hexSX,.21) .. (\hexSX,\hexSY)}
  \path[fill=total] \hexOuterSeam
    arc[start angle={270-\gysinSeamAngle},end angle={\gysinSeamAngle-90},
        x radius=\hexRX,y radius=\hexRY]--\hexInnerSeam--cycle;
  \draw[hex seam] \hexOuterSeam \hexInnerSeam;
  \draw[hex rim,fill=white] (0,0) ellipse[x radius=\hexRX,y radius=\hexRY];
  \hexPortRim{-.32}\hexPortRim{.32}
  \hexAttach{-.32}{\hexCup{0}{euler}}\hexAttach{.32}{\hexCup{1}{none}}}
\newcommand{\hexTile}[5][]{\node[inner sep=3pt,fill=white,#1] (#2) at #3
  {\begin{tikzpicture}[x=1cm,y=1cm,sharp corners,draw=none,fill=none,line cap=round,line join=round]
    #5
    \node[anchor=north,inner sep=0pt,outer sep=0pt,yshift=-3pt,font=\footnotesize]
      at (current bounding box.south) {$#4$};
  \end{tikzpicture}};}
\begin{tikzpicture}[font=\footnotesize,line cap=round,line join=round]
  \hexTile[hex corner]{vA}{(-6.30,0)}{\Phi^{\emptyset}_c\Phi^{\emptyset}_e}
    {\hexPair{\hexCylinder{0}{euler}}{\hexCylinder{1}{none}}}
  \hexTile[hex corner]{vB}{(-3.90,6.50)}{\Phi^{\emptyset}_{c,Z}}{\hexCylinder{1}{limit}}
  \hexTile[hex corner]{vC}{(3.90,6.50)}{\mu^2(-,c_Z)}
    {\hexProduct{1}\hexAttach{0}{\hexCup{1}{limit}}}
  \hexTile[hex corner]{vD}{(6.30,0)}{\mu^2(-,\mu^2(e,c))}
    {\hexProduct{1}\hexAttach{0}{\hexInnerProduct}}
  \hexTile[hex corner]{vE}{(3.90,-6.50)}{\mu^2(\mu^2(-,e),c)}{
    \hexPair{\hexProduct{0}\hexAttach{0}{\hexCup{0}{euler}}}{\hexCapProduct}}
  \hexTile[hex corner]{vF}{(-3.90,-6.50)}{\mu^2(\Phi^{\emptyset}_e(-),c)}
    {\hexPair{\hexCylinder{0}{euler}}{\hexCapProduct}}
  \hexTile{eAB}{(-5.10,3.25)}{\Phi^{\emptyset}_{h,1}}{\hexCylinder{1}{moving}}
  \hexTile{eBC}{(0,6.50)}{\mathcal{H}^{\emptyset}_{c,Z}}{\hexCylinder{1}{limit}\hexNeck{0}}
  \hexTile{eCD}{(5.10,3.25)}{\mu^2(-,h_1)}
    {\hexProduct{1}\hexAttach{0}{\hexCup{1}{moving}}}
  \hexTile{eDE}{(5.10,-3.25)}{\mu^3(-,e,c)}{\hexProduct{2}
    \hexAttach{-.32}{\hexCup{0}{euler}}\hexAttach{.32}{\hexCup{1}{none}}
    \draw[seam,thin,{Stealth[length=2.3pt]}-{Stealth[length=2.3pt]}] (-.16,.37)--(.16,.37);}
  \hexTile{eEF}{(0,-6.50)}{\mu^2(\mathcal{H}^{\emptyset}_e(-),c)}
    {\hexPair{\hexCylinder{0}{euler}\hexNeck{-.301}}{\hexCapProduct}}
  \hexTile{eFA}{(-5.10,-3.25)}{\mathcal{H}^{\emptyset}_c\Phi^{\emptyset}_e}
    {\hexPair{\hexCylinder{0}{euler}}{\hexCylinder{1}{none}\hexNeck{0}}}
  \foreach \from/\to in {vA/eAB,eAB/vB,vB/eBC,eBC/vC,vC/eCD,
    eDE/vE,vE/eEF,eEF/vF,vF/eFA,eFA/vA}
    \draw[hex arrow] (\from)--(\to);
  \draw[hex arrow] ([xshift=.15cm]eCD.south)--([xshift=-.26cm]vD.north);
  \draw[hex arrow] ([xshift=-.26cm]vD.south)--([xshift=.15cm]eDE.north);
  \hexTile{wB}{(-3.90,9.75)}{\Phi^{\emptyset}_{h,2}}{\hexCylinder{1}{angular}}
  \hexTile{wBC}{(0,9.75)}{\mathcal K^{\emptyset}_W}{\hexCylinder{1}{angular}\hexNeck{0}}
  \hexTile{wC}{(3.90,9.75)}{\mu^2(-,h_2)}
    {\hexProduct{1}\hexAttach{0}{\hexCup{1}{angular}}}
  \draw[hex arrow,draw=incidence] (wB)--(wBC);
  \draw[hex arrow,draw=incidence] (wBC)--(wC);
  \draw[hex boundary] (wB)--(vB);
  \draw[hex boundary] (wBC)--node[midway,right=2pt,text=incidence]
    {$\partial W=\rho^{-1}Z$} (eBC);
  \draw[hex boundary] (wC)--(vC);
  \hexTile{interior}{(0,1.10)}{\mathcal K^{\emptyset}_Z}{
    \begin{scope}[scale=1.30]
      \hexCylinder{1}{euler}
      \foreach \neckX in {-.301,0}
        \draw[hex neck] (\neckX,0) ellipse[x radius=.11,y radius=.19];
    \end{scope}}
  \begin{scope}[shift={(-1.70,-.60)}]
    \path[hex rim,fill=base] (0,-.09) rectangle (.28,.09);
    \node[right] at (.32,0) {$B$};
    \path[hex rim,fill=total] (1.48,-.09) rectangle (1.76,.09);
    \node[right] at (1.80,0) {$M$};
    \fill[incidence] (.14,-.45) circle (1.7pt); \node[right] at (.32,-.45) {$Z$};
    \path[draw=incidence,fill=white,line width=.6pt]
      (1.62,-.37)--(1.70,-.45)--(1.62,-.53)--(1.54,-.45)--cycle;
    \node[right] at (1.80,-.45) {$W$};
    \draw[hex neck] (.25,-.93) ellipse[x radius=.18,y radius=.095];
    \node[right] at (.60,-.93) {finite neck};
    \draw[hex match] (0,-1.36)--(.51,-1.36);
    \node[right] at (.60,-1.36) {matched ends};
  \end{scope}
\end{tikzpicture}
\caption{The hexagon of quilts and their operations.}
\label{fig:hexagon-quilts}
\end{figure}

Let $\mathcal K^{\emptyset}_Z$ be defined by counting the family over the
hexagon with incidence at the Euler cycle $Z$. Then for the chain $W$ bounding $\rho^{-1}Z$ we can define  $\mathcal K^{\emptyset}_W$ by counting over the one parameter family on the top of Figure~\ref{fig:hexagon-quilts}.
Reading off their boundaries gives
\[
 \begin{aligned}
 \partial\mathcal K^{\emptyset}_Z&=\Phi^{\emptyset}_{h,1}+\mathcal{H}^{\emptyset}_{c,Z}+\mu^2(-,h_1)+\mu^3(-,e,c)
                         +\mu^2(\mathcal{H}^{\emptyset}_e(-),c)+\mathcal{H}^{\emptyset}_c\Phi^{\emptyset}_e,\\
 \partial\mathcal K^{\emptyset}_W&=\Phi^{\emptyset}_{h,2}+\mathcal{H}^{\emptyset}_{c,Z}+\mu^2(-,h_2).
 \end{aligned}
\]
Hence
$\mathcal K^{\emptyset}=\mathcal K^{\emptyset}_Z+\mathcal K^{\emptyset}_W$
has degree $-2$ as a map $\Hom(\emptyset,\emptyset[-k-1])\to\Hom(\emptyset,\mathbb{Y})$ and satisfies
\[
 \partial\mathcal K^{\emptyset}=\Phi^{\emptyset}_h+\mu^2(-,h)+\mu^3(-,e,c)
                      +\mu^2(\mathcal{H}^{\emptyset}_e(-),c)+\mathcal{H}^{\emptyset}_c\Phi^{\emptyset}_e .
\]

Define
\begin{gather*}
  \mathcal{Z}_{\emptyset},\mathcal{Z}^{-1}_{\emptyset}:\Hom(\emptyset,T)\to\Hom(\emptyset,T)\\
 \mathcal{Z}_{\emptyset}(v_1,v_2,v_3)
   =(v_1,\ v_2+\mathcal{H}^{\emptyset}_e v_1,\ v_3+\mathcal{H}^{\emptyset}_c v_2+\mathcal K^{\emptyset} v_1).\\
    \mathcal{Z}^{-1}_{\emptyset}(v_1,v_2,v_3)
 =\bigl(v_1,\ v_2+\mathcal{H}^{\emptyset}_e v_1,
 v_3+\mathcal{H}^{\emptyset}_c v_2+
 (\mathcal K^{\emptyset}+\mathcal{H}^{\emptyset}_c\mathcal{H}^{\emptyset}_e)v_1\bigr).
\end{gather*}

By boundary identities for $\mathcal{H}^{\emptyset}_e,\mathcal{H}^{\emptyset}_c,\mathcal K^{\emptyset}$, $D_{\rm cat}\mathcal{Z}_{\emptyset}=\mathcal{Z}_{\emptyset}D_{\rm geom}$. 
For $v=(v_1,v_2,v_3)$, direct substitution gives
\[
 \begin{aligned}
 \mathcal{Z}^{-1}_{\emptyset}\mathcal{Z}_{\emptyset}v
 &=\mathcal{Z}_{\emptyset}\mathcal{Z}^{-1}_{\emptyset}v\\
 &=v+2\bigl(0,\ \mathcal{H}^{\emptyset}_e v_1,
 \mathcal{H}^{\emptyset}_c v_2+
 (\mathcal K^{\emptyset}+\mathcal{H}^{\emptyset}_c\mathcal{H}^{\emptyset}_e)v_1\bigr)=v,
 \end{aligned}
\]
where the last equality uses that we are in characteristic two.

Thus $\Hom(\emptyset,T)$ is acyclic. The same comparison and
Theorem~\ref{st:four} show that $\Hom(\mathbb{Y},T)$ is acyclic too. 
Since the double mapping cone $T$ is generated by $\emptyset$ and $\mathbb{Y}$, the functor $H^0\Hom(-,T)$ vanishes
on $T$. In particular,
$[1_T]=0$, hence $T\simeq0$ in $H^0(\operatorname{Tw}\mathcal C)$.
It follows that $F:\Cone(e)\to \mathbb{Y}$ is an isomorphism in $H^0(\operatorname{Tw}\mathcal C)$, establishing
\eqref{eq:cat_bis}.
\end{proof}

\section{Translated points and cycles in the contact pre-symplectic case}
\label{sec:translated_points_cycles_contact_presympl}

\subsection{Contact pre-symplectic manifolds}
\label{sec:contact_pre-symplectic}

Let $(C^{2k+h},\omega)$ be rank-$2k$ pre-symplectic manifold, i.e.\ $\omega$ is
a closed $2$-form such that $\omega^{k+1}=0$ and $\omega^k\neq 0$ at all points.
Recall that $\cF:=\ker\omega$ is a foliation of rank $h$, called \textbf{characteristic foliation} of $(C,\omega)$.

Analogously to the notion for embedded pre-symplectic manifolds (a.k.a.\
coisotropic) from \cite{Bolle:ContactTypeCoisotropics}, we will say that
$(C,\omega)$ is 
\textbf{of contact type}, or simply \textbf{contact}, if there are $1$-forms
$\alpha_1,\ldots,\alpha_k$ such that $\omega=\d\alpha_i$ for all
$i=1,\ldots, k$ and $\alpha_1\wedge\alpha_2\wedge \ldots \wedge \alpha_h\wedge
\omega^k>0$ at all points.

In such a situation, there are \textbf{Reeb vector fields}
$R_1,\ldots,R_h$ on $C$ defined uniquely by the following identities:
\[
    \alpha_i(R_j)=\delta_{i,j} 
    \, , \quad
    \iota_{R_j} \omega = 0 \, ,
    \quad \text{for all $i$ and $j$.}
\]

\begin{lemma}
    \label{lem:topology_charact_fol_contact-presympl_case}
    The characteristic foliation $\cF$ is spanned by the Reeb vector fields.
    Moreover every path tangent to the characteristic foliation, starting from a point $p_0$ and arriving to a point $p_1$ in the same characteristic leaf, is (topologically) homotopic, among tangent loops and relative endpoints, to a piecewise one that is tangent to one of the Reeb fields at all points (besides the corners).
\end{lemma}

In particular, each such tangent path starting at $p_0$ and ending at $p_1$ can be written as concatenation of following the orbit of $R_1$ from $p_0$ up to time $t_1$, then continuing along that of $R_2$ up to time $t_2$, and so on until the last Reeb field $R_h$ that is followed up to time $t_h$ to reach the destination point $p_1$.
Such a piecewise path will be called \textbf{Reeb-piecewise path}, and the tuple $(t_1,\ldots, t_h)$ will be called its \textbf{period}.

\begin{proof}
    The first assertion is obvious.
    The second follows from the fact that the Reeb vector fields commute pairwise, hence they define a $\bR^h$-action on $M$ by
    \[
        \bR^h \times M \to M \, , 
        \quad 
        (t_1,\ldots,t_h,p)\mapsto \psi_{R_h}^{t_h}\circ \ldots\circ \psi_{R_1}^{t_1}(p) \, ,
    \]
    whose orbits are exactly the characteristic leaves.
    In particular, the leaf through $p_0\in M$ is diffeomorphic to $\bR^h/H_{p_0}$, where $H_{p_0}$ is the stabilizer of $p_0$, which is a closed subgroup.
    The statement about the homotopy class of tangent paths follows.
\end{proof}

\subsection{Hamiltonian diffeomorphisms and translated points and cycles}
\label{sec:contact_pre-symplectic_hamiltonian_diffeomorphisms_translated_points_cycles}

On contact pre-symplectic manifolds, one has the following recipe to produce interesting flows.

\begin{lemma}
    \label{lem:contact-coisotropic_hamiltonians}
    Let $(C,\omega)$ and $\alpha_1,\ldots,\alpha_h$ be as above.
    Then, given any smooth function $H$ on $C$ there is a unique vector field
    $X_H$ on $C$ satisfying the following identities:
    \[
        \iota_{X_H} \omega = - \d H + \sum_{i=1}^h \d H (R_i) \alpha_i    
        \, , \quad 
        \alpha_1(X_H)=\ldots = \alpha_h(X_H)=H \, . 
    \]
\end{lemma}

\begin{proof}
    The last $h$ equations determine uniquely the component of $X_H$ along
    $\langle R_1,\ldots , R_h\rangle$, while the first one its component along
    $\ker\alpha_1\cap \ldots \ker\alpha_h$ where $\omega$ is non-degenerate.
\end{proof}

The flow $\psi_{X_H}^t$ of $X_H$ and its time-$1$ map $\psi_{X_H}^1$ will be called, respectively, \textbf{(contact pre-symplectic) Hamiltonian
flow and diffeomorphism} generated by $H$.

\begin{lemma}
    \label{lem:pullback_one-forms_pre-sympl_hamiltonian}
    Let $\psi_{X_H}^t$ be a  contact pre-symplectic Hamiltonian flow generated by $H$ on the contact pre-symplectic $(C,\omega)$.
    Then, for all $i=1,\ldots,h$ and all times $t$ for which the flow is defined,
    \[
        (\psi_{X_H}^t)^*\alpha_i = \alpha_i + \sum_{j=1}^h f_j(t,\cdot) \alpha_j
    \] 
    where 
    \[
        f_i(t,q)=\int_0^t g_{i,s}(q) \,  e^{\int_s^t \sum_{j=1}^h g_{j,u}(q) \d u} \d s \, ,
        \quad 
        \text{with}
        \quad
        g_{i,t}(q) = (\d H(R_i))( \psi_{X_H}^t(q)) \, .
    \]
    Moreover, these functions satisfy the identity
    \[
        \sum_{i=1}^h f_i(t,\cdot) = e^{\int_0^t\sum_{j=1^h}g_{j,u}\d u} -1 \, .
    \]
\end{lemma}

\begin{proof}
    Let $\alpha_{i,t}:=(\psi_{X_H}^t)^*\alpha_i$. We can then compute that
    \[ 
        \dot{\alpha_{i,t}}= (\psi_{X_H}^t)^*(\cL_{X_H}\alpha_i)=
        (\psi_{X_H}^t)^*\left[\sum_{j=1}^h\d H(R_j) \, \alpha_j\right] =  \sum_{j=1}^h g_{j,t}\,\alpha_{j,t} \, .
    \]
    Using $\alpha_{h,t}$ as reference, we can compute the differences $\beta_{i,t}:=\alpha_{i,t}-\alpha_{h,t}$ for all $i=1,\ldots,h-1$ and obtain that 
    \[ 
        \dot{\beta_{i,t}} = 0 \, , \quad \beta_{i,0}= \alpha_i-\alpha_h \, .
    \]
    In other words, for all $i=1,\ldots , h-1$, the differences $\alpha_{i,t}-\alpha_{h,t}$ are 
    constant in $t\in[0,1]$, and in particular equal to $\alpha_i-\alpha_h$.
    We can hence write 
    \[
        \alpha_{i,t}=\alpha_i + \gamma_t \, , 
        \quad 
        \text{where } \dot{\gamma_t} = G_t \gamma + \rmA_t \,
        \text{ and } \gamma_0=0 \, ,
        \text{ with } G_t=\sum_{j=1}^h g_{j,t} 
        \text{ and } \rmA_t = \sum_{j=1}^h g_{j,t}\alpha_j \, .
    \]
    Now, the differential equation for $\gamma_t$ is linear, which can easily be solved by introducing the integrating factor $e^{-G_t}$. Namely, the equation can be rewritten as 
    \[
        \frac{\partial}{\partial_t}(e^{-G_t}\gamma_t)= e^{-G_t}\rmA_t \, ,
    \]
    and integrating in $t$ and using the initial condition $\gamma_0=0$ leads to
    \[
        \gamma_t = e^{G_t}\int_0^t e^{-G_s}\rmA_s \d s \, .
    \]
    Going back to $\alpha_{i,t}$, we hence get 
    \[
        \alpha_{i,t}=\alpha_i + e^{G_t}\int_{0}^s e^{-G_s}A_s \d s
    \]
    Written in a more explicit form using the definitions of $G_t$ and $A_t$, this becomes
    \begin{align*}
        (\psi_{X_H}^t)^*\alpha_i & \, = \alpha_{i,t} =  \alpha_i + e^{\int_0^t\sum_{j=1}^hg_{j,u}\d u} \sum_{j=1}^h \left(\int_0^t e^{-\int_0^s\sum_{j=1}^hg_{j,u}\d u} g_{i,s}\d s \right) \, \alpha_j \\
        &\, = 
        \alpha_i + \sum_{j=1}^h \left(\int_0^t e^{\int_s^t\sum_{j=1}^hg_{j,u}\d u} g_{i,s}\d s \right) \, \alpha_j 
        = \alpha_i + \sum_{j=1}^h f_j(t,\cdot) \alpha_j  \, . 
    \end{align*}
    This concludes the proof of the first part of the proposition. 

    For the identity in the last part of the statement, we compute that 
    \begin{align*}
        \sum_{i=1}^h f_i(t,\cdot) & \, =
        e^{\int_0^t G_u\d u}\int_0^t G_s e^{-\int_0^sG_u\d u} \d s \\ 
        & \, = e^{\int_0^t G_u\d u} \int_0^t \frac{\partial}{\partial_s}\left(-e^{-\int_0^s G_u \d u}\right)\d s \\
        & \, = e^{\int_0^t G_u\d u} \left[-e^{-\int_0^s G_u \d u}\right]_0^t \\
        & \, = e^{\int_0^t G_u\d u} - 1 \, .
        \qedhere
    \end{align*}
\end{proof}

For a given contact pre-symplectic Hamiltonian flow $\psi^t_{X_H}$, we will call the above time-dependent functions $f_i$ the \textbf{time-dependent stretching factors} of the flow.
For a Hamiltonian diffeomorphisms, we will simply call \textbf{stretching factors} the time-$1$ functions $f_i(1,\cdot)$ of the time-dependent conformal factors of a Hamiltonian flow $\psi_{X_H}^t$ with $\phi=\psi_{X_H}^1$.

\bigskip

Consider now the following symplectic manifold, which we will call
\textbf{symplectization} of $(C,\omega)$:
\[
    (\cS C,\Omega) := \Big((\bR_{>0})^h \times C , \, \sum_{i=1}^h \d(r_i \alpha_i) \Big) \, , 
    \quad \text{with }r_i\in \bR_{>0}\,  .
\]
Note that $C$ admits a lift to $\cS C$, namely $C_\cS:= \{r_i=\frac{1}{h} \mid i=1,\ldots , h\}\subset \cS C$, which satisfies that $\Omega\vert_{C_{\cS}}=\omega$.
We will refer to $C_\cS$ simply as the \textbf{natural lift} of $C$ to the symplectization $\cS C$.

\begin{lemma}
    \label{lem:contact_pre-symplectic_hamiltonian_flows_lift}
    Let $\psi_{X_H}^t$ be a contact pre-symplectic Hamiltonian flow on a contact
    pre-symplectic manifold $(C,\omega)$.
    Then, the Hamiltonian flow $\psi_{X_K}^t$ on $(\cS C , \Omega)$ generated by the Hamiltonian $K=H\cdot (\sum_{i=1}^h r_i)$ on $(\cS C,\Omega)$ has the form
    \[
        \psi_{X_K}^t(r_i,q) = \Big(r_i- \frac{f_i(t,q)}{1+\sum_{j=1}^h f_j(t,q)} \cdot \big(\sum_{j=1}^h r_j\big) \,  , \; \psi_{X_H}^t(q) \Big) \, ,
    \]
    where the $f_i$'s are the time-dependent stretching factors of the Hamiltonian flow.
\end{lemma}

\begin{remark}
    \label{rmk:hamiltonian_lifts_preserve_liouville_form}
    A straightforward explicit computation shows that $\psi_{X_K}^t$ is not only symplectic (because Hamiltonian) but also preserves the canonical Liouville form $\sum_{j=1}^h r_i \alpha_i$ on $\cS C$.
\end{remark}

\begin{proof}
    On $(\cS C,\Omega)$, the Hamiltonian $K$ generates
    the Hamiltonian vector field 
    \[
        X_{K}= - \Big(\sum_{i=1}^h r_i\Big)\Big(\sum_{i=1}^h \d
    H(R_i) \partial_{r_i}\Big) + X_H \, .
    \]
    The component along $C$ of its flow obviously satisfies the desired formula.
    Then, reusing the functions $g_{i,t}$ from \zcref{lem:pullback_one-forms_pre-sympl_hamiltonian}, the $r_i$-coordinates of the flow satisfy the differential equation 
    \[
        \dot{r_{i,t}}=-(\sum_{j=1}^hr_{j,t})\d H(R_i)\circ \psi_{X_H}^t = -(\sum_{j=1}^hr_{j,t})g_{i,t} \, ,
    \]
    with initial conditions $r_{i,0}=r_i$ for all $i=1,\ldots,h$.
    
    Now, this implies that the sum $R_t:=\sum_{j=1}^h r_{i,t}$ satisfies the differential equation $\dot{R_t}=-G_tR_t$, where $G_t=\sum_{j=1}^hg_{i,t}$.
    Hence, as the initial condition is $R_0=\sum_{j=1}^hr_i$, we get $R_t=e^{-G_t}(\sum_{j=1}^hr_i)$.

    Substituting this into the differential equation $\dot{r_{i,t}}=-R_t g_{i,t}$ for $r_t$ gives 
    \[
        \dot{r_{i,t}} = -e^{-G_t}g_{i,t}\, \Big(\sum_{j=1}^hr_i\Big) \, ,
   \]
    which we can solve by integrating on $t$ and with the initial condition $r_{i,0}=r_i$ to find
    \[
        r_{i,t}= r_i - (\sum_{j=1}^h r_j)\int_0^t e^{-G_s}g_{i,s}\d s \, .
    \]
    By the definition of $G_t$, that of $f_{i}(t,\cdot)$ and lastly the identity from \zcref{lem:pullback_one-forms_pre-sympl_hamiltonian}, we conclude.
\end{proof}

All of the above discussion holds with \textbf{time-dependent Hamiltonians} $H\colon [0,1]\times C \to \bR$ (that can be $1$-periodic or not).
In particular, a time-dependent Hamiltonian $H$ on $C$ generates a contact pre-symplectic Hamiltonian flow on $\psi_{X_H}^t$ on $C$, which can be ``lifted'' (in the sense of \zcref{lem:contact_pre-symplectic_hamiltonian_flows_lift}) to a honest Hamiltonian flow $\psi_{X_K}^t$ of the time dependent Hamiltonian $K$ on $\cS C$ defined as in \zcref{lem:contact_pre-symplectic_hamiltonian_flows_lift}.

\begin{example}
    \label{exa:contact_case}
    In the case where $h=1$, $\omega=\d\alpha$ and $\alpha$ is a contact form on $C$.
    Moreover, the above $\psi_{X_H}^t$ just reduce to the classical notion of contact Hamiltonian flows explained e.g.\ in \cite[Section 2.3]{Geiges_IntroContactTopo_Book}.
    (Note that the stretching factor $f$ in this case is not exactly what is usually called ``conformal factor'' in the literature, i.e.\ the function $g$ such that $\phi^*\alpha=e^g\alpha$, but one simply has $f=e^g-1$.)
    There is moreover the following difference between the honest contact case (i.e.\ for $h=1$) and the case of $h\geq 2$. 
    In the contact case, any contactomorphism isotopic to the identity is the time-$1$ map of a contact Hamiltonian isotopy.
    In our pre-symplectic setting, one can similarly consider diffeomorphisms $\phi$ of $C$ such that
    \[
        \phi^*\alpha_i=\alpha_i + \sum_{j=1}^h f_j \alpha_j 
        \quad
        \text{ for all } i=1,\ldots,h \, ,
    \]
    which could perhaps be called \textbf{corank-$h$ contactomorphism}.
    However, it is in general not true that a smooth family $\phi_t$ of such corank-$h$ contactomorphisms, with $h\geq 2$, is in fact a contact pre-symplectic Hamiltonian isotopy: the main issue is that, if $X_t$ is the vector field generating $\phi_t$, in general $\alpha_i(X_t)$ will depend on $i$, whereas for contact pre-symplectic Hamiltonian isotopies it does not.
    This being said, from the computations in the above proof one can see that those isotopies satisfying that $\alpha_i(X_t)$ is independent of $t$ \emph{are} Hamiltonian, generated exactly by the time-dependent function $\alpha_i(X_t)$.
\end{example}

\bigskip

Consider now a contact pre-symplectic Hamiltonian diffeomorphism $\phi$ generated by a time-dependent Hamiltonian $C$ on the contact pre-symplectic manifold $(C,\omega)$.

\begin{definition}
    \label{def:translated_points_contact_presympl}
    A \textbf{translated point} of $\phi$ is a point $p\in C$ such that $\phi(p)$ is in the same characteristic leaf as $p$ and, for all $i=1,\ldots,h$, the stretching factors $f_i$ vanish at the point $p$.
\end{definition}

\begin{remark}
    \label{rmk:translated_points_honest_contact_case}
    In the case of $h=1$, vanishing of the stretching factors is equivalent to vanishing of the conformal factor (i.e.\ the function $g$ such that $\phi^*\alpha=e^g\alpha$).
\end{remark}

We now define the notion of non-degenerate translated point:

\begin{definition}
    \label{def:translated_point_non-degenerate}
    A translated point $p$ of $\phi$ is called \textbf{non-degenerate with respect to a Reeb piecewise path $\gamma$} of period $(t_1,\ldots,t_h)$, starting at $\phi(p)$ and ending at $p$, if the only vector $v\in T_pC$ satisfying that $\d f_i (v)=0$ for all $i=1,\ldots,h$ and that $\d_p(\psi_{R_h}^{t_h}\circ \ldots \circ \psi_{R_1}^{t_1}\circ \phi)(v)=v$ is the zero vector. 
    A translated point $p$ is moreover called \textbf{non-degenerate} if it is non-degenerate with respect to all such Reeb piecewise paths.
\end{definition}

We have the following reinterpretation in terms of intersections of $C$ with its translation via the Hamiltonian lift of $\phi$ in the symplectization $\cS C$.

\begin{proposition}
    \label{prop:translated_points_as_leafwise_intersections}
    Let $(C,\omega)$ be a contact pre-symplectic manifold of rank $2k$, with $\cF=\ker\omega$ of rank $h$. 
    Consider also a contact pre-symplectic Hamiltonian diffeomorphism $\phi$ of $(C,\omega)$.
    Then, its Hamiltonian diffeomorphism lift $\Phi$ to the symplectization $\cS C$ satisfies the following property:
    translated points of $\phi$ on $(C,\omega)$ are in bijective correspondence with the leafwise intersection points of $\Phi(C_\cS)$ with $C_\cS$, where $C_\cS:= \{r_i=\frac{1}{h} \mid i=1,\ldots , h\}\subset \cS C$ is the natural lift of $C$ to $\cS C$.

    \noindent
    Moreover, under this correspondence the non-degenerate translated points of $\phi$ correspond to non-degenerate leafwise intersections of $\Phi(C_\cS)$ with $C_\cS$.
\end{proposition}

\begin{proof}
    Points of $C_\cS$ can be written (by definition) as $p=(1/h,\ldots, 1/h,q)$ with $q\in C$.
    Then, according to \zcref{lem:contact_pre-symplectic_hamiltonian_flows_lift} we have that
    \[
        \Phi(p)=\Big(\frac{1}{h}-\frac{f_1(q)}{1+\sum_{j=1}^h f_j(q)}, \, \ldots ,\, \frac{1}{h}-\frac{f_h(q)}{1+\sum_{j=1}^h f_j(q)}, \, \phi(q) \Big) \, .
    \]
    Now, such a point belongs to $C_\cS$ if and only if $f_i(q)=0$ for all $i=1,\ldots , h$.
    By \zcref{lem:pullback_one-forms_pre-sympl_hamiltonian}, this is equivalent to $\phi^*\alpha_i=\alpha_i$ for all $i=1,\ldots,h$.

    As far as the last claim is concerned, we recall from \zcref{sec:leafwise_intersection_cycles} that \cite[Definition in Section 2.4]{Ziltener:CoisotropicLeafwiseFixedPoints} calls a leafwise intersection point $p$ of $C$ and $\Phi(C_\cS)$ non-degenerate if for all paths $\gamma$ from $p\in C_\cS$ to $\Phi(p)\in \Phi(C_\cS)$ that is entirely contained in the leaf of $C_\cS$ passing through $p$ we have that the only $u\in (T_p C_\cS\cap T_p (\Phi(C_\cS)))/\cF_p$ satisfying that $\hol_{\cF,\gamma} \circ \pr_{p} u =\pr_{\Phi(p)} \circ \d \Phi(u)$ is the zero vector $u=0$, where $\cF$ is the characteristic foliation of $C_\cS$, $\hol_{\cF,\gamma}$ is its linear holonomy along $\gamma$, and $\pr_q\colon T_q C_\cS \to T_q C_\cS / \cF_q$ is the standard projection for all $q\in C_\cS$.
    Now, according to the description of the fundamental group of the characteristic leaves from \zcref{lem:topology_charact_fol_contact-presympl_case}, this amounts to asking the same for all $\gamma$ which is a piecewise Reeb-path with, say, periods $(t_1,\ldots,t_h)$.
    In this case, the holonomy is effectively realized by the differential of $\psi_{R_h}^{t_h}\circ \ldots, \psi_{R_1}^{t_1}$.
    Moreover, recall also that the first $(r_1,\ldots,r_h)$ components of $C_\cS$ are constant, hence $u=(0,\ldots, 0 , v)$ with $v\in T_q C$.
    Lastly, one can compute that 
    \[
    \d \Big(\frac{f_i}{1+\sum_{j=1}^h f_j}\Big) = \frac{\d f_i}{1+\sum_{j=1}^h f_j} - f_i\frac{\sum_{j=1}^h \d f_j}{(1+\sum_{j=1}^h f_j)^2} \, ,
    \]
    which at points $q\in C$ so that $f_1(q)=\ldots=f_h(q)=0$ just reduces to $\d_q f_i$.
    Hence, we get that the condition $\hol_{\cF,\gamma}\circ \pr_p  u= \pr_{\Phi(p)}\circ \d \Phi(u)$ is equivalent to $\d f_i (v)=0$ for all $i=1,\ldots , h$ and $\d_p(\psi_{R_h}^{t_h}\circ \ldots, \psi_{R_1}^{t_1}\circ \phi)(v)=v$, as desired.
\end{proof}

\begin{example}
    \label{exa:translated_points_contact_case}
    Following up on the situation of \zcref{exa:contact_case}, in the case where $h=1$ which just reduces to a presymplectic manifold $(C,\omega)$ where $\omega=\d\alpha$ and $\alpha$ is a contact form, then the above notion of translated point is the one introduced in \cite{Sandon_CHNonSqueezingR2nS1,Sandon_TranslatedPointsContactEuclideanSpace} and much studied afterwards.
    Indeed, it is not hard to see that critical points of the stretching factor are the same as critical points of the conformal factor used in the definition in \cite{Sandon_CHNonSqueezingR2nS1,Sandon_TranslatedPointsContactEuclideanSpace}.
\end{example}

\bigskip

Analogously to the notion of ``(cyclic) flat translated chains'' for contactomorphisms isotopic to the identity from \cite{MazzucchelliSandon_FlatTranslatedChains} we define the following:
\begin{definition}
    \label{def:translated_cycles_contact_presympl}
    Let $(\phi_i)_{i\in\bZ/k\bZ}$ be a cycle of Hamiltonian diffeomorphisms $\phi_i$ of a contact pre-symplectic manifold $(C,\omega)$.
    A \textbf{translated cycle} of $(\phi_i)_{i\in\bZ/k\bZ}$ is a cycle of points $(p_i)_{i\in\bZ/k\bZ}$ of $C$ such that $\phi_i(p_i)$ is in the same characteristic leaf as $p_{i+1}$ and the conformal factors $f_1^i,\ldots , f_h^j$ of $\phi_i$ all vanish at $p_i$.
\end{definition}
A note on nomenclature, in comparison with that of \cite{MazzucchelliSandon_FlatTranslatedChains}. 
First, we call them directly cycles instead of cyclic chains; this is consistent (via \zcref{prop:translated_cycles_as_shifted_leafwise_intersection_cycles} below) with the fact that our approach is ``cyclic by design'' as it relies on quilted Floer homology.
Secondly, we omit the word ``flat'' as we do not look at non-flat translated cycles. 

We can also define non-degenerate translated cycles, as follows:
\begin{definition}
    \label{def:translated_cycles_non-degenerate}
    A translated cycle $(p_i)_{i\in\bZ/k\bZ}$ of $(\phi_i)_{i\in\bZ/k\bZ}$ is called \textbf{non-degenerate with respect to a cycle $(\gamma_i)_{i\in I}$ of Reeb-piecewise paths $\gamma_i$}, of periods $(t_1^i,\ldots,t_h^i)$, each starting at $\phi_i(p_i)$ and ending at $p_i$, if only the zero vector $(v_i)_{i\in \bZ/k\bZ}\in \oplus_{i\in \bZ/k\bZ} (T_{p_i}C \cap T_{p_i}(\phi_i^{-1}(C)))$ satisfies the following identity: 
    for all $i\in \bZ/k\bZ$, $\d f_{j}^i (v_i)=0$ for all $j=1,\ldots, h$, where $(f_{j}^i)_{j=1,\ldots,h}$ are the stretching coefficients of $\phi_i$, and $\d_p(\psi_{R_h}^{t_h^i}\circ \ldots \circ \psi_{R_1}^{t_1^i}\circ \phi_i)(v_i)=v_i$. 
    A translated cycle $(p_i)_{i\in\bZ/k\bZ}$ is moreover called \textbf{non-degenerate} if it is non-degenerate with respect to all such Reeb-piecewise paths.
\end{definition}

Similarly to \zcref{prop:translated_points_as_leafwise_intersections} we have the following:
\begin{proposition}
    \label{prop:translated_cycles_as_shifted_leafwise_intersection_cycles}
    Let $(C,\omega)$ be a contact pre-symplectic manifold of rank $2k$, with $\cF=\ker\omega$ of rank $h$. 
    Consider also a cycle $(\phi_i)_{i\in\bZ/k\bZ}$ of contact pre-symplectic Hamiltonian diffeomorphism of $(C,\omega)$.
    Then, its lift to a cycle $(\Phi_i)_{i\in\bZ/k\bZ}$ of Hamiltonian diffeomorphisms of the symplectization  $\cS C$ satisfies the following property:
    translated cycles of $(\phi_i)_{i\in\bZ/k\bZ}$ on $(C,\omega)$ are in bijective correspondence with the shifted leafwise intersection cycles of $(C_\cS;(\Phi_i)_{i\in\bZ/k\bZ})$, where $C_\cS\subset \cS C$ is the natural lift of $C$ to $\cS C$.

    \noindent
    Moreover, under this correspondence the non-degenerate translated points of $\phi$ correspond to non-degenerate leafwise intersections of $\Phi(C_\cS)$ with $C_\cS$.
\end{proposition}

\begin{remark}
    \label{rmk:translated_points_from_cycles}
    As for the case of leafwise intersection cycles and points described in \zcref{sec:leafwise_intersection_cycles},
    we point out that translated cycles of length $1$, i.e.\ with $k=1$, simply reduce to translated points.
    Hence, we could have formulated and proved everything in terms of cycles directly, but we decided to start by spelling out the case of translated points first as this already is a new notion in the general contact pre-symplectic setup, and allows to avoid the notational burden of the additional index $i\in \bZ/k\bZ$.
\end{remark}

\subsection{Proof of the lower bounds on translated points and cycles}
\label{sec:proof_lower_bounds_translated_points_cycles}

\subsubsection*{The contact pre-symplectic case}

With all the setup described above and the results on leafwise intersection points and cycles proved previously, the proof of \zcref{thm:intro_translated_cycles_presympl_hamiltonians} is now almost immediate. Namely, \zcref{item:thm_intro_translated_cycles_presympl_hamiltonians__regular_case} 
follows from Property \eqref{eqn:generators} (with $\cC_2$ the Hamiltonian perturbation\footnote{In this case, we identify canonically the leaf spaces of $\cC_2$ with those of $\cC_1$ as explained in the introduction.} 
of $\cC_1$, $\cL$ empty and $\Phi=\Id$) in \zcref{sec:intro} and \zcref{prop:translated_cycles_as_shifted_leafwise_intersection_cycles}. \zcref{item:thm_intro_translated_cycles_presympl_hamiltonians__C0-small_case} follows directly from \cite[Theorem 1]{Ziltener_LeafwiseIntersectionsC0SmallDisplacements}  and \zcref{prop:translated_points_as_leafwise_intersections}. 
The proof of the remaining part, namely \zcref{it:weakly-exact-translated-cycles}, requires on the other hand an argument, hence we treat it explicitly now.

\par\medskip
\noindent\emph{Proof of \zcref{it:weakly-exact-translated-cycles} of \zcref{thm:intro_translated_cycles_presympl_hamiltonians}.}
Let $\omega_B$ be the reduced symplectic form, so that
$\pi^*\omega_B=\Omega|_C=\omega$.
Write $\Omega_X=\bigoplus_i(-\omega_B\oplus\Omega)$.
By Remark~10, folding the $k$ pairs of correspondences gives
\[
  HF_*(L_C^t,L_C,\ldots,L_C^t,L_C;\mathbb K)
  \cong HF_*(L_0,L_1;\mathbb K),\qquad
  L_0=L_C^k,\quad L_1=\sigma(L_0)\subset X=(B^-\times W)^k,
\]
where $\sigma((b_i,x_i)_i)=(b_i,x_{i+1})_i$ and all indices are cyclic.
At zero Hamiltonian, forgetting the base coordinates identifies the clean intersections:
\[
  N=L_0\cap L_1
  \cong \underbrace{C\times_B\cdots\times_B C}_{k\ \mathrm{factors}}
  =\{(x_i)_i\in C^k\mid \pi(x_0)=\cdots=\pi(x_{k-1})\}.
\]

By Lemma~\ref{lem:topology_charact_fol_contact-presympl_case}, the commuting Reeb flows induce a transitive $\mathbb R^h$-action
on each fibre $F$. Its orbit map pulls $\alpha_j$ back to the $j$-th
coordinate one-form. Since $F$ is compact and the Reeb fields frame
$TF$, the stabilizer is the full lattice of periods
$(\int_\gamma\alpha_j)_{j=1}^h$ of loops $\gamma$ in $F$.
These periods are unchanged when a loop is transported along a path in
$B$, since each $d\alpha_j=\pi^*\omega_B$ vanishes on the swept cylinder.
Thus the lattice is independent of the fibre. Choosing a basis identifies
the quotient of $\mathbb R^h$ by this lattice with $T^h$, making $\pi$
a principal $T^h$-bundle. In particular,
\[
  C\times (T^h)^{k-1}\longrightarrow N,\qquad
  (x,g_1,\ldots,g_{k-1})\longmapsto
  (x,x\cdot g_1,\ldots,x\cdot g_{k-1})
\]
is a diffeomorphism by freeness and transitivity on each fibre.

We claim that every strip with boundary on $(L_0,L_1)$ and constant
ends in $N$ has zero symplectic area. Represent such a strip by a square
$u=(v_i,w_i)_i\colon [0,1]^2\to X$, constant on each of $s=0,1$, with
$u(s,j)\in L_j$ for $j=0,1$. By prepending a path in $N$ independent
of $t$, we may assume that $w_i(0,t)=x$ for all $i$, without changing
the area. Indeed, the initial points all lie in one connected fibre.
The boundary conditions read
\[
  v_i(s,0)=\pi(w_i(s,0)),\qquad
  v_i(s,1)=\pi(w_{i-1}(s,1)).
\]
Lift $v_i$ to $\widetilde v_i\colon[0,1]^2\to C$ with these prescribed
lifts on $t=0,1$ and with $\widetilde v_i(0,t)=x$. Such a lift exists
since the pullback bundle is trivial and the square retracts onto these
three edges. Glue the $w_i$ cyclically along the oppositely oriented
$\widetilde v_i$. The resulting annulus in $W$ is constant on the
$s=0$ boundary, and its $s=1$ boundary lies in a single fibre. Capping
the constant boundary gives a piecewise smooth leafwise disc $D$.
Since $\Omega|_C=\pi^*\omega_B$, we obtain
\[
  \int u^*\Omega_X
  =\sum_i\left(\int w_i^*\Omega-\int v_i^*\omega_B\right)
  =\int_D\Omega=0,
\]
where the last equality is precisely (C2) with $\tau=0$.

By Lemma~\ref{lem:lic-floer-hypotheses} both Lagrangians are weakly exact, so disc and sphere
bubbling are excluded. In the clean intersection normal form, $L_0$
is the zero section and $L_1$ the conormal of $N$. Choose a Morse
function $f$ on $N$ and perturb by $\varepsilon f$, pulled back by
the tubular and cotangent projections and cut off outside the chart.
For small $\varepsilon>0$ all chords are constant at critical points of
$f$. The area calculation and the energy identity give
$E(u)\leq\varepsilon\operatorname{osc}(f)$ for every Floer strip.
Consequently all strips stay in the chart for small $\varepsilon$,
by the monotonicity estimate for strips crossing a fixed neighbourhood
of $N$. Thus the full complex computes local Floer homology. Every strip has weight
$T^{\int u^*\Omega_X}=1$ in the area convention. Any additional end
normalizations can be absorbed by rescaling the generators over $\mathbb K$. By Po\'zniak's clean intersection theorem
\cite[Theorem~3.4.11]{Pozniak1999}, suppressing gradings, we obtain
\[
  HF_*(L_0,L_1;\mathbb K)
  \cong H_*(N;\mathbb F_2)\otimes_{\mathbb F_2}\mathbb K.
\]
Since the total Betti number $b(T^h)=2^h$, the K\"unneth formula gives
\[
  \dim_{\mathbb K}HF_*(L_0,L_1;\mathbb K)
  =b(N)=b(C)\,b(T^h)^{k-1}=2^{h(k-1)}b(C).
\]
\hfill
\qedsymbol

\subsubsection*{The Lagrangian lift in the symplectization}
\label{sec:model}

We now turn to flat translated chains under a sequence of contactomorphisms. Let
$\pi\colon Y^{2n+1}\to B^{2n}$ be the prequantization bundle, with
$\d\alpha=\pi^*\omega_B$, and set
\[
  C=\{1\}\times Y\subset(\cS Y,\Omega)
  =\bigl(\mathbb R_{>0}\times Y,\d(r\alpha)\bigr),\qquad
  L_Y=\{(\pi(y),(1,y)):y\in Y\}\subset B^-\times\cS Y .
\]
For $\bfC=(C,\ldots,C)$ of length $k$, the folded pair of
Section~\ref{sec:leafwise_intersection_cycles} is
\[
  L_0=L_Y^k,\qquad L_1=\sigma(L_0)
  \quad\text{in}\quad \mathcal X_{\bfC}=(B^-\times\cS Y)^k .
\]
We first verify monotonicity and compactness for this pair and its
quilts. We then move $L_0$ by the lifted contact isotopies to recover
the flat translated chains as intersections.

\begin{lemma}
\label{lem:flat-lift-monotonicity}
The coisotropic $C$ satisfies \textup{(C1)--(C3)} with
$\tau=1/\tau_B$, and
\[
  N_C=N_{L_Y}=N_{L_0}=N_{L_1}=2N_B.
\]
Moreover, $c_1(T\cS Y)$ vanishes on $\pi_2(\cS Y)$.
\end{lemma}

\begin{proof}
Retract a leafwise disc $u$ to $Y$. Its projection to $B$ has
constant boundary and hence defines a sphere class $A$.
Stokes' theorem and the splitting $\ker\alpha\cong\pi^*TB$ give
\[
  \int u^*\Omega=\omega_B(A),\qquad \mu_C(u)=2c_1(TB)(A).
\]
Indeed, in a horizontal trivialization over the disc the Reeb
direction along the boundary contributes no additional Maslov index.
Conversely, any sphere class in $B$ can be represented by a disc
with constant boundary and lifted over the disc to $Y$. Its boundary
lies in a single fibre. Thus $N_C=2N_B$. The same minimal Maslov number for the lift
and the two products follows from Lemma~\ref{lem:lic-floer-hypotheses}.

Finally, a sphere in $Y$ projects to a class of zero $\omega_B$-area
since $\pi^*\omega_B=\d\alpha$. Its Chern number vanishes by
monotonicity, and $T\cS Y\cong\mathbb C\oplus\pi^*TB$ gives the claim.
\end{proof}

\subsubsection*{Compactness for strips and quilts}

The only difference between (quilted) Floer theories in a symplectic manifold with convex boundary (including closed manifolds)  and (quilted) Floer theories in $\mathcal{S}Y$ is that curves might escape to the concave end. 
Nevertheless, we can use an index argument as the one in e.g.\ \cite[Section 3.3]{Uebele_PeriodicReebFlows} to exclude this possibility.

\begin{lemma}
\label{lem:flat-negative-end-compactness}
In the $0$ and $1$ dimensional moduli spaces 
 the images of all curves with bounded energy stays in a
fixed compact set. This holds for the strips defining the differential,
continuation maps and chain homotopies, for the fixed-width quilts
used in Theorem~\ref{thm:lic-spherical}, and after compactly supported
Hamiltonian isotopies of either boundary Lagrangian.
\end{lemma}

\begin{proof}
The maximum principle bounds each radial coordinate from above.
Below the seams, boundary values, asymptotes and perturbations,
Stokes' theorem bounds the total Reeb action at a regular slice
$r=r_0$ by $E(u)/r_0$, hence bounds the Hofer energy of the negative tail.

Suppose a bounded-energy sequence escapes in one factor. By the
interior compactness argument of \cite[Theorem 10.2]{BourgeoisEliashbergHoferWysockiZehnder_SFTCompactness},
the top level acquires an interior negative puncture. The boundary
and seams stay compact. Each strip or $\cS Y$-patch is a disc with
boundary punctures, so the pinched circle bounds a disc in that
patch and its asymptotic Reeb orbit $\gamma$ is contractible in $Y$.
After separating Floer breaking, the component carrying the boundary
remains connected. On any additional interior bubble the Hamiltonian
term disappears. Exactness and positivity of energy exclude a
symplectization component with only negative punctures, and an
unpunctured sphere in $\cS Y$ is constant.

A capping disc for $\gamma$ projects to a sphere $A_\gamma$ in $B$ with
$\omega_B(A_\gamma)=\int_\gamma\alpha>0$. Thus $N_B=\infty$ already
rules out escape. Otherwise the capping index is well defined by
Lemma~\ref{lem:flat-lift-monotonicity}, and the computation in \cite[Lemma 5.9]{BaeKangKim_RabinowitzPrequantizationAndGysinSeq}
gives
\[
  \mu_{\mathrm{RS}}(\gamma)=2c_1(TB)(A_\gamma)\geq 2N_B,\qquad
  \mu_{\mathrm{CZ}}^-(\gamma)=\mu_{\mathrm{RS}}(\gamma)-n\geq 2N_B-n .
\]
The correction $n$ is half the dimension of the Morse--Bott family
of unparametrized orbits. This is also the lower index bound for a
small nondegenerate perturbation in a bounded action range.

Allowing the puncture and its asymptotic orbit to vary, the Fredholm
index loss in complex dimension $n+1$ is at least
\begin{equation}
\label{eq:flat-puncture-index-loss}
  \mu_{\mathrm{CZ}}^-(\gamma)+(n+1)-3
  =2c_1(TB)(A_\gamma)-2\geq2 .
\end{equation}
Indeed, the excision in \cite[Lemma 3.6 and Corollary 3.7]{Uebele_PeriodicReebFlows}
takes place in an interior disc. It leaves the Lagrangian boundary
conditions, seams and incidences on $B$ or the compact seams unchanged.
The other factors extend across the puncture. If several factors
escape, excise in each separately. Coincidence of puncture positions
can only lower the dimension.

Let $d\leq1$ be the original cut-down dimension, including all family
parameters. By \eqref{eq:flat-puncture-index-loss}, the expected dimension
of the top level is at most
\[
  d-\sum_\gamma\bigl(2c_1(TB)(A_\gamma)-2\bigr)<0 .
\]
The punctured component meets the compact region where the Hamiltonian
perturbations vary freely. Generic data exclude it, independently of
regularity for multiply covered curves in the lower levels.

Finally, the ambient product is spherically monotone with minimal
Chern number $N_B$, and the boundary and seam Lagrangians have minimal
Maslov number $2N_B\geq4$. The usual dimension bounds exclude sphere
and disc bubbling here, also for the marked counts as in
Section~\ref{sec:lic-spherical}. This leaves ordinary breaking and the
prescribed degenerations of the parameter families.
\end{proof}

\subsubsection*{The Floer rank and the lower bound}

Now the group
\[
  \HF(Y,k):=\HF(L_0,L_1;\mathbb K)
\]
is well defined and invariant under compactly supported Hamiltonian
isotopies of either Lagrangian. With the regularity and gluing of
Proposition~\ref{prop:cat}, the rank calculation of
Theorem~\ref{thm:lic-spherical} for $\bfC$ gives
\[
  \dim\HF(Y,k)=2^k\dim\ker m_e .
\]

\begin{proof}[Proof of Theorem~\ref{thm:main}]
Write $\phi_i^*\alpha=e^{g_i}\alpha$. Cut off the sum of the lifted
Hamiltonians outside a compact neighbourhood of the trace of $L_0$.
By Lemma~\ref{lem:contact_pre-symplectic_hamiltonian_flows_lift}
the resulting image $L_0'$ is parametrized by
\[
  (p_i)_i\longmapsto
  \bigl(\pi(p_i),(e^{-g_i(p_i)},\phi_i(p_i))\bigr)_i .
\]
Membership in $L_1$ gives exactly the flat chain equations
$g_i(p_i)=0$ and $\pi\phi_i(p_i)=\pi(p_{i+1})$ for all $i$.
For flat chains, nondegeneracy means that the linearized equations
\[
  \d g_i(v_i)=0,\qquad
  \d(\pi\circ\phi_i)(v_i)=\d\pi(v_{i+1})
\]
have only the zero solution. Thus $L_0'$ meets $L_1$ transversely,
and Hamiltonian invariance gives
\[
  \#\text{flat translated points }(\phib)=\#(L_0'\cap L_1)
  \geq\dim\HF(L_0',L_1)=\dim\HF(Y,k)
  =2^k\dim\ker m_e .\qedhere
\]
\end{proof}

\section{Intersections of regular coisotropics with distinct leaf spaces}
\label{sec:surgery_regular_coisotropics}

The primary purpose of this section is to give a proof of \zcref{thm:intro_coisotropic_surgery} about the existence of a construction of regular coisotropic submanifolds generalizing Polterovich's Lagrangian surgery \cite{Polterovich_LagrangianSurgery} and its consequence on the regular coisotropic category introduced in Section \ref{sec:regular_coisotropic_category}.

In \zcref{sec:2-category_CoisM} we lastly explain more in detail the $2$-category structure of the category $\Cois(M)$ of regular coisotropic (c.f.\ \zcref{rem:cois-action}).

\subsection{A canonical immersed Lagrangian correspondence}
\label{sec:canonical_immersed_lagrangian_correspondence}

We first start by recalling a general statement about transverse intersections of regular coisotropics and (immersed) Lagrangian correspondences.

\begin{lemma}[{Regular case in \cite[Theorem 3.12]{Qin_ShiftedSymplectic}}]
    \label{lem:canonical_correspondence_is_immersed_lagrangian}
    Let $C,C'$ be two regular coisotropics in $(M,\omega)$, and $\pi\colon C \to B$ and $\pi'\colon C'\to B'$ the respective projections onto the leaf spaces of their characteristic foliations.
    Assume moreover that $C$ and $C'$ intersect transversely along a closed submanifold $N$.
    Then, 
    \begin{equation}
    \label{eqn:canonical_lagrangian_correspondence}
        L_{C,C'}:= \{(l',l)\in (B')^-\times B \mid \exists p\in N , \, \pi(p)=l , \, \pi'(p)=l' \} 
    \end{equation}
    is an immersed Lagrangian submanifold, image of $(\pi',\pi)\vert_N \colon N \to (B')^-\times B$.
\end{lemma}

\noindent
We will refer to such $L_{C,C'}$ as \textbf{canonical Lagrangian correspondence from $C'$ to $C$}.

As the language in \cite{Qin_ShiftedSymplectic} is that of shifted symplectic geometry, we reprove the above with a direct argument.

\begin{proof}
Let's start by proving that the differential of $(\pi',\pi)\vert_N \colon N \to (B')^-\times B$ is injective.
Assume that there are $n\in N$ and $v\in T_nN$ such that $\d_n\pi'(v)+\d_n\pi(v)=0$.
As these two summands live in different tangent spaces, of $B$ and of $B'$ respectively, this amounts to say that $\d_n\pi(v)=\d_n\pi'(v)=0$.
Now, this means that $v$ is tangent to the characteristic foliations of both $C$ and $C'$.
However, this is not possible unless $v=0$.

Indeed, if $v$ is any non-zero vector tangent to the characteristic foliation of $C$, then there must be $u\in TM$ with $\omega(v,u)>0$ by non-degeneracy of $\omega$.
Then we can decompose $u=u_C+u_{C'}\in TC+TC'=TM$.
However, as $v\in \ker(\omega\vert_C)$, we have $\omega(v,u_C)=0$, which then forces $\omega(v,u_{C'})>0$.
This means that such a $v$ cannot belong to the characteristic foliation of $C'$ at the same time.

This concludes the proof of the fact that $(\pi',\pi)\vert_N$ is an immersion.

\medskip

Let's now pass to prove that the image of $\d(\pi',\pi)\vert_N$ is made of Lagrangian subspaces of $(B')^-\times B$.
For this, consider $n\in N$ and $v,u\in T_nN$.
Then,
\begin{equation}
\label{eqn:same_omega_bases_on_intersection}
\omega(v,u)=\omega_{\cL_{C}}(v,u)=\omega_{\cL_{C'}}(v,u) \, ,
\end{equation}
by definition of coisotropic and the fact that $N\subset C\cap C'$.
Here, $\omega_{B}$ and $\omega_{B'}$ denote the symplectic forms naturally induced on the leaf spaces $B$ and $B'$ by reduction of $\omega$ on $C$ and $C'$ respectively.

Now, the image of $\d(\pi,\pi')\vert_N$ is made exactly of vectors of the form $w:=\d_n\pi(v)+\d_n\pi'(v)$ for $n\in N$ and $v\in T_n N$.
For a pair $w_1=\d_{n}\pi(v_1)+\d_n\pi'(v_1)$ and $w_2=\d_n\pi(v_2)+\d_n\pi'(v_2)$ of such vectors, we compute
\[
    (\omega_{B}-\omega_{B'})(w_1,w_2) = \omega_{B}(v_1,v_2) - \omega_{B'}(v_1,v_2)
\]
which vanishes by \eqref{eqn:same_omega_bases_on_intersection}.
This concludes.
\end{proof}

Note that in general $\pi'\vert_N $ and $\pi\vert_N$ need \emph{not} be immersions, despite the fact that their product always is by the above lemma.
However, when this additional property holds, we have the following consequence of \zcref{lem:canonical_correspondence_is_immersed_lagrangian}:
\begin{lemma}
    \label{lem:intersection_projects_to_coisotropic}
    Let $C,C'$ be two regular coisotropics in $(M,\omega)$, and $\pi\colon C \to B$ and $\pi'\colon C'\to B'$ the respective projections onto the leaf spaces of their characteristic foliations.
    Assume moreover that $C$ and $C'$ intersect transversely along a closed submanifold $N$.
    Then, if $\pi\vert_N \colon N \to B$ is an immersion (resp.\ an embedding),
    it is in fact a \emph{coisotopic} immersion (resp.\ an embedding). 
\end{lemma}
As the situation is symmetric, the analogous conclusion obviously holds for $\pi'\vert_N \colon N \to B'$, just by exchanging $C$ with $C'$.

\begin{proof}
    Let us treat the case of $\pi\vert_N \colon N \to B$, up to relabeling.
    Assume by contradiction that the conclusion was false, namely that there was $v \in (\d\pi(N))^{\perp_{\omega_{\cL_C}}}\setminus (\d\pi(N))$.
    Then, $v$ would satisfy $(\omega_{B}\oplus \omega_{B'})(v,u)=0$ for all $u\in L_{C,C'}$, as any such $u$ decomposes as $u=u_{B}+u_{B'}$ with $u_{B}\in \d\pi(N)$ (and $u_{B'}\in \d\pi'(N)$, but this is not needed here).
    This clearly contradicts \zcref{lem:canonical_correspondence_is_immersed_lagrangian} asserting that $L_{C,C'}$ is Lagrangian and hence its tangent space should contain its symplectic orthogonal.
\end{proof}

\subsection{Semi-local normal form near the intersection of regular coisotropics}
\label{sec:semi-local_normal_form_near_intersection}

Throughout this and the following sections, $C$ and $C'$ will be regular coisotropics in $(M,\omega)$, intersecting transversely along a submanifold $N=C\pitchfork C'$.
For simplicity of notation, we will denote simply by  $B$ and $B'$ the leaf spaces of $C$ and $C'$, and by $\pi$ and $\pi'$ their respective projections onto the leaf spaces.
As in the hypothesis of \zcref{thm:intro_coisotropic_surgery}, we will assume throughout that $\pi\vert_N \colon N\to B$ is a fibration and that $\pi'\vert_N\colon N \to B'$ is an embedding, and that $N$ has trivial normal bundle in $C$. 

\bigskip

We start by describing an explicit model for $(M,\omega)$ near $N$ using the fact that $N$ lies in $C$ with trivial normal bundle.
After that, we will prove that $C'$ can be put, semi-locally near $N$, in a certain ``normal form'' in such model.

\paragraph{The model for the symplectic manifold near the intersection.} 
As it is well known, a semi-local model for $C$ around $N\subset C$ is simply given by the total space of the normal bundle $\nu_{N,C}\to N$ of $N$ in $C$.
By the property that $\pi\vert_N \colon N \to B$ is a fibration, we can moreover assume that the normal bundle $\nu_{N,C}$ is explicitly realized as a sub-bundle of the characteristic foliation $\cK:=\ker\d\pi$ of $C$.
By our assumption on the triviality of the normal bundle, we the simply have $Op(N)\simeq N\times D^j \subset C$, where $D^j$ is an open disc of dimension $j=\dim C - \dim N$, in such a way that $T(\{q\}\times D^j)\subset T(N\times D^j)$ lies in $\cK$ for each $q\in N$.

The fibration structure $\pi\vert_N \colon N \to B$  the vertical bundle $\ker(\d\pi\vert_N)$, which for simplicity we will denote by $V_N$.
Note that,
this can be seen as naturally defined on the whole neighborhood $N\times D^j$ of $N$ in $C$.
Then, as the restriction of the symplectic form $\omega$ on $M$ to $N$ and to $C$ is simply given by the pullback of the induced $\omega_B$ on $B$, the characteristic foliation $\cK$ of $C$ can then be written as $V_N\oplus V_{D}$ at all points of $N\times D^j\subset C$, where $V_D$ is simply given by $T(\{*\}\times D^j)\subset T(N\times D^j)$ at each point.

Lastly, we further fix $\cH\subset TN$ a connection for $\pi\vert_N \colon N \to B$.
Note that its natural extension to $N\times D^j$ by pullback via the projection onto the first factor (which we still denote the same with a little abuse of notation) also serves as a connection for $\pi\colon C \to B$ at all points of $N\times D^j \subset C$.

With all these notations set, as explained in \cite[Section 3]{OhPark_DeformationsCoisotropicSubmanifolds} of the (abstract) normal form result from \cite[Section II]{Gotay_CoisotropicImbeddings} for coisotropic embeddings, using the auxiliary sub-bundle $\cH\subset T(N\times D^j)$ complementary to $\cK= \ker(\d\pi\vert_{N\times D^j})\subset T(N\times D^j)$, one can construct an \emph{explicit} $2$-form $\Omega_\cH$ on the total space of the dual bundle 
$$\rho\colon \cK^*= V _N ^* \times T^*D^j \to N \times D^j\subset C$$ 
which is symplectic on a neighborhood of the zero section, and serves as a model for $\omega$ near $C$. 

More precisely, in our situation such a $2$-form $\Omega_\cH$ can be described as follows.
The splitting $TC=TN\oplus V_D=\cH\oplus V_N\oplus V_D$ gives a projection parallel to $\cH$ that we denote
$$\rho\colon TC\to \cK=V_N \oplus V_D \, .$$
One can then define $\lambda_\cH \in \Omega^1(\cK^*)=\Omega^1(V_N ^* \times T^*D^j)$ by $(\lambda_\cH)_{(\alpha,\beta)}(\eta,\xi):= \alpha(\pr_\cH\circ  \d \rho(\eta))+\beta(\pr_\cH\circ \d\rho(\xi))$ for any $\alpha\in V_N^*$, $\beta\in T^*D^j$, $\eta\in T_\alpha V_N^*$ and $\xi\in T_\beta (T^*D^j)$.
Note that the second term in the expression of $\lambda_\cH$ simply gives the standard Liouville structure $\lambda_{\std}$ on $T^*D^j$; we hence write $\lambda_\cH= \lambda_1 \oplus \lambda_{\std}$.
Lastly, $\Omega_\cH:= \d \lambda_\cH \in \Omega^2(\cK^*)$ is the desired $2$-form, symplectic on a neighborhood $U$ of the zero section of $\rho\colon \cK^*\to C$.

\paragraph{``Straightening'' the second coisotropic in the model.}
The aim is now to prove that, up to applying a symplectomorphism, the coisotropic $C'$ intersects the above semi-local model near $N$ in a controlled way.
Namely, we have the following. 

\begin{lemma}
    \label{lem:normal_form_other_coisotropic_in_normal_neighborhood}
    Let $(U\subset \cK^*,\Omega_\cH)$ be the local model around $N$ above.
    Let also $C'\subset U$ be another (open) coisotropic submanifold, intersecting transversely the zero section $C\cap U\simeq N\times D^j$ of $\cK^*$ along $N\simeq N\times \{0\}$.

    \noindent
    Then, there are neighborhoods $\cU_N$ of $N$ inside $U$ and $\cO_N$ of $N$ inside the total space of $\cK^*= V_N^*\times T^*D^j\to N\times D^j$ and a symplectomorphism 
    \[
        \psi_N \colon (\cU_N,\Omega_F\vert_{U_N}) \to (\cO_N,\Omega_{V_N}=\omega\vert_N + \d\lambda_{\std}) \, ,
    \]
    such that $\psi_N\vert_N=\Id_{N}$, $\psi_N (C\cap U_N) = N\times D^j$, where the second factor is intended as the zero section of $T^*D^j$, and $\psi_N(C'\cap U_N)=V_N^*\times T^*_0D^j$.
\end{lemma}

\begin{proof}
    We start by noticing that the claimed model for $C'$, namely $C'_{\model}:=V_N^*\times T_0^*D^j$, is indeed a coisotropic submanifold of $(\cK^*=V_N^*\times T^*D^j,\Omega_\cH)$.
    This follows from the splitting $\lambda_\cH=\lambda_1\oplus\lambda_{\std}$ and the fact that $\lambda_1$ vanishes on $T^*D^j$ and $ \lambda_{\std}$ vanishes on $V_N^*$, which give that $\lambda_{\cH}\vert_{T_0^*D^j}=0$ and $\d\lambda_{\cH}\vert_{V_N^*}$ is non-degenerate on $V_N^*$ near the zero section $N\times D^j$. 

    We now claim that there is a function $F\colon C'_\model \to D^j$ vanishing on $N\subset C'_\model=V_N^*\times T_0^*D^j$ (seen as the product of the zero section of $V_N^*$ with $0\in T_0D^j$) and such that $C'\cap \cK^*$ coincides with the graph $\Gamma_F$ of $F$, namely 
    $$
        \Gamma_F:=\{(\xi;p,q)\in \cK^*=V_N^*\times T^*D^j \mid q=F(\xi,p)\}\subset \cK^*=V_N^*\times T^*D^j \, .
    $$
    This follows from the following facts.
    First, $\pi'\vert_N\colon N \to B'$ is an embedding by assumption, and hence a coisotropic embedding by \zcref{lem:intersection_projects_to_coisotropic}.
    Hence, $V_N^*$ also serves as the model for $B'$ near $\pi'(N)$, and by the fact that $\omega\vert_{C'}$ is just the pullback of the symplectic reduction $\omega_{B'}$ on $B'$ under $\pi'$, we obtain that $T(C'\cap \cK^*)\vert_N\to TV_N^*\vert_N$ induced by $\cK^*=V_N^*\times T^*D^j\to V_N^*$ is surjective, as $T^*D^j$ is $\Omega_\cH$-orthogonal to $TV_N^*$ at points of $N$.
    Moreover, by transversality of $C'$ to $C$ along $N$, we also get that $T(C'\cap \cK^*)\vert_N\to T(T^*D^j)\vert_{0_{D^j}} = TD^j \oplus T^*D^j $ is also surjective onto the factor $T^*D^j$, where $0_{D^j}$ denotes the zero-section of $T^*D^j$ and we use the canonical splitting $T(T^*D^j)\vert_{0_{D^j}} = TD^j \oplus T^*D^j$.
    This implies that $T_pC'$ is, at all points $p=(q,0)$ of $N=N\times \{0\}\subset \cK^*=V_N^*\times T^*D^j$, a graph over $T_q V_N^* \times T^*_0D^j$, which up to restricting the size of the model neighborhood implies that a function $F$ as in the claim indeed exists.

    Now that we have realized $C'\cap \cK^*$ as a graph over $C'_\model$, there is a natural way to bring the former to the latter, namely a shift in the $D^j$-coordinate by the function $F$, defined on sufficiently small neighborhood $U\subset \cK^*$ of $N$:
    $$
        \phi_U\colon U \to \cK^*=V_N^*\times T^*D^j \, ,
        \quad
        (\xi;p,q)\mapsto (\xi, p, q-F(\xi,p)) \, .
    $$
    
    The only issue is that $\phi_U$ is not a symplectomorphism on its image.
    However, noticing that $\phi_U^*\Omega_{\cH}=\Omega_\cH-\d p \wedge \d F$
    and that $\d F$ does \emph{not} contain terms of the form $\d q_l$, for 
    coordinates $q=(q_1,\ldots,q_j)\in D^j$, one can see that  
    $\Omega_{\cH,t}:= \Omega_\cH - t \d p \wedge \d F$ is a symplectic form 
    sufficiently near to $N$ for all $t\in[0,1]$, because the only $\d q_l$ 
    contributions must come from $\Omega_\cH$ itself where they are always 
    paired with the corresponding dual $\d p_l$ and so $\d p \wedge \d F$ will 
    contribute only zero terms to the maximum wedge power.
    Following Moser's trick, we can then consider the vector field $X_t$ solving $\iota_{X_t}\Omega_{\cH,t} = - F \d p$.
    Note that this vector field vanishes on $N$ and on $C'_\model$ because $F=0$ on the first and $\d p = 0$ on the second, and so the time-$1$ flow $\psi_{X_t}^1$ is well defined near $N\cup C'_\model$ and preserves pointwise the latter.
    Moreover, by the Moser's argument, it also satisfies that $\psi:=\psi_{X_t}^1\circ \phi_U$ is a honest symplectomorphism of a neighborhood of $N$ inside $(\cK^*,\Omega_\cH)$.
    Lastly, $\psi(U)=\psi_{X_t}^1(\phi_U(C'\cap U))\subset \psi_{X_t}^1(C'_\model\cap \cK^*)=C'_\model$, by the fact that $X_t$ vanishes on $C'_\model$.
    In other words, $\psi$ gives the local model claimed in the proposition.
    This concludes.
\end{proof}

\subsection{Surgery for regular coisotropics}
\label{sec:construction_coisotropic_surgery}

Consider now again the setup and notation from \zcref{sec:semi-local_normal_form_near_intersection}.
For simplicity, we additionally denote the restrictions of $\omega$ to $C$, $C'$ and $N$ respectively by $\omega_C$, $\omega_{C'}$ and $\omega_N$, and the symplectic reductions on the leaf spaces $B$ and $B'$ respectively by $\omega_B$ and $\omega_{B'}$.

We start by first introducing a distinguished sub-coisotropic $C_N'$ of $C'$. We then describe how this sub-coisotropic looks like in the model neighborhood given by \zcref{sec:semi-local_normal_form_near_intersection}, which will lead us to the definition of ``coisotropic surgery of $C$ along $C'$''.

\paragraph{A distinguished sub-coisotropic containing the intersection.}
As already mentioned, by the assumptions of \zcref{thm:intro_coisotropic_surgery} and \zcref{lem:intersection_projects_to_coisotropic}, it follows that $\pi'\vert_N \colon N \to B'$ is a coisotropic embedding.
As $\pi^*\omega_{B'}=\omega_{C'}$ by definition of symplectic reduction, it follows that $(N,\omega\vert_N)$ is pre-symplectic.
Now, as clearly $\omega_N = (\omega_{C'})\vert_N = (\omega_{C})\vert_N$, and because $\pi^*\omega_{B}=\omega_{C}$ also by definition, we have that $\pi\vert_N \colon N\to B$, that is a fibration by the assumptions of \zcref{thm:intro_coisotropic_surgery}, has as fibers exactly the characteristic leaves of $\omega_N$. 

Let's now look at $C_N':= (\pi')^{-1}(\pi'(N))\subset C'$.
Because the fibers of $\pi'\colon C'\to B'$ are tangent to the kernel of $\omega_{C'}$, it follows that the composed fibration 
\[
    \pi_N' \colon C_N' \xrightarrow{\pi'} \pi'(N) \xrightarrow{(\pi'\vert_N)^{-1}} N \xrightarrow{\pi\vert_N} B
\]
has fibers corresponding to the characteristic foliation of $\omega_{C_N'}:=\omega\vert_{C_N'}$.
In other words, $C_N'$ is a regular coisotropic, fibered over the exact same leaf space $B$ of $C$ via $\pi_N'$ just defined.
(We stress out the fact that having a \emph{canonical} identification of the leaf space of $C_N'$ with that of $C$ is fundamental for the following.)

\paragraph{The coisotropic surgery.}
As anticipated above (c.f.\ also  \zcref{rmk:coisotropic_surgery_depends_on_smaller_coisotropic}), we are now going to describe how to modify $C$ to a new coisotropic ``using $C_N'$''.
For this, we look at the situation in the local model from \zcref{lem:normal_form_other_coisotropic_in_normal_neighborhood}.
The intersection of $C_N'$ defined above with the model neighborhood $\cK^*$ explicitly becomes
$$
    (C_N')_\model := N\times T_0D^j \subset \cK^* = V_N^* \times T^*D^j \, ,
$$
where the first factor $N$ is interpreted as the zero section of $V_N^*$.
Thanks to the split normal form of the ambient $\cK^* = V_N^*\times T^*D^j$ and the fact that $C \cap \cK^*= N\times D^j$, where $D^j\subset T^*D^j$ is the zero section, one can simply perform, inside $\cK^*$, the usual Lagrangian surgery (as in \cite{Polterovich_LagrangianSurgery}) on the factor $T^*_\epsilon D^j$.
This results in a new coisotropic $C''$, that can in fact be globally extended as $C\cup C_N'\setminus \cK^*$ because the surgery is supported in $\cK^*$.

\begin{definition}
    \label{def:coisotropic_surgery}
    The \textbf{surgery of $C$ along $C'$}, denoted $\cS_{C'}(C)$, is the coisotropic $C''$ as above.
\end{definition}

From the explicit construction, the following two properties are clear.
First, there is a small neighborhood of $N$ in $M$ so that, on its complement, $\cS_{C'}(C)$ simply  coincides with $C\sqcup C_N'$, as desired in \zcref{thm:intro_coisotropic_surgery}.
Second, there is a natural leaf space projection $\pi_\cS\colon \cS_{C'}(C)\to B$, obtained via the a natural identification of the leaf spaces of $C$ and $C_N'$ that comes from the fact that each characteristic leaf of the two coisotropic submanifolds intersect $N$ in the neighborhood $V_N^*\times T^*D^j$.

\subsection{The surgery long exact sequences}
\label{sec:exact_sequences_coisotropic_surgery}

We now need to show that, for the above defined coisotropic surgery, there are long exact sequences in Floer homology as prescribed in the statement of \zcref{thm:intro_coisotropic_surgery}.
This will be derived from the properties of quilted Floer homology, as follows.

\medskip

We start with the following natural identification of the Lagrangian lift of the coisotropic surgery:

\begin{lemma}
    \label{lem:lift_surgery_is_surgery_lifts}
    Assume we are in the situation of the previous section.
    In the ambient symplectic manifold $M\times \cL_C^-$, the Lagrangian surgery $L_C\# L_{C_N'}$ of the Lagrangian lifts $L_C$ and $L_{C_N'}$ of $C$ and $C_N'$ respectively coincides with the Lagrangian lift $L_{\cS_{C'}(C)}$ of the surgered coisotropic $\cS_{C'}(C)$.
\end{lemma}

\begin{proof}
As $\cS_{C'}(C)$ coincides with $C'\sqcup C_N'$ away from the neighborhood $U_N:=\cK^*$ of $N$, the claim clearly holds away from $\widetilde U_N := U_N\times B^- \subset M\times  B^-$ (recall that $\pi(C\cap U_N)$ is the whole $B$).
It is hence enough to check in such the situation in $\widetilde U_N$.

According to the normal form in \zcref{lem:normal_form_other_coisotropic_in_normal_neighborhood} and the construction in \zcref{sec:construction_coisotropic_surgery}, in the model neighborhood $U_N=\cK^*=V_N^*\times T^*D^j$ the coisotropic $C$ takes the form $N\times D^k$, $C_N'$ is identified with $N\times T^*_0 D^j$, and $\cS_{C_N'}(C)$ is simply given by the product of $N$ with the Lagrangian surgery $S$ inside $T^*D^j$ of the zero section $D^j$ and the fiber $T_0^*D^j$ over the origin.

Hence, for the Lagrangian lifts in $\widetilde U_N = B^- \times U_N$ we simply have the following semi-local situation:
\[
    L_C \cap \widetilde U_N =  \{(\pi(n);n;q,0) \in B^-\times  N\times T^*D^j \mid \, (q,0)\in D^j\subset  T^* D^j \, \} \subset \widetilde U_N = B^-\times  V_N^*\times T^*D^j \, ,
\]
\[
    L_{C_N'}\cap \widetilde U_N = \{(\pi(n);n;0,p) \in B^-\times N\times T^*D^j \mid \, (0,p)\in T^*_0 D^j \, \} \subset \widetilde U_N =  B^- \times V_N^*\times T^*D^j \, ,
\]
\[
    (L_C\# L_{C_N'})\cap \widetilde U_N = \{(\pi(n);n;q,p) \in B^-\times N\times T^*D^j \mid (q,p)\in S\subset T^*D^j \, \} \subset \widetilde U_N =  B^-\times V_N^*\times T^*D^j \, ,
\]
where we recall that $S$ is the Lagrangian surgery inside $T^* D^j$ of the zero section $D^j$ and the fiber $T^*_0 D^j$.

Now, by the local description of $\cS_{C'}(C)$ inside $U_N=\cK^*$ given in \zcref{sec:construction_coisotropic_surgery}, the above $(L_C\# L_{C_N'})\cap\widetilde U_N$ is by definition equal to $L_{\cS_{C'}(C)}\cap \widetilde U_N$, as desired.
This concludes the proof.
\end{proof}

Now that \zcref{lem:lift_surgery_is_surgery_lifts} has been established, 
it is enough to remark that, by functoriality of quilted Floer homology \cite{MauWehrheimWoodward_AinftyFunctorsForLagrCorresp} and by the main result of \cite{ChenWu_LagrangianCleanSurgery} stating that clean Lagrangian surgery gives exact sequences in Floer homology with connecting morphism given by the product with the class of the clean intersection, we have
\[
    \ldots \to HF(L_C^t,\cdot) \to HF(L_{\cS_{C'}(C)}^t,\cdot) \to HF(L_{C'_N}^t,.) \xrightarrow{[N,-\dots,-]} HF(L_{C}^t,\cdot) \to \ldots
\]
where $\cdot$ denotes any generalized Lagrangian correspondence.
In particular, we get
\[
    \ldots \to HF(L_C^t,\underline{P},L_{K}) \to HF(L_{\cS_{C'}(C)}^t,\underline{P},L_{K}) \to HF(L_{C'_N}^t,\underline{P},L_K) \xrightarrow{[N,-,-]} HF(L_{C}^t,\underline{P},L_K) \to \ldots
\]
for the Lagrangian lift $L_K$ of any other regular coisotropic $K$ in $M$ fibered over a certain leaf space $B_K$ and any generalized Lagrangian correspondence $\underline P\subset B_K^-\times B$.

Lastly, the claim in \zcref{rmk:surgery_intro} simply follows the properties of quilted Floer groups with respect to geometric composition \cite{WehrheimWoodward:GeometricCompositionCorrespondences,LekiliLipyanskiy_GeometricCompositionQuilted} and the fact that $L_{C,C'}$ and $L_{C'}$ are geometrically composable, with $L_{C_N'}$ being exactly the composition.
\hfill\qedsymbol

\subsection{The $2$-category structure of $\Cois(M)$}
\label{sec:2-category_CoisM}

We have introduced in the introduction the category $\Cois(M)$ of regular coisotropic submanifolds of $M$.
The purpose of this brief section is to explain in detail \zcref{rem:cois-action}, i.e.\ how $\Cois(M)$ can be naturally enhanced to a $2$-category, mirroring the structure of $\operatorname{Fl}^{\#}$.

\bigskip

Given parallel correspondences
$\underline L,\underline L'\colon B_1\to B_2$, each class
\[
  \alpha\in
  \operatorname{Hom}_{\operatorname{Fl}^{\#}(B_1,B_2)}
    (\underline L,\underline L')
  = HF(\underline L^t,\underline L')
\]
induces the map
\[
  \begin{aligned}
  \Gamma_\alpha\colon HF(L_{C_1}^t,\underline L,L_{C_2})
    &\longrightarrow HF(L_{C_1}^t,\underline L',L_{C_2}),\\
  \gamma&\longmapsto
     \mu^2_{\operatorname{Fl}^{\#}}(\gamma,\alpha\#1_{L_{C_2}}).
  \end{aligned}
\]
A $2$-morphism $(\underline L,\gamma)\Rightarrow
(\underline L',\gamma')$ is precisely such an $\alpha$ satisfying
$\Gamma_\alpha(\gamma)=\gamma'$. By the interchange law, both
compositions of $2$-morphisms are inherited from
$\operatorname{Fl}^{\#}$. This enhancement is the full
sub-$2$-category of the lax slice
$\mathrm{Id}_{\operatorname{Fl}^{\#}}\!\downarrow M$
on the lifts $L_{C_i}$ in the convention of
\cite[Definition~3.1]{JY19}. Projection to $\operatorname{Fl}^{\#}$
is a $2$-functor.

For fixed $C_i,C_j$, the identities
\[
  \Gamma_{1_{\underline L}}=\mathrm{id},\qquad
  \Gamma_{\mu^2_{\operatorname{Fl}^{\#}}(\alpha,\beta)}
     =\Gamma_\beta\circ\Gamma_\alpha
\]
make $\underline L\mapsto HF(L_{C_i}^t,\underline L,L_{C_j})$,
$\alpha\mapsto\Gamma_\alpha$ a functor from
$\operatorname{Fl}^{\#}(B_i,B_j)$ to $\mathbf{k}$-vector spaces.
The hom-category from $C_i$ to $C_j$ is the category of elements
of the underlying set-valued functor. In particular, $\alpha$
determines the map $\Gamma_\alpha$ and, once the source is given,
the target class.

To describe the count, put
\[
  D=L_{C_1}\# L_{C_2}^t\colon B_1\to B_2,\qquad
  D^t=L_{C_2}\# L_{C_1}^t\colon B_2\to B_1.
\]
Starting the cyclic sequence $(D^t,\underline L)$ at the $M$-patch
gives the identification
\[
  \operatorname{Hom}_{\operatorname{Fl}^{\#}(B_1,B_2)}(D,\underline L)
    \cong HF(L_{C_1}^t,\underline L,L_{C_2}).
\]
Under this identification, $\Gamma_\alpha$ is given by the product in
$\operatorname{Fl}^{\#}(B_1,B_2)$.
\[
  \begin{aligned}
  \mu^2_{\operatorname{Fl}^{\#}}\colon
  HF(L_{C_1}^t,\underline L,L_{C_2})\otimes HF(\underline L^t,\underline L')
  &\longrightarrow HF(L_{C_1}^t,\underline L',L_{C_2}),\\
  \gamma\otimes\alpha&\longmapsto
    \mu^2_{\operatorname{Fl}^{\#}}(\gamma,\alpha)
    =\Gamma_\alpha(\gamma).
  \end{aligned}
\]

\begin{figure}[htbp]
\centering
\begin{tikzpicture}[
    x=.98cm,
    y=1cm,
    font=\small,
    line cap=round,
    line join=round,
    cqedge/.style={
        draw=cqTeal!70,
        line width=.55pt
    },
    cqseam/.style={
        draw=cqTeal,
        line width=.85pt
    },
    cqtag/.style={
        fill=white,
        inner xsep=2.2pt,
        inner ysep=.65pt
    },
    cqarrow/.style={
        ->,
        >=stealth,
        draw=black!65,
        line width=.4pt
    }
]

\definecolor{cqTeal}{RGB}{37,77,77}
\definecolor{cqBlue}{RGB}{234,242,246}
\definecolor{cqGreen}{RGB}{227,235,223}
\colorlet{cqPeach}{orange!10}

\coordinate (P) at (3.50,.46);

\begin{scope}

    \clip (0,1.65) -- (7.25,1.65)
        arc[start angle=90,end angle=270,
            x radius=.54,y radius=1.65]
        -- (0,-1.65)
        arc[start angle=270,end angle=90,
            x radius=.54,y radius=1.65]
        -- cycle;

    \fill[cqBlue]
        (-.6,-1.65) rectangle (7.4,1.65);

    \fill[cqPeach]
        (-.6,-1.65) rectangle (7.4,.46);

    \fill[cqGreen]
        (-.6,-1.65) rectangle (7.4,-.82);

    \fill[cqGreen!60]
        (-.6,.88) -- (1.98,.88)
        .. controls (3.02,.88) and (3.02,.88) .. (P)
        .. controls (3.02,.04) and (3.02,.04) .. (1.98,.04)
        -- (-.6,.04)
        -- cycle;

    \fill[cqGreen!60]
        (7.4,.88) -- (5.02,.88)
        .. controls (3.98,.88) and (3.98,.88) .. (P)
        .. controls (3.98,.04) and (3.98,.04) .. (5.02,.04)
        -- (7.4,.04)
        -- cycle;

    \draw[cqseam]
        (-.6,.88) -- (1.98,.88)
        .. controls (3.02,.88) and (3.02,.88) .. (P);

    \draw[cqseam]
        (-.6,.46) -- (1.98,.46)
        .. controls (3.02,.46) and (3.02,.46) .. (P);

    \draw[cqseam]
        (-.6,.04) -- (1.98,.04)
        .. controls (3.02,.04) and (3.02,.04) .. (P);

    \draw[cqseam]
        (7.4,.88) -- (5.02,.88)
        .. controls (3.98,.88) and (3.98,.88) .. (P);

    \draw[cqseam]
        (7.4,.46) -- (5.02,.46)
        .. controls (3.98,.46) and (3.98,.46) .. (P);

    \draw[cqseam]
        (7.4,.04) -- (5.02,.04)
        .. controls (3.98,.04) and (3.98,.04) .. (P);

    \draw[cqseam]
        (-.6,-.82) -- (7.4,-.82);

\end{scope}

\draw[cqedge]
    (0,-1.65) -- (7.25,-1.65);

\draw[cqedge,dashed]
    (0,1.65)
    arc[start angle=90,end angle=-90,
        x radius=.54,y radius=1.65];

\draw[cqedge]
    (0,1.65)
    arc[start angle=90,end angle=270,
        x radius=.54,y radius=1.65];

\draw[cqedge,fill=white]
    (7.25,0) ellipse[x radius=.54,y radius=1.65];

\draw[cqseam]
    (0,1.65) -- (7.25,1.65);

\node at (2.28,1.26) {$B_1$};
\node at (2.28,-.39) {$B_2$};
\node at (2.28,-1.23) {$M$};

\node[cqtag] at (1.22,.46)
    {$\underline L$};

\node[cqtag] at (5.55,.46)
    {$\underline L'$};

\node[cqtag] at (5.55,-.82)
    {$L_{C_2}$};

\node[cqtag] at (5.55,1.65)
    {$L_{C_1}^{t}$};

\filldraw[
    draw=cqTeal,
    fill=white,
    line width=.55pt
]
    (P) circle[radius=2.25pt];

\node[inner sep=1.5pt] (a) at (3.50,2.18)
    {$\alpha$};

\draw[cqarrow]
    (a.south) -- (3.50,.56);

\draw[cqarrow]
    (-1.27,0) -- (-.65,0);

\node[align=center,inner sep=0pt]
    at (-1.98,.035)
    {$\gamma$\\[-1pt]
     $\scriptstyle s\to-\infty$};

\draw[cqarrow]
    (7.9,0) -- (8.52,0);

\node[align=center,inner sep=0pt]
    at (9.39,.035)
    {$\Gamma_\alpha(\gamma)$\\[-1pt]
     $\scriptstyle s\to+\infty$};

\draw[cqarrow]
    (7.26,-.60)
    .. controls (7.53,-.32) and (7.53,.32)
    .. (7.26,.60);

\node at (7.16,0) {$t$};

\end{tikzpicture}

\caption{The quilt defining the map $\Gamma_\alpha$.
The open circle denotes the incoming cylindrical end
carrying a representative of $\alpha$.
Read from the $M$-patch, the cyclic seam labels are
$(L_{C_1}^t,\underline L,L_{C_2})$ on the left and
$(L_{C_1}^t,\underline L',L_{C_2})$ on the right.
Each underlined correspondence contributes one seam per component.}
\label{fig:cois-fixed}
\end{figure}
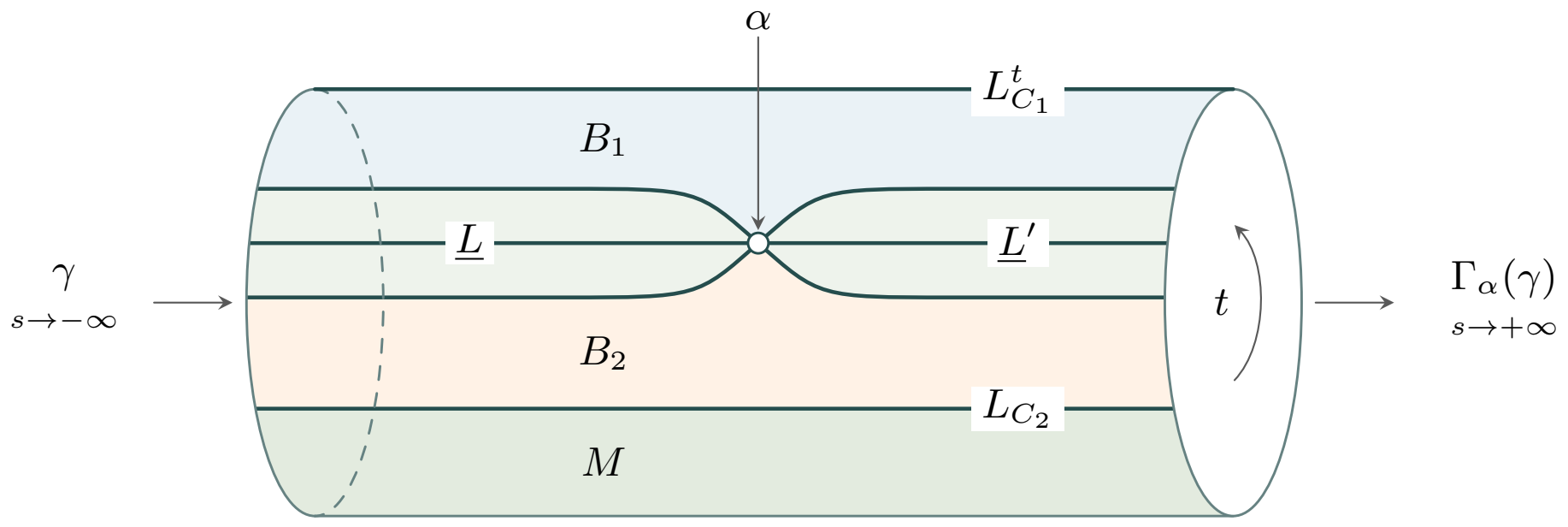

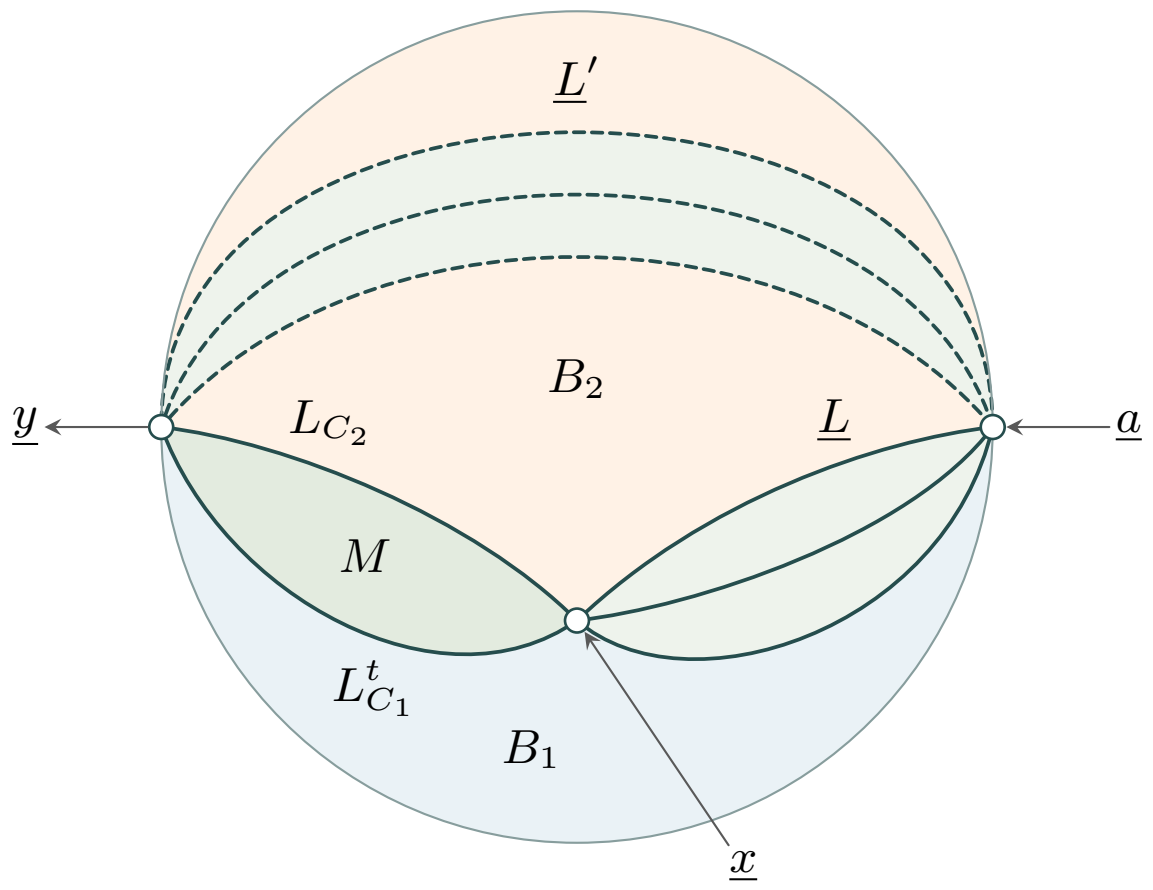
\begin{figure}[htbp]
\centering
\begin{tikzpicture}[
    x=1cm,
    y=1cm,
    font=\small,
    line cap=round,
    line join=round,
    cqseam/.style={
        draw=cqTeal,
        line width=.70pt
    },
    cqback/.style={
        cqseam,
        dash pattern=on 2pt off 1.4pt
    },
    cqarrow/.style={
        ->,
        >=stealth,
        draw=black!65,
        line width=.4pt
    }
]

\definecolor{cqTeal}{RGB}{37,77,77}
\definecolor{cqBlue}{RGB}{234,242,246}
\definecolor{cqGreen}{RGB}{227,235,223}
\colorlet{cqPeach}{orange!10}

\coordinate (Y) at (-2.75,0);
\coordinate (X) at (0,-1.28);
\coordinate (A) at (2.75,0);

\fill[cqBlue]
    (0,0) circle[radius=2.75];

\fill[cqPeach]
    (Y)
    arc[start angle=180,end angle=0,radius=2.75]
    .. controls (1.98,-.09) and (.84,-.48) .. (X)
    .. controls (-.68,-.60) and (-1.90,-.10) .. (Y)
    -- cycle;

\fill[cqGreen]
    (Y)
    .. controls (-1.90,-.10) and (-.68,-.60) .. (X)
    .. controls (-.90,-1.91) and (-2.34,-1.12) .. (Y)
    -- cycle;

\draw[cqseam]
    (Y)
    .. controls (-1.90,-.10) and (-.68,-.60)
    .. (X);

\draw[cqseam]
    (Y)
    .. controls (-2.34,-1.12) and (-.90,-1.91)
    .. (X);

\fill[cqGreen!60]
    (X)
    .. controls (.84,-.48) and (1.98,-.09) .. (A)
    .. controls (2.43,-1.36) and (.72,-1.90) .. (X)
    -- cycle;

\draw[cqseam]
    (X)
    .. controls (.84,-.48) and (1.98,-.09)
    .. (A);

\draw[cqseam]
    (X)
    .. controls (.78,-1.19) and (2.205,-.725)
    .. (A);

\draw[cqseam]
    (X)
    .. controls (.72,-1.90) and (2.43,-1.36)
    .. (A);

\fill[cqGreen!60]
    (A)
    .. controls (2.75,2.60) and (-2.75,2.60) .. (Y)
    .. controls (-1.48,1.50) and (1.48,1.50) .. (A)
    -- cycle;

\draw[cqback]
    (A)
    .. controls (1.48,1.50) and (-1.48,1.50)
    .. (Y);

\draw[cqback]
    (A)
    .. controls (2.115,2.05) and (-2.115,2.05)
    .. (Y);

\draw[cqback]
    (A)
    .. controls (2.75,2.60) and (-2.75,2.60)
    .. (Y);

\draw[cqTeal!55,line width=.4pt]
    (0,0) circle[radius=2.75];

\node at (-1.40,-.85) {$M$};
\node at (0,.32) {$B_2$};
\node at (-.30,-2.13) {$B_1$};

\node at (-1.63,.03)
    {$L_{C_2}$};

\node at (-1.34,-1.73)
    {$L_{C_1}^{t}$};

\node at (0,2.29)
    {$\underline L'$};

\node at (1.70,.04)
    {$\underline L$};

\filldraw[
    draw=cqTeal,
    fill=white,
    line width=.50pt
]
    (X) circle[radius=2.25pt];

\filldraw[
    draw=cqTeal,
    fill=white,
    line width=.50pt
]
    (A) circle[radius=2.25pt];

\filldraw[
    draw=cqTeal,
    fill=white,
    line width=.50pt
]
    (Y) circle[radius=2.25pt];

\node[inner sep=1pt] (a) at (3.65,0)
    {$\underline a$};

\node[inner sep=1pt] (x) at (1.10,-2.91)
    {$\underline x$};

\node[inner sep=1pt] (y) at (-3.65,0)
    {$\underline y$};

\draw[cqarrow,shorten >=2.55pt]
    (a) -- (A);

\draw[cqarrow,shorten >=2.55pt]
    (x) -- (X);

\draw[cqarrow,shorten <=2.55pt]
    (Y) -- (y);

\end{tikzpicture}

\caption{The three-punctured quilted sphere defining
the product $\mu^2_{\operatorname{Fl}^{\#}}$.
The generators $\underline x$
and $\underline a$ are incoming and $\underline y$
is outgoing. Each generalized correspondence
$\underline L$ and $\underline L'$ labels an entire
family of seams, with one seam per component
correspondence. Dashed seams lie on the back
of the sphere.}
\label{fig:cois-bilinear}
\end{figure}

Indeed, gluing the unit cap for $L_{C_2}$ to the horizontal product
and then gluing the result to the vertical product leaves the
three-punctured sphere with successive labels $D,\underline L,\underline L'$.
Fixing a cycle representing $\alpha$ at the puncture where the seam
changes gives Figure~\ref{fig:cois-fixed}. Allowing both inputs to vary
gives Figure~\ref{fig:cois-bilinear}.

For the chain-level description, take generators
\[
  \underline x\in CF(L_{C_1}^t,\underline L,L_{C_2}),\qquad
  \underline a\in CF(\underline L^t,\underline L').
\]
Writing the chain-level product with the same symbol, we obtain
\[
  \mu^2_{\operatorname{Fl}^{\#}}(\underline x,\underline a)
  =\sum_{\underline y}
   \ \sum_{u\in\mathcal M_0(\underline x,\underline a;\underline y)}
     T^{\mathcal A(u)}\,\underline y ,
\]
where $\underline y$ ranges over the generators of
$CF(L_{C_1}^t,\underline L',L_{C_2})$ and $\mathcal M_0$ consists of
rigid perturbed pseudoholomorphic quilts. The factor $T^{\mathcal A(u)}$
records the area of $u$ when using Novikov coefficients and is omitted
for unweighted counts.

The seams labelled $L_{C_1}^t$ and $L_{C_2}$ bound the $M$-patch and
run from $\underline x$ to $\underline y$. The $\underline L$-seams
join $\underline x$ to $\underline a$, and the $\underline L'$-seams
join $\underline a$ to $\underline y$.

\bibliographystyle{alpha}
\bibliography{biblio}

\end{document}